\documentclass[11pt]{article}
\usepackage[margin=1.1in]{geometry}
\usepackage{amssymb}
\usepackage{amsmath}
\usepackage{amsthm}
\usepackage{xcolor}
\usepackage{graphicx}
\usepackage{float}
\usepackage{tikz}
\usepackage{pgfplots}
\pgfplotsset{compat=1.18}
\usetikzlibrary{arrows.meta,calc,positioning,backgrounds,decorations.pathreplacing}

\renewcommand{\proofname}{\textbf{Proof}}
\makeatletter
\renewenvironment{proof}[1][\proofname]{\par
  \pushQED{\qed}%
  \normalfont \topsep6\p@\@plus6\p@\relax
  \trivlist
  \item[\hskip\labelsep\bfseries #1\@addpunct{.}]\ignorespaces
}{\popQED\endtrivlist\@endpefalse}
\makeatother
\newtheorem{theorem}{Theorem}[section]
\newtheorem{lemma}{Lemma}[section]
\newtheorem{corollary}{Corollary}[section]
\newtheorem{example}{Example}

\newcommand{\Na}{\mathcal{N}}

\def\F{\mathcal{F}}

\begin{document}
\title{Monotone Multiple Stopping and Best-Choice Problems}
\author{Katsunori Ano}
\date{December 25, 2026}
\maketitle
%%%%%%%%%%%%%%%%%%%%%%%%%%%%%%%%%%%%%%%%%%%%%%%
\begin{abstract}
We study multiple-selection best-choice problems
	under three settings: the classical full-information
	problem, the random-horizon full-information problem,
	and the partial-information best-choice problem.
We derive the associated optimality equations and
	characterize the optimal multiple stopping rules in terms of thresholds.
We also investigate the corresponding probabilities
	of selecting the overall best observation
	and their asymptotic behavior as the number of observations tends to infinity.
For normal observations with unknown mean and variance, we show that
	the Bayesian optimal winning probability converges to the full-information
	limit for every fixed number of selections.
The results provide a unified treatment of multiple-selection best-choice problems.
This article is the best-choice companion to Ano (arXiv:2610.10237), 
	which develops the finite-horizon theory of monotone multiple
	stopping and its last-success applications.
\end{abstract}
%%%%%%%%%%%%%%%%%%%%%%%%%%%%%%%%%%%%%%%%%%%%%%%


%%%%%%%%%%%%%%%%%%%%%%%%%%%%%%%%%%%%%%%%%%%%%%%
\section{Introduction}
%%%%%%%%%%%%%%%%%%%%%%%%%%%%%%%%%%%%%%%%%%%%%%%
The best-choice problem asks for the sequential selection of an observation that is best
	among all observations.
Under full information, Gilbert and Mosteller~\cite{gilbertmosteller}
	showed that the optimal single-stopping rule is characterized by a sequence of critical values, 
	while monotone one-step look-ahead ideas were developed further by 	
	Sakaguchi~\cite{sakaguchi1978}.
Multiple-choice and partial-information variants lead naturally to multiple stopping, 
	but the structure of the stopping regions becomes more complex.
For a recent systematic treatment of unilateral and multilateral multiple-stopping problems,
	including selection models and
	related applications, see Sofronov and Szajowski~\cite{sofronovszajowski2025}.

This article is the best-choice companion to
	Ano~\cite{ano2026last}, which develops the finite-horizon theory of monotone multiple
	stopping and its last-success applications.
The division of scope is deliberate: the companion paper establishes the general
	multiple-stopping recursion and its independent last-success specialization,
	whereas the present paper applies the resulting framework to best-choice models
	with record observations, random horizons, and Bayesian learning.
We restate in Section~\ref{sec:framework} only the embedded-chain consequences needed here.
The present paper is based on the best-choice part of the author's longer Japanese preprint~\cite{ano2026}
	and reorganizes the material around three model classes: fixed-horizon full information,
	random-horizon full information, and Bayesian partial information.

For the fixed-horizon full-information model, we first obtain the finite record-threshold
	recursion for an arbitrary number of selection opportunities and the ordering of the
	thresholds.
We then use Gnedin's planar Poisson process~\cite{gnedin1996} to derive a
	recursive limiting free-boundary problem.
The convergence argument is formulated at the
	level of the record kernel and the dynamic programming operator, which yields both the
	asymptotic thresholds
	and the unconditional optimal winning probabilities.

For a random number of observations, Porosi\'nski's record-state formulation
	\cite{porosinski} is extended to multiple selections under levelwise monotonicity conditions.
A short note of the author~\cite{ano2000rims} considered this extension and
	expected monotonicity of the one-selection problem to carry over to several selections.
Example~\ref{ex:random-por-counterexample} shows that this is false in general.
For a uniform random horizon, we prove that the monotonicity conditions required for
	optimal threshold stopping hold for every number of selection rights.
In the uniform case, the limiting thresholds are unique and strictly ordered,
	and the winning probabilities are obtained recursively.
Some preliminary results concerning Porosi\'nski's problem were presented at a 2025
	conference jointly with Aiko Kurushima~\cite{kurushimaano2025spa}.

The Bayesian part starts from Tamaki's record-state formulation~\cite{tamaki1988} and
	derives a multiple-selection one-step look-ahead criterion.
Stewart's unknown-endpoint model~\cite{stewart} becomes a shifted independent odds problem
	when records are defined relative to the prior upper reference value,
	which explains why its asymptotic values coincide with the classical multiple secretary constants.
Petruccelli's fixed-width location model~\cite{petruccelli} has a
	different learning structure: the observed range remains relevant under boundary-layer scaling.
Nevertheless, the limiting Bellman--Volterra equation is the same as for the
	uniform-random-horizon full-information model.
For one selection this coincidence was studied by Porosi\'nski~\cite{porosinski2002},
	Samuels~\cite{samuels2004}, and Gnedin~\cite{gnedin2004}, the last in the setting of the
	planar Poisson process.
We prove the resulting multiple Petruccelli--Porosi\'nski coincidence, 
	including global convergence and asymptotic optimality of the explicit boundary policy.
Finally, Section~\ref{sec:normal_unknown} treats normal observations whose
	mean and variance are both unknown.
For one selection and a normal--inverse-gamma prior, the optimal rule is a
	threshold rule in the standardized record value, and a numerical example
	indicates that the next-record look-ahead rule need not be optimal.
For every fixed number of selections, we prove that the Bayesian optimal
	winning probability converges to the full-information limit for any proper
	prior on the normal location and scale parameters. 
A rule based on an initial sample achieves this limit uniformly in both parameters.
%%%%%%%%%%%%%%%%%%%%%%%%%%%%%%%%%%%%%%%%%%%%%%%
\section{Multiple-Stopping Framework}\label{sec:framework}
%%%%%%%%%%%%%%%%%%%%%%%%%%%%%%%%%%%%%%%%%%%%%%%
We summarize the embedded-chain form of the multiple-stopping results used below;
	full proofs and the general adapted-process formulation are given in the companion paper
	\cite{ano2026last}.
Let $Z=(Z_n)_{n\ge0}$ be a Markov chain on a state space $E$ together with an
	absorbing cemetery state $\partial$, which is reached after a bounded number of transitions.
All rewards and value functions at $\partial$ are set equal to zero.
For $z\in E$, write $E_z[\cdot]:=E[\cdot\mid Z_0=z]$
	and $P_z(\cdot):=P(\cdot\mid Z_0=z)$.
A selection uses one right, and successive selections must occur at distinct successive
	states of the embedded chain.

We use $\inf\varnothing=\partial$ for unused rights, order $\partial$ after
	all observation times, and assign zero payoff to each unused right.
Let $g\ge0$ be the one-right selection reward. 
Assume that the expected sum of rewards up to absorption is finite from each initial state.
Set $V^{[0]}\equiv0$ and, for $\ell\ge1$, define the augmented reward by
	\begin{align*}
		g^{[\ell]}(z)&:=g(z)+E_z\bigl[V^{[\ell-1]}(Z_1)\bigr].
	\end{align*}
In particular, $g^{[1]}=g$.
The optimal value satisfies the dynamic programming equation
	\begin{align}
		V^{[\ell]}(z)&=\max\Bigl\{g^{[\ell]}(z),
			E_z\bigl[V^{[\ell]}(Z_1)\bigr]\Bigr\},
			\label{framework_bellman}
	\end{align}
	with the equations read backward from absorption.
Define the one-step look-ahead difference and stopping set by
	\begin{align*}
		G^{[\ell]}(z)&:=g^{[\ell]}(z)-E_z\bigl[g^{[\ell]}(Z_1)\bigr],\\
		A^{[\ell]}&:=\{z\in E:G^{[\ell]}(z)\ge0\}.
	\end{align*}
The stopping set is called forward invariant when
	$P_z(Z_1\in A^{[\ell]}\cup\{\partial\})=1$
	for every $z\in A^{[\ell]}$.
Throughout the paper, explicit sums and record-kernel integrals represent
	these conditional expectations evaluated in the corresponding model.
%%%%%%%%%%%%%%%%%%%%%%%%%%%%%%%%%%%%%%%%%%%%%%%
\begin{theorem}%[Recursive one-step look-ahead rule]
\label{th:framework-ola}
Suppose that the embedded chain is absorbed after a bounded number of transitions and that
	$A^{[\ell]}$ is forward invariant for every $\ell=1,\ldots,m$.
Starting with $m$ rights, select at the first state in $A^{[m]}$;
	after that selection, select at the first later state
	in $A^{[m-1]}$, and continue recursively.
The resulting vector of stopping times is
	optimal for the sum of the selected one-right rewards.
\end{theorem}
%%%%%%%%%%%%%%%%%%%%%%%%%%%%%%%%%%%%%%%%%%%%%%%
The practical recursion for checking forward invariance is the following.
%%%%%%%%%%%%%%%%%%%%%%%%%%%%%%%%%%%%%%%%%%%%%%%
\begin{corollary}\label{cor:framework-recursion}
For $2\le\ell\le m$, if the problem is forward invariant through level $\ell-1$, then
	\begin{align}
		G^{[\ell]}(z)=G^{[1]}(z)
		+E_z\Bigl[G^{[\ell-1]}(Z_1)
		\mathbf1_{\{Z_1\in A^{[\ell-1]}\}}\Bigr].
			\label{framework_G_recursion}
	\end{align}
If it is forward invariant through level $\ell$, then
	$G^{[\ell]}\ge G^{[\ell-1]}$.
Consequently the stopping regions expand with the number of
	remaining rights: $A^{[1]}\subset A^{[2]}\subset\cdots\subset A^{[m]}$.
\end{corollary}
%%%%%%%%%%%%%%%%%%%%%%%%%%%%%%%%%%%%%%%%%%%%%%%
\begin{proof}
By the Markov property and the definition of $g^{[\ell]}$,
	\begin{align*}
		G^{[\ell]}(z)
		&=G^{[1]}(z)
		+E_z\Bigl[V^{[\ell-1]}(Z_1)
		-V^{[\ell-1]}(Z_2)\Bigr].
	\end{align*}
As above, $V^{[\ell-1]}(\partial)=0$.
The level-$(\ell-1)$ dynamic programming equation and forward invariance imply that
	$V^{[\ell-1]}(z)-E_z[V^{[\ell-1]}(Z_1)]$
	equals $G^{[\ell-1]}(z)$ on $A^{[\ell-1]}$ and zero outside it.
This proves \eqref{framework_G_recursion}.
The added term is the expectation of the positive part of $G^{[\ell-1]}(Z_1)$. 
It gives $G^{[2]}\ge G^{[1]}$, and the
	order-preserving property of the positive part gives the induction step.
\end{proof}
%%%%%%%%%%%%%%%%%%%%%%%%%%%%%%%%%%%%%%%%%%%%%%%
\begin{corollary}\label{cor:framework-order}
Whenever the state is one-dimensional and every $A^{[\ell]}$ is an upper set described by
	a threshold, the thresholds are ordered in the opposite direction: an additional selection
	opportunity can only enlarge the stopping region.
\end{corollary}
%%%%%%%%%%%%%%%%%%%%%%%%%%%%%%%%%%%%%%%%%%%%%%%
\subsection{Last-success specialization}\label{sec:framework-odds}
%%%%%%%%%%%%%%%%%%%%%%%%%%%%%%%%%%%%%%%%%%%%%%%
The following result will be used in Section~\ref{sec:stewart}.
Let $I_1,\ldots,I_N$ be independent Bernoulli variables, with
	$0<p_i=P(I_i=1)<1$, $q_i=1-p_i$, and odds $r_i=p_i/q_i$.
The objective is to select the last success, with no win if there is no success.
At success epoch $i$ the one-right reward is $\prod_{j=i+1}^Nq_j$.
Put
	\begin{align*}
		H_i^{[1]}:=\sum_{j=i+1}^Nr_j,\qquad
		i_*^{[1]}:=\min\{i:H_i^{[1]}\le1\}.
	\end{align*}
For $\ell\ge2$ define
	\begin{align}
		H_i^{[\ell]}&=H_i^{[1]}+ \sum_{j=(i+1)\lor i_*^{[\ell-1]}}^N
			r_j\bigl(H_j^{[\ell-1]}-1\bigr), \qquad
		i_*^{[\ell]}:=\min\{i:H_i^{[\ell]}\le1\}.
			\label{framework_odds_Hrecursion}
	\end{align}
%%%%%%%%%%%%%%%%%%%%%%%%%%%%%%%%%%%%%%%%%%%%%%%
\begin{theorem}%[Independent last-success rule]
\label{th:framework-odds}
With $m$ selection opportunities, select the first success at or after $i_*^{[m]}$ and,
	after each selection, the first later success at or after the next threshold
	$i_*^{[m-1]},\ldots,i_*^{[1]}$.
This rule is optimal, and
	\begin{align*}
		i_*^{[m]}\le i_*^{[m-1]}\le\cdots\le i_*^{[1]}.
	\end{align*}
\end{theorem}
%%%%%%%%%%%%%%%%%%%%%%%%%%%%%%%%%%%%%%%%%%%%%%%
\begin{proof}
On the embedded success chain, Corollary~\ref{cor:framework-recursion} gives exactly
	\eqref{framework_odds_Hrecursion}.
The functions $H_i^{[\ell]}$ are nonnegative and
	nonincreasing in $i$ by induction, so each stopping region is forward invariant.
Theorem~\ref{th:framework-ola} gives optimality, and
	Corollary~\ref{cor:framework-order} gives the threshold ordering.
\end{proof}
%%%%%%%%%%%%%%%%%%%%%%%%%%%%%%%%%%%%%%%%%%%%%%%
\begin{corollary}\label{cor:framework-odds-order}
The threshold ordering in Theorem~\ref{th:framework-odds} holds for every finite
	$N$ and every number of available selections not exceeding $N$.
\end{corollary}
%%%%%%%%%%%%%%%%%%%%%%%%%%%%%%%%%%%%%%%%%%%%%%%
\section{Full-Information Best-Choice Problem}\label{sec:full_information}
%%%%%%%%%%%%%%%%%%%%%%%%%%%%%%%%%%%%%%%%%%%%%%%
The full-information best-choice problem was introduced by
	Gilbert and Mosteller~\cite{gilbertmosteller}.
Its monotone structure was studied by Sakaguchi~\cite{sakaguchi1978}, among others, and
	multiple-choice variants were investigated by Ano~\cite{ano1989}.
We first recall the classical one-choice rule and then apply the recursive
	multiple-stopping framework summarized in Section~\ref{sec:framework};
	see also Ano~\cite{anobook}.

Let $\Na:=\{1,\ldots,N\}$ and let $X_1,\ldots,X_N$ be independent random variables with a common
	continuous distribution function $F$.
By applying the probability
	integral transform, we may and do assume that the observations are
	uniformly distributed on $(0,1)$.
Put
	\begin{align*}
		M_i:=\max_{1\le k\le i}X_k.
	\end{align*}
Because the overall maximum is almost surely unique, only record
	observations, that is, observations satisfying $X_i=M_i$, need to be selected.
At the record state $(i,x)$, let $J_i:=\inf\{k>i:X_k>x\}$ be the next record epoch.
Its substochastic transition kernel is
	\begin{align}\label{full_record_kernel}
		P\bigl(J_i=j,\ X_j\in dy\mid X_i=M_i=x\bigr)=x^{j-i-1}\,dy,
			\ j=i+1,\ldots,N,\quad x<y<1.
	\end{align}
%%%%%%%%%%%%%%%%%%%%%%%%%%%%%%%%%%%%%%%%%%%%%%%
\subsection{Single stopping}
%%%%%%%%%%%%%%%%%%%%%%%%%%%%%%%%%%%%%%%%%%%%%%%
At a record state $(i,x)$, selecting the current observation wins with probability
	$ g_i^{[1]}(x)=x^{N-i}.$
Let $V_i^{[1]}(x)$ be the optimal conditional probability of selecting
	the overall maximum from this state.
The dynamic programming equations are
	\begin{align*}
		V_N^{[1]}(x)&=1,\notag\\
		V_i^{[1]}(x)&=\max\left\{x^{N-i},\sum_{j=i+1}^{N}x^{j-i-1}\int_x^1V_j^{[1]}(y)\,dy\right\},
			\qquad i=1,\ldots,N-1.
	\end{align*}
The maximal probability of win before the first observation is
	$ p_N^{[1]}=\int_0^1V_1^{[1]}(x)\,dx.$
The one-step look-ahead difference is
	\begin{align*}
		G_i^{[1]}(x)=x^{N-i}-\sum_{j=i+1}^{N}x^{j-i-1}\int_x^1y^{N-j}\,dy
			=x^{N-i}\bigl(1-H_i^{[1]}(x)\bigr),
	\end{align*}
	where
	\begin{align}
		H_i^{[1]}(x):=\sum_{j=i+1}^{N}\frac{1}{x^{N-j+1}}
			\int_x^1y^{N-j}\,dy
			=\sum_{k=1}^{N-i}\frac{x^{-k}-1}{k},
			\qquad i=1,\ldots,N-1,
			\label{full_single_H}
	\end{align}
	and $H_N^{[1]}(x):=0$.
For $i<N$, the function $H_i^{[1]}$ is continuous and strictly decreasing on $(0,1]$,
	with $H_i^{[1]}(1)=0$ and
	$H_i^{[1]}(x)\to\infty$ as $x\downarrow0$.
Moreover,
	\begin{align*}
		H_i^{[1]}(x)\ge H_{i+1}^{[1]}(x).
	\end{align*}
Define
	\begin{align*}
		x_N^{[1]}:=0,
			\qquad
		x_i^{[1]}:=\inf\{x\in(0,1]:H_i^{[1]}(x)\le1\},
			\quad i=1,\ldots,N-1.
	\end{align*}
Thus $x_i^{[1]}$ is the unique solution of
	$H_i^{[1]}(x)=1$ for $i<N$, and
	\begin{align*}
		0=x_N^{[1]}\le x_{N-1}^{[1]}\le\cdots\le x_1^{[1]}<1.
	\end{align*}
Since $H_i^{[1]}$ is nonincreasing both in the state value and in time,
	the stopping region is closed under all subsequent record transitions.
Theorem~\ref{th:framework-ola} therefore gives the optimal stopping time
	\begin{align*}
		\tau_*^{[1]}:=\inf\{i\in\Na:X_i=M_i,\ X_i\ge x_i^{[1]}\},
	\end{align*}
	where $\inf\varnothing:=\partial$.
If the formulation requires exactly
	one selection, one may select $X_N$ on the event
	$\{\tau_*^{[1]}=\partial\}$; this does not change the winning probability.
At equality we adopt the convention of selecting the current record.
%%%%%%%%%%%%%%%%%%%%%%%%%%%%%%%%%%%%%%%%%%%%%%%
\subsection{Multiple stopping}
%%%%%%%%%%%%%%%%%%%%%%%%%%%%%%%%%%%%%%%%%%%%%%%
Suppose that at most $m$ observations may be selected and that the
	decision maker wins if the overall maximum is among the selected
	observations.
Since the maximum is almost surely unique, the win
	indicator is the sum of the individual indicators that a selected
	record is the overall maximum.

Let $V_i^{[\ell]}(x)$ denote the optimal conditional probability of win 
	at the record state $(i,x)$ when $\ell$ selection opportunities remain,
	and set $V_i^{[0]}(x):=0$.
The values of selecting and rejecting the current record are, respectively,
	\begin{align*}
		g_i^{[\ell]}(x)&:=x^{N-i}+\sum_{j=i+1}^{N}x^{j-i-1}
			\int_x^1V_j^{[\ell-1]}(y)\,dy,\notag\\
		c_i^{[\ell]}(x)&:=\sum_{j=i+1}^{N}x^{j-i-1}
			\int_x^1V_j^{[\ell]}(y)\,dy.
	\end{align*}
Hence
	\begin{align*}
		V_N^{[\ell]}(x)&=1,\qquad \ell\ge1,\\
		V_i^{[\ell]}(x)&=\max\{g_i^{[\ell]}(x),c_i^{[\ell]}(x)\},
			\qquad i=1,\ldots,N-1.
	\end{align*}
In the notation of Section~\ref{sec:framework}, $g_i^{[\ell]}$ is the augmented
	reward $g^{[\ell]}$.
Define its one-step look-ahead difference by
	\begin{align*}
		G_i^{[\ell]}(x):=g_i^{[\ell]}(x)-\sum_{j=i+1}^{N}x^{j-i-1} \int_x^1g_j^{[\ell]}(y)\,dy
			=x^{N-i}\bigl(1-H_i^{[\ell]}(x)\bigr),
	\end{align*}
	with $H_N^{[\ell]}(x):=0$.
The base function $H_i^{[1]}$ is given by \eqref{full_single_H}.
For $\ell=2,\ldots,m$, Corollary~\ref{cor:framework-recursion} yields
	\begin{align}
		H_i^{[\ell]}(x)&=H_i^{[1]}(x)+\sum_{j=i+1}^{N}\frac{1}{x^{N-j+1}}
			\int_{\max\{x,x_j^{[\ell-1]}\}}^1
			y^{N-j}\bigl(H_j^{[\ell-1]}(y)-1\bigr)\,dy\notag\\
		&=\sum_{j=i+1}^{N}\frac{1}{x^{N-j+1}}
			\left[ \int_x^{\max\{x,x_j^{[\ell-1]}\}}y^{N-j}\,dy
			+\int_{\max\{x,x_j^{[\ell-1]}\}}^1 y^{N-j}H_j^{[\ell-1]}(y)\,dy\right].
			\label{full_H_recursion}
	\end{align}
For every $\ell\ge1$, define
	\begin{align}\label{full_multiple_threshold}
		x_i^{[\ell]}:=\inf\{x\in(0,1]:H_i^{[\ell]}(x)\le1\},\qquad i=1,\ldots,N,
	\end{align}
	where $x_N^{[\ell]}=0$.
The infimum may equal zero.
If $x_i^{[\ell]}>0$, it is the unique solution of $H_i^{[\ell]}(x)=1$.
%%%%%%%%%%%%%%%%%%%%%%%%%%%%%%%%%%%%%%%%%%%%%%%
\begin{theorem}[Ano~\cite{anobook}]\label{th_full_multiple}
Let $1\le m\le N$.
The functions defined by \eqref{full_single_H} and \eqref{full_H_recursion} satisfy,  
	for every $\ell=1,\ldots,m$,
	\begin{align*}
		0=x_N^{[\ell]}\le x_{N-1}^{[\ell]} \le\cdots\le x_1^{[\ell]} \le1.
	\end{align*}
Define the stopping times recursively by
	\begin{align}
		\tau_*^{[m]}&:=\inf\{i\in\Na:X_i=M_i,\ X_i\ge x_i^{[m]}\},\notag\\
		\tau_*^{[\ell]}&:=\inf\{i\in\Na:\tau_*^{[\ell+1]}<i,\
			X_i=M_i,\ X_i\ge x_i^{[\ell]}\}, \qquad \ell=m-1,\ldots,1,
			\label{full_multiple_tau}
	\end{align}
	with $\inf\varnothing:=\partial$.
Then $\vec\tau_*^{[m]}=(\tau_*^{[m]},\ldots,\tau_*^{[1]})$ is an optimal
	multiple stopping vector.
\end{theorem}
%%%%%%%%%%%%%%%%%%%%%%%%%%%%%%%%%%%%%%%%%%%%%%%
\begin{proof}
We prove by induction on $\ell$ that $H_i^{[\ell]}(x)$ is nonnegative
	and nonincreasing in both $x$ and $i$.
The assertion for $\ell=1$ follows from \eqref{full_single_H}.

Suppose it holds at level $\ell-1$.
Then the level-$(\ell-1)$ stopping
	set $\{(j,y):y\ge x_j^{[\ell-1]}\}$ is preserved under every record
	transition $(i,x)\mapsto(j,y)$ with $j>i$ and $y>x$, so the problem is
	monotone at level $\ell-1$, and Corollary~\ref{cor:framework-recursion} identifies the function defined by
	\eqref{full_H_recursion} with the level-$\ell$ one-step look-ahead
	function, that is, $G_i^{[\ell]}(x)=x^{N-i}(1-H_i^{[\ell]}(x))$.
For $j=1,\ldots,N$, put
	\begin{align*}
		Q_j^{[\ell-1]}(y):=\begin{cases}
			1,&0<y<x_j^{[\ell-1]},\\
			H_j^{[\ell-1]}(y),&x_j^{[\ell-1]}\le y\le1.
		\end{cases}
	\end{align*}
Then \eqref{full_H_recursion} can be written as
	\begin{align}\label{full_H_Q}
		H_i^{[\ell]}(x)=\sum_{j=i+1}^{N}x^{-\nu_j} \int_x^1y^{\nu_j-1}Q_j^{[\ell-1]}(y)\,dy,
			\qquad \nu_j:=N-j+1.
	\end{align}
The induction hypothesis and the definition of the threshold imply
	$Q_j^{[\ell-1]}\ge0$.
Thus every summand in \eqref{full_H_Q} is nonnegative.
Moreover, at points of differentiability,
	\begin{align*}
		\frac{d}{dx}\left(x^{-\nu_j}\int_x^1y^{\nu_j-1}Q_j^{[\ell-1]}(y)\,dy\right)
			=-\nu_jx^{-\nu_j-1}\int_x^1y^{\nu_j-1}Q_j^{[\ell-1]}(y)\,dy
			-\frac{Q_j^{[\ell-1]}(x)}{x}\le0.
	\end{align*}
Continuity then shows that each summand is nonincreasing on $(0,1]$.
Also, \eqref{full_H_Q} gives
	\begin{align*}
		H_i^{[\ell]}(x)=x^{-(N-i)}\int_x^1y^{N-i-1}Q_{i+1}^{[\ell-1]}(y)\,dy
			+H_{i+1}^{[\ell]}(x) \ge H_{i+1}^{[\ell]}(x).
	\end{align*}
Finally, $H_i^{[\ell]}(1)=0$.
Moreover, wherever $H_i^{[\ell]}(x)>0$, at least one summand in
	\eqref{full_H_Q} is strictly positive, so that the first term of its
	derivative above is strictly negative; hence $H_i^{[\ell]}$ is strictly
	decreasing wherever it is positive, which justifies the uniqueness
	assertion following \eqref{full_multiple_threshold}.
Hence the set in \eqref{full_multiple_threshold} is an upper interval and the stopping
	region is preserved under every subsequent record transition.
The problem is therefore monotone at every level, and
	Theorem~\ref{th:framework-ola} gives the recursively defined optimal
	vector \eqref{full_multiple_tau}.
Notice that this argument permits
	$x_i^{[\ell]}=0$; a positive solution of
	$H_i^{[\ell]}(x)=1$ need not exist near the terminal date when several
	selection opportunities remain.
\end{proof}
%%%%%%%%%%%%%%%%%%%%%%%%%%%%%%%%%%%%%%%%%%%%%%%
\begin{corollary}[Ano~\cite{anobook}]\label{corollary35}
For every $i=1,\ldots,N$ and $\ell=2,\ldots,m$,
	\begin{align*}
		0\le x_i^{[\ell]}\le x_i^{[\ell-1]}\le\cdots\le x_i^{[1]}\le1.
	\end{align*}
Thus an additional selection opportunity can only enlarge the stopping region.
\end{corollary}
%%%%%%%%%%%%%%%%%%%%%%%%%%%%%%%%%%%%%%%%%%%%%%%
\begin{proof}
From Corollary~\ref{cor:framework-recursion},
	\begin{align}\label{full_G_recursion}
		G_i^{[\ell]}(x)=G_i^{[1]}(x)+\sum_{j=i+1}^{N}x^{j-i-1}
			\int_{\max\{x,x_j^{[\ell-1]}\}}^1G_j^{[\ell-1]}(y)\,dy.
	\end{align}
For $\ell=2$, the integral is taken over the stopping region of the
	level-one problem, so $G_i^{[2]}(x)\ge G_i^{[1]}(x)$.
Suppose $G_j^{[\ell]}(y)\ge G_j^{[\ell-1]}(y)$ for all $j,y$.
Then $x_j^{[\ell]}\le x_j^{[\ell-1]}$.
Subtracting two consecutive instances of \eqref{full_G_recursion}, and splitting the larger
	integration interval at $\max\{x,x_j^{[\ell-1]}\}$, shows that
	$G_i^{[\ell+1]}(x)-G_i^{[\ell]}(x)$ is the sum of
	\begin{itemize}\renewcommand{\labelitemi}{$\bullet$}
		\item integrals of $G_j^{[\ell]}$ over points in its stopping region,
			and
		\item integrals of $G_j^{[\ell]}-G_j^{[\ell-1]}$ over the common part
			of the two regions.
	\end{itemize}
Both types are nonnegative.
Hence $G_i^{[\ell+1]}(x)\ge G_i^{[\ell]}(x)$, completing the induction and
	proving the threshold ordering.
\end{proof}

Table~\ref{tab:full_thresholds} gives the thresholds obtained from
	\eqref{full_single_H} and \eqref{full_H_recursion} when $N=10$.
\begin{table}[H]
 \begin{center}
  \small
 \begin{tabular}{|c|c|c|c|c|c|c|c|c|c|c|}
 \hline
 $i$ & 1 & 2 & 3 & 4 & 5 & 6 & 7 & 8 & 9 & 10 \\
 \hline
 $x_i^{[1]}$ & 0.9160 & 0.9063 & 0.8939 & 0.8778 & 0.8559 & 0.8246 & 0.7758 & 0.6899 & 0.5000 & 0 \\
 \hline
 $x_i^{[2]}$ & 0.8361 & 0.8172 & 0.7933 & 0.7623 & 0.7202 & 0.6605 & 0.5676 & 0.4082 & 0 & 0 \\
 \hline
 $x_i^{[3]}$ & 0.7457 & 0.7169 & 0.6808 & 0.6342 & 0.5715 & 0.4830 & 0.3496 & 0 & 0 & 0 \\
 \hline
 \end{tabular}
 \caption{Threshold values for the full-information best-choice problem
          with $N=10$.}\label{tab:full_thresholds}
 \end{center}
\end{table}

For a single selection opportunity, the optimal winning probability
	converges to approximately $0.580164$ as $N\to\infty$
	(Gilbert and Mosteller~\cite{gilbertmosteller}).
For $m\ge2$, the finite-horizon rule is explicitly determined by
	\eqref{full_H_recursion}; the corresponding asymptotic thresholds and
	winning probabilities are derived in the next subsection.
%%%%%%%%%%%%%%%%%%%%%%%%%%%%%%%%%%%%%%%%%%%%%%%
\subsection{Asymptotic thresholds and winning probabilities}
\label{subsubsec:full_information_asymptotics}
%%%%%%%%%%%%%%%%%%%%%%%%%%%%%%%%%%%%%%%%%%%%%%%
\subsubsection{Planar Poisson process}
%%%%%%%%%%%%%%%%%%%%%%%%%%%%%%%%%%%%%%%%%%%%%%%
For a single stopping opportunity, the Poisson embedding of the
	full-information best-choice problem was developed by
	Gnedin~\cite{gnedin1996}, and an explicit expression for the limiting
	winning probability was obtained by Gnedin and Miretskiy~\cite{gnedinmiretskiy}.
Further one-choice problems for the planar Poisson process are treated in
	Gnedin~\cite{gnedin2004}.
We now extend the scaling equations
	recursively to multiple stopping opportunities.

Following Gnedin~\cite{gnedin1996}, we first explain, in terms of a limiting planar
	point process, why the fixed-horizon problem has a Poisson scaling
	limit and which one-dimensional state variable governs the limit.
Attach to the $i$th observation the planar point
	\begin{align*}
		\Bigl(\frac iN,\ Y_{i,N}\Bigr),
			\qquad
		Y_{i,N}:=\frac{1}{N(1-X_i)}\in(0,\infty),
			\qquad i=1,\ldots,N,
	\end{align*}
	and let
	\begin{align*}
		\Pi_N:=\sum_{i=1}^N\delta_{(i/N,\,Y_{i,N})}
	\end{align*}
	be the associated point process on $[0,1]\times(0,\infty)$.
Here, $\delta_{(t,y)}$ denotes the Dirac measure
	at $(t,y)$, so that $\Pi_N(A)$ counts the
	number of observation points falling in a Borel set $A$.
The map $x\mapsto 1/(N(1-x))$ is increasing, so records of $(X_i)$ are exactly
	records of $(Y_{i,N})$, and the overall maximum is preserved.
To identify the limiting intensity, recall that $X_i\sim U(0,1)$.
For each fixed $y>0$ and $N>1/y$,
	\begin{align*}
		P(Y_{i,N}>y)
			&=P\left(X_i>1-\frac{1}{Ny}\right)=\frac{1}{Ny}.
	\end{align*}
More generally, the exact tail probability is
	$P(Y_{i,N}>y)=\min\{1,1/(Ny)\}$.
Thus, for $h>0$ and $N>1/y$,
	\begin{align}
		P(y<Y_{i,N}\le y+h)
			&=\frac1N\left(\frac1y-\frac1{y+h}\right)
			\sim\frac{h}{Ny^2}\qquad(h\downarrow0).
		\label{P(y<Y<y+h)}
	\end{align}
The time coordinates $i/N$ are spaced by $1/N$.
For $0\le t<t+dt\le1$ and $y>0$, consider the planar rectangle
	\begin{align*}
		R=(t,t+dt]\times(y,y+dy].
	\end{align*}
Let
	\begin{align*}
		k_N:=\#\left\{i:t<\frac{i}{N}\le t+dt\right\}
	\end{align*}
	be the number of observation times in the time interval $(t,t+dt]$.
Then
	\begin{align*}
		\frac{k_N}{N}\longrightarrow dt\qquad(N\to\infty).
	\end{align*}
On the other hand, for all sufficiently large $N$, the probability that
	an observation point falls in the height interval $(y,y+dy]$ is given
	by \eqref{P(y<Y<y+h)}.
Hence the expected number of observation points in the rectangle $R$ is
	\begin{align*}
		E[\Pi_N(R)]&=\sum_{\substack{i:\\
			t<i/N\le t+dt}}P(y<Y_{i,N}\le y+dy)\\
		&=\frac{k_N}{N}
			\left(\frac1y-\frac1{y+dy}\right).
	\end{align*}
Letting $N\to\infty$, we obtain
	\begin{align*}
		\lim_{N\to\infty}E[\Pi_N(R)]
			&=dt\left(\frac1y-\frac1{y+dy}\right)\\
			&=\frac{dt\,dy}{y(y+dy)}.
	\end{align*}
In particular, when $dy$ is small, this expectation is approximated by
	$dt\,dy/y^2$.
Therefore the intensity measure of the limiting Poisson point process
	is identified as
	\begin{align*}
		\mu(dt\,dy)=\frac{dt\,dy}{y^2}.
	\end{align*}
Let $\Pi$ be the Poisson point process on $[0,1]\times(0,\infty)$ with
	this intensity measure $\mu(dt\,dy)$.
Since $\mu([a,b]\times[c,\infty))=(b-a)/c<\infty$ for every $c>0$, the
	process $\Pi$ has finitely many points above any positive level but
	infinitely many points accumulating at $y=0$; this is the planar
	analogue of the fact that only the largest observations matter.

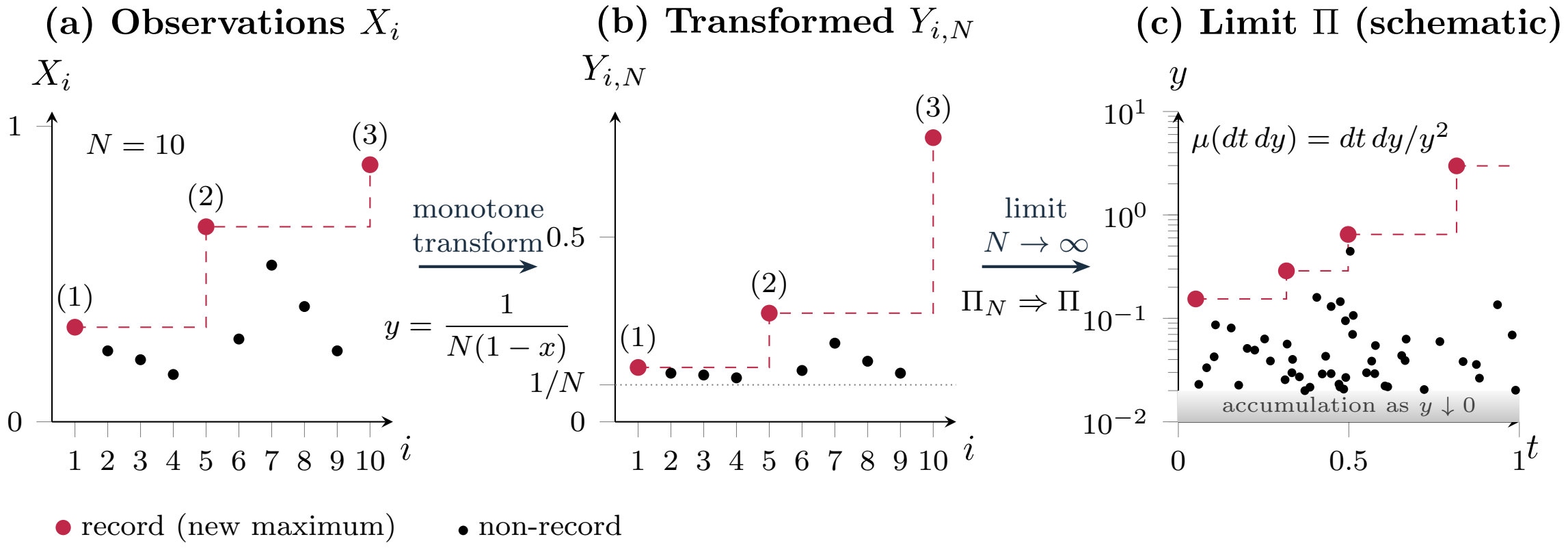
\begin{figure}[tbp]
 \centering
\begin{tikzpicture}[font=\small]
  \definecolor{pppnavy}{RGB}{27,47,66}
  \definecolor{pppred}{RGB}{192,40,73}
  \pgfplotsset{
    pppaxis/.style={scale only axis,width=3.3cm,height=3.0cm,
      axis lines=left,tick align=outside,
      tick label style={font=\scriptsize},label style={font=\small},
      every axis title/.style={at={(0.5,1)},above=15pt,anchor=south,font=\small\bfseries},
      clip=false},
    rec/.style={only marks,mark=*,mark size=2.1pt,color=pppred},
    nonrec/.style={only marks,mark=*,mark size=1.3pt,color=black},
    stair/.style={no marks,dashed,thin,color=pppred}}
  \begin{axis}[pppaxis,name=pa,title={(a) Observations $X_i$},
    xmin=0.3,xmax=10.7,ymin=0,ymax=1.05,xtick={1,...,10},ytick={0,1},
    xlabel={$i$},ylabel={$X_i$},
    xlabel style={at={(1,0)},anchor=north west,xshift=-2pt},
    ylabel style={rotate=-90,at={(0,1)},anchor=south,yshift=2pt}]
    \addplot[stair] coordinates {(1,0.32) (5,0.32) (5,0.66) (10,0.66) (10,0.87)};
    \addplot[nonrec] coordinates {(2,0.2400) (3,0.2100) (4,0.1600) (6,0.2800) (7,0.5300) (8,0.3900) (9,0.2400)};
    \addplot[rec] coordinates {(1,0.3200) (5,0.6600) (10,0.8700)};
    \node[font=\scriptsize,above] at (axis cs:1,0.32) {(1)};
    \node[font=\scriptsize,above] at (axis cs:5,0.66) {(2)};
    \node[font=\scriptsize,above] at (axis cs:10,0.87) {(3)};
    \node[font=\scriptsize,anchor=north west] at (axis cs:0.9,1.02) {$N=10$};
  \end{axis}
  \begin{axis}[pppaxis,name=pb,at={($(pa.east)+(2.15cm,0)$)},anchor=west,
    title={(b) Transformed $Y_{i,N}$},
    xmin=0.3,xmax=10.7,ymin=0,ymax=0.84,xtick={1,...,10},
    ytick={0,0.1,0.5},yticklabels={$0$,$1/N$,$0.5$},
    xlabel={$i$},ylabel={$Y_{i,N}$},
    xlabel style={at={(1,0)},anchor=north west,xshift=-2pt},
    ylabel style={rotate=-90,at={(0,1)},anchor=south,yshift=2pt}]
    \addplot[no marks,densely dotted,gray] coordinates {(0.3,0.1) (10.7,0.1)};
    \addplot[stair] coordinates {(1,0.1471) (5,0.1471) (5,0.2941) (10,0.2941) (10,0.7692)};
    \addplot[nonrec] coordinates {(2,0.1316) (3,0.1266) (4,0.1190) (6,0.1389) (7,0.2128) (8,0.1639) (9,0.1316)};
    \addplot[rec] coordinates {(1,0.1471) (5,0.2941) (10,0.7692)};
    \node[font=\scriptsize,above] at (axis cs:1,0.1471) {(1)};
    \node[font=\scriptsize,above] at (axis cs:5,0.2941) {(2)};
    \node[font=\scriptsize,above] at (axis cs:10,0.7692) {(3)};
  \end{axis}
  \begin{semilogyaxis}[pppaxis,name=pc,at={($(pb.east)+(2.15cm,0)$)},anchor=west,
    title={(c) Limit $\Pi$ (schematic)},
    xmin=0,xmax=1,ymin=0.01,ymax=10,xtick={0,0.5,1},
    ytick={0.01,0.1,1,10},
    xlabel={$t$},ylabel={$y$},
    xlabel style={at={(1,0)},anchor=north west,xshift=-2pt},
    ylabel style={rotate=-90,at={(0,1)},anchor=south,yshift=2pt}]
    \fill[bottom color=gray!45,top color=gray!5] (axis cs:0,0.01) rectangle (axis cs:1,0.02);
    \node[font=\tiny,text=black!75] at (axis cs:0.5,0.0142)
      {accumulation as $y\downarrow0$};
    \addplot[stair] coordinates {(0.051,0.1541) (0.317,0.1541) (0.317,0.2880) (0.498,0.2880) (0.498,0.6481) (0.816,0.6481) (0.816,2.9804) (1.000,2.9804)};
    \addplot[only marks,mark=*,mark size=1.0pt,color=black] coordinates {(0.060,0.0230) (0.083,0.0333) (0.105,0.0425) (0.109,0.0865) (0.155,0.0807) (0.177,0.0226) (0.202,0.0512) (0.224,0.0493) (0.253,0.0632) (0.270,0.0387) (0.313,0.0255) (0.319,0.0564) (0.333,0.0298) (0.335,0.0401) (0.355,0.0272) (0.371,0.0200) (0.386,0.0216) (0.406,0.1595) (0.422,0.0290) (0.432,0.0430) (0.448,0.1302) (0.448,0.0292) (0.471,0.0231) (0.474,0.0217) (0.475,0.1451) (0.485,0.0207) (0.490,0.0948) (0.491,0.0268) (0.504,0.4449) (0.511,0.0700) (0.513,0.1067) (0.552,0.0298) (0.567,0.0386) (0.576,0.0292) (0.578,0.0546) (0.606,0.0222) (0.614,0.0218) (0.655,0.0437) (0.665,0.0391) (0.668,0.0630) (0.721,0.0205) (0.767,0.0596) (0.835,0.0382) (0.874,0.0358) (0.883,0.0264) (0.936,0.1354) (0.979,0.0690) (0.989,0.0202)};
    \addplot[rec] coordinates {(0.051,0.1541) (0.317,0.2880) (0.498,0.6481) (0.816,2.9804)};
    \node[font=\scriptsize,anchor=north west,fill=white,inner sep=1.5pt]
      at (axis cs:0.02,9) {$\mu(dt\,dy)=dt\,dy/y^2$};
  \end{semilogyaxis}
  \draw[-{Stealth[length=5pt]},thick,pppnavy] ($(pa.east)+(0.25cm,0cm)$) -- ($(pb.west)+(-0.75cm,0cm)$)
    node[midway,above,font=\scriptsize,align=center] {monotone\\transform};
  \node[font=\scriptsize] at ($(pa.east)!0.5!(pb.west)+(-0.25cm,-0.6cm)$) {$y=\dfrac{1}{N(1-x)}$};
  \draw[-{Stealth[length=5pt]},thick,pppnavy] ($(pb.east)+(0.25cm,0cm)$) -- ($(pc.west)+(-0.85cm,0cm)$)
    node[midway,above,font=\scriptsize,align=center] {limit\\$N\to\infty$};
  \node[font=\scriptsize,align=center] at ($(pb.east)!0.5!(pc.west)+(-0.45cm,-0.35cm)$) {$\Pi_N\Rightarrow\Pi$};
  \node[anchor=north west,font=\scriptsize] (leg) at ($(pa.south west)+(-0.1cm,-0.75cm)$)
    {\tikz\fill[pppred] (0,0) circle (2.1pt);\ record (new maximum)\qquad
     \tikz\fill[black] (0,0) circle (1.3pt);\ non-record};
\end{tikzpicture}
 \caption{Embedding the observations of the full-information
 	best-choice problem into a planar point process.  
	(a) A sample of $N=10$ observations $X_i$.  
	(b) The same sample after the increasing
 		transformation $Y_{i,N}=1/\{N(1-X_i)\}$; all values satisfy
 		$Y_{i,N}\ge1/N$.  
	(c) A schematic realization of the limiting Poisson
 		process $\Pi$ with intensity $\mu(dt\,dy)=dt\,dy/y^2$, restricted to
 		$y\ge0.02$ and shown on a logarithmic vertical scale; its points
 		accumulate as $y\downarrow0$.  
		Records are shown in red and the running maximum by the dashed line.}
 \label{fig:full_ppp_embedding}
\end{figure}

Figure~\ref{fig:full_ppp_embedding} illustrates this construction.
Panels (a) and (b) show the same sample of $N=10$ observations and
	their transformed values.
Since the transformation is strictly
	increasing, the records (red) and the running maximum (dashed) are the
	same in both panels, and every transformed value satisfies
	$Y_{i,N}\ge1/N$.
Panel (c) is a schematic realization of the limiting
	Poisson process $\Pi$ in the time--value plane, with the vertical
	coordinate on a logarithmic scale and only the points with $y\ge0.02$
	drawn; it is not the limit of the particular sample in (a) and (b).
The points of $\Pi$ accumulate as $y\downarrow0$, whereas above every fixed
	positive level only finitely many points remain.
Since records are determined by the higher points only, the red points in (c) are exactly
	the records of $\Pi$ above the displayed level.

\begin{figure}[tbp]
 \centering
\begin{tikzpicture}[font=\scriptsize,
    ptitle/.style={font=\footnotesize\bfseries,text width=4.9cm,align=flush center,inner sep=3pt},
    box/.style={draw=gray!70,rounded corners=2pt,text width=4.62cm,align=flush center,inner sep=2.5pt,fill=white},
    keybox/.style={box,draw=pppred!80!black,fill=pppred!6},
    bluebox/.style={box,draw=pppblue!80!black,fill=pppblue!7},
    flow/.style={-{Stealth[length=5pt]},thick,pppnavy},
    ax/.style={-{Stealth[length=4pt]},thin}]
  \definecolor{pppnavy}{RGB}{27,47,66}
  \definecolor{pppred}{RGB}{192,40,73}
  \definecolor{pppblue}{RGB}{41,109,145}
  \definecolor{ppporange}{RGB}{232,140,40}
  \begin{scope}[shift={(0,0)}]
    \node[ptitle] (ta) at (2.55,0) {(a) Counts in a rectangle};
    \begin{scope}[shift={(0.35,-3.75)}]
      \shade[bottom color=pppred!32,top color=white] (1.4,1.1) rectangle (3.1,3.05);
      \draw[dashed,gray] (0,1.1) -- (4.2,1.1);
      \draw[dashed,gray] (1.4,0) -- (1.4,3.05);
      \draw[dashed,gray] (3.1,0) -- (3.1,3.05);
      \draw[pppred!80!black,thick] (1.4,1.1) -- (3.1,1.1);
      \draw[-{Stealth[length=4pt]},pppred!80!black] (2.25,2.35) -- (2.25,3.0);
      \node[pppred!80!black,anchor=west] at (2.3,2.72) {$y\to\infty$};
      \node[pppred!80!black] at (1.72,2.75) {$R$};
      \draw[ax] (0,0) -- (4.45,0);
      \draw[ax] (0,0) -- (0,3.25) node[above] {$y$};
      \node[below] at (0,0) {$0$};
      \node[below] at (1.4,0) {$a$};
      \node[below] at (3.1,0) {$b$};
      \node[left] at (0,1.1) {$c$};
      \node[below left] at (4.45,0) {$t=i/N$};
      \foreach \x/\y in {0.3/2.2,0.6/2.6,0.45/1.6,0.35/0.55,0.75/0.3,1.8/0.5,2.3/0.35,2.8/0.7,3.5/0.45,3.85/0.8,3.6/2.1,3.95/1.5,1.05/0.8}
        \fill (\x,\y) circle (1.5pt);
      \foreach \x/\y in {1.7/1.65,2.0/1.4,2.45/1.9,2.85/1.55,1.9/2.25}
        \fill[pppred] (\x,\y) circle (1.7pt);
    \end{scope}
    \node[keybox,below=1.05cm of ta.south,yshift=-3.1cm] (a1)
      {$\Pi_N(R)$: number of indices with\\ $i/N\in(a,b]$ and $Y_{i,N}\ge c$};
    \node[box,below=0.2cm of a1] (a2)
      {$Y_{i,N}\ge c\iff X_i\ge1-1/(Nc)$};
    \node[box,below=0.2cm of a2] (a3)
      {For $N>1/c$ each index is counted\\ with probability $1/(Nc)$, so\\ $\Pi_N(R)\sim\mathrm{Bin}\bigl(\lfloor Nb\rfloor-\lfloor Na\rfloor,\tfrac{1}{Nc}\bigr)$};
    \node[keybox,below=0.45cm of a3] (a4)
      {$\Pi_N(R)\Rightarrow\mathrm{Poisson}(\mu(R))$,\\ $\mu(R)=(b-a)/c$};
    \draw[flow] (a3.south) -- (a4.north);
  \end{scope}
  \begin{scope}[shift={(5.2,0)}]
    \node[ptitle] (tb) at (2.55,0) {(b) Multinomial splitting};
    \begin{scope}[shift={(0.35,-3.75)}]
      \fill[ppporange!30] (1.4,0.9) rectangle (3.1,1.9);
      \shade[bottom color=pppred!32,top color=white] (1.4,1.9) rectangle (3.1,3.05);
      \draw[dashed,gray] (0,0.9) -- (3.1,0.9);
      \draw[dashed,gray] (0,1.9) -- (3.1,1.9);
      \draw[dashed,gray] (1.4,0) -- (1.4,3.05);
      \draw[dashed,gray] (3.1,0) -- (3.1,3.05);
      \draw[-{Stealth[length=4pt]},pppred!80!black] (2.25,2.45) -- (2.25,3.0);
      \node[ppporange!70!black] at (1.7,1.65) {$N_1$};
      \node[pppred!80!black] at (1.7,2.75) {$N_2$};
      \draw[decorate,decoration={brace,amplitude=3pt}] (3.2,1.88) -- (3.2,0.92)
        node[midway,right=3pt] {$\dfrac{1}{Nc}-\dfrac{1}{Nc'}$};
      \draw[decorate,decoration={brace,amplitude=3pt}] (3.2,3.0) -- (3.2,1.92)
        node[midway,right=3pt] {$\dfrac{1}{Nc'}$};
      \draw[ax] (0,0) -- (4.45,0);
      \draw[ax] (0,0) -- (0,3.25) node[above] {$y$};
      \node[below] at (0,0) {$0$};
      \node[below] at (1.4,0) {$a$};
      \node[below] at (3.1,0) {$b$};
      \node[left] at (0,0.9) {$c$};
      \node[left] at (0,1.9) {$c'$};
      \node[below left] at (4.45,0) {$t=i/N$};
      \foreach \x/\y in {0.3/2.3,0.6/2.7,0.45/1.4,0.35/0.5,0.8/0.25,1.8/0.45,2.35/0.3,2.8/0.6,3.6/0.4,3.9/0.75,0.9/1.1}
        \fill (\x,\y) circle (1.5pt);
      \foreach \x/\y in {1.75/1.2,2.2/1.35,2.6/1.1,2.8/1.6}
        \fill[ppporange] (\x,\y) circle (1.7pt);
      \foreach \x/\y in {2.0/2.2,2.55/2.5,2.85/2.1}
        \fill[pppred] (\x,\y) circle (1.7pt);
    \end{scope}
    \node[keybox,below=1.05cm of tb.south,yshift=-3.1cm] (b1)
      {$N_1=\Pi_N((a,b]\times[c,c'))$\\ $N_2=\Pi_N((a,b]\times[c',\infty))$};
    \node[box,below=0.2cm of b1] (b2)
      {For $N>1/c$, the counts of the\\ $\lfloor Nb\rfloor-\lfloor Na\rfloor$ indices in $[c,c')$,\\ in $[c',\infty)$ and below $c$\\ are multinomial};
    \node[bluebox,below=0.45cm of b2] (b3) {multinomial $\to$\\ independent Poisson limits};
    \node[keybox,below=0.2cm of b3] (b4)
      {$N_1\Rightarrow\mathrm{Poisson}\bigl((b-a)(\tfrac1c-\tfrac1{c'})\bigr)$\\ $N_2\Rightarrow\mathrm{Poisson}\bigl((b-a)/c'\bigr)$\\ independent};
    \node[box,below=0.2cm of b4] (b5)
      {Disjoint time intervals:\\ independent for every $N$,\\ since the $X_i$ are independent};
    \draw[flow] (b2.south) -- (b3.north);
  \end{scope}
  \begin{scope}[shift={(10.4,0)}]
    \node[ptitle] (tc) at (2.55,0) {(c) Convergence on strips};
    \begin{scope}[shift={(0.35,-3.75)}]
      \fill[pppblue!12] (0,0.8) rectangle (4.0,2.4);
      \draw[dashed,gray] (0,0.8) -- (4.0,0.8);
      \draw[dashed,gray] (0,2.4) -- (4.0,2.4);
      \draw[dashed,gray] (4.0,0) -- (4.0,2.4);
      \node[pppblue!80!black,anchor=south east] at (4.0,2.42) {$[0,1]\times[c,C]$};
      \draw[dashed,pppred,thick] (0.35,1.55) rectangle (1.2,2.1);
      \node[pppred] at (0.78,2.28) {$R_1$};
      \draw[dashed,pppred,thick] (1.65,0.95) rectangle (2.5,1.45);
      \node[pppred,anchor=west] at (2.52,1.2) {$R_2$};
      \draw[dashed,pppred,thick] (2.95,1.3) rectangle (3.55,2.25);
      \node[pppred,anchor=east] at (2.93,1.95) {$R_3$};
      \draw[ax] (0,0) -- (4.45,0);
      \draw[ax] (0,0) -- (0,3.25) node[above] {$y$};
      \node[below] at (0,0) {$0$};
      \node[below] at (4.0,0) {$1$};
      \node[left] at (0,0.8) {$c$};
      \node[left] at (0,2.4) {$C$};
      \node[below left] at (4.45,0) {$t$};
      \foreach \x/\y in {0.2/1.0,0.75/1.8,1.45/1.9,1.9/1.2,2.2/1.3,2.75/0.9,3.15/1.55,3.3/2.0,3.8/1.2,1.2/1.05}
        \fill (\x,\y) circle (1.5pt);
      \foreach \x/\y in {0.9/2.75,3.6/2.9,0.3/0.5,0.6/0.3,1.1/0.6,1.5/0.2,1.9/0.45,2.3/0.15,2.6/0.55,3.0/0.3,3.4/0.6,3.75/0.25,0.9/0.12,2.05/0.1,3.2/0.12}
        \fill[gray!55] (\x,\y) circle (1.2pt);
    \end{scope}
    \node[bluebox,below=1.05cm of tc.south,yshift=-3.1cm] (c1)
      {$\mu([0,1]\times[c,C])=\tfrac1c-\tfrac1C<\infty$:\\ a finite point measure on the strip};
    \node[box,below=0.2cm of c1] (c2)
      {Disjoint rectangles $R_r$ in the strip:\\ $(\Pi_N(R_r))_r\Rightarrow$ independent\\ $\mathrm{Poisson}(\mu(R_r))$ by (a), (b)};
    \node[box,below=0.2cm of c2] (c3)
      {Tightness:\\ $E\,\Pi_N([0,1]\times[c,C])=\tfrac1c-\tfrac1C$\\ for $N>1/c$};
    \node[keybox,below=0.45cm of c3] (c4)
      {$\Pi_N|_{[0,1]\times[c,C]}\Rightarrow\Pi|_{[0,1]\times[c,C]}$\\ as finite point measures; strips\\ exhaust $[0,1]\times(0,\infty)$, so\\ $\Pi_N\Rightarrow\Pi$ vaguely};
    \draw[flow] (c3.south) -- (c4.north);
  \end{scope}
  \begin{scope}[on background layer]
    \foreach \t/\l in {ta/a4,tb/b5,tc/c4}{
      \path let \p1=(\t.north), \p2=(b5.south) in
        node[draw=gray!60,rounded corners=3pt,fill=gray!3,
             minimum width=5.05cm,minimum height=\y1-\y2+0.3cm,anchor=north,inner sep=0pt]
        (fr\t) at ($(\t.north)+(0,0.12cm)$) {};
      \fill[gray!14,rounded corners=3pt] (fr\t.north west) rectangle ($(fr\t.north east |- \t.south)+(0,-0.02cm)$);
      \draw[gray!60,rounded corners=3pt] (fr\t.north west) rectangle (fr\t.south east);
    }
  \end{scope}
\end{tikzpicture}
 \caption{Proof sketch of Lemma~\ref{lemma:full_ppp_convergence}.
 	(a) For $N>1/c$, the count in $R=(a,b]\times[c,\infty)$, which is
 		unbounded in the $y$-direction, is binomial and converges to
		 $\operatorname{Poisson}(\mu(R))$.
 	(b) Disjoint value ranges within one time interval give multinomial
 		counts with independent Poisson limits; counts over disjoint time
 		intervals are independent already for finite $N$.
	 (c) On each strip $[0,1]\times[c,C]$, joint convergence of rectangle
 		counts together with tightness yields weak convergence of the
 		restricted finite point measures, and exhausting $[0,1]\times(0,\infty)$
		 by such strips gives vague convergence of $\Pi_N$.}
 \label{fig:full_ppp_convergence_proof}
\end{figure}
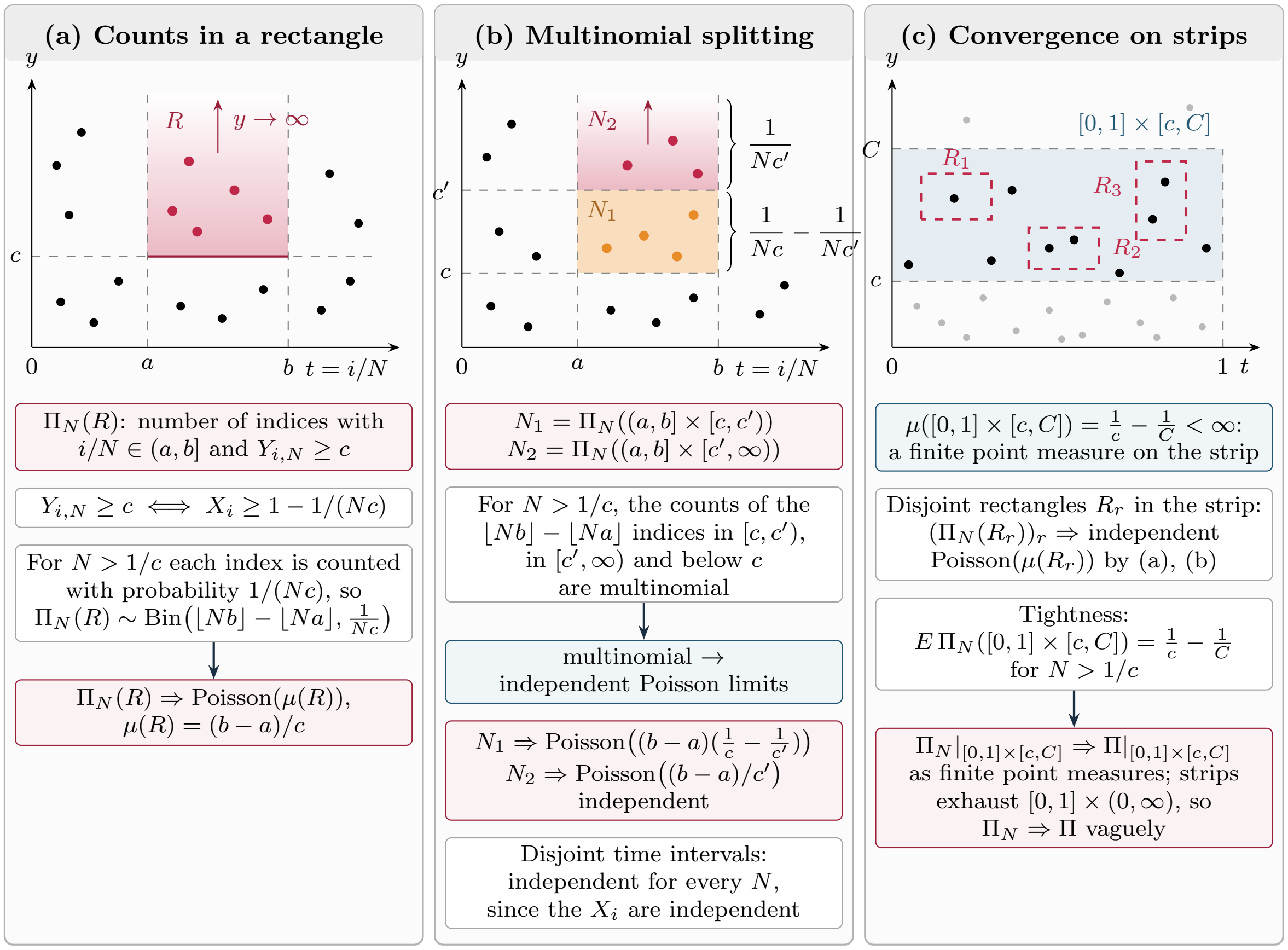

\medskip
Throughout, the space of locally finite point measures is equipped with
	the vague topology, that is, the topology of the convergence
	$\int f\,d\mu_n\to\int f\,d\mu$ for every continuous function $f$
	with compact support, and convergence in distribution of point
	processes refers to this topology.
%%%%%%%%%%%%%%%%%%%%%%%%%%%%%%%%%%%%%%%%%%%%%%%
\begin{lemma}%[Poisson approximation]
\label{lemma:full_ppp_convergence}
As $N\to\infty$, $\Pi_N\Rightarrow\Pi$ as point processes on
	$[0,1]\times(0,\infty)$.
More precisely, for every finite collection of pairwise disjoint
	rectangles
	\begin{align*}
		R_r=(a_r,b_r]\times[c_r,d_r),\qquad
		0\le a_r<b_r\le1,\quad 0<c_r<d_r\le\infty,
	\end{align*}
	the vector $(\Pi_N(R_1),\ldots,\Pi_N(R_q))$ converges in distribution
	to independent Poisson variables with means
	\begin{align*}
		\mu(R_r)=(b_r-a_r)\left(\frac1{c_r}-\frac1{d_r}\right),
			\qquad 1/\infty:=0.
	\end{align*}
In particular, for every $0<c<C<\infty$, the restrictions of $\Pi_N$
	and $\Pi$ to $[0,1]\times[c,C]$ converge in distribution as finite
	point processes.
\end{lemma}
%%%%%%%%%%%%%%%%%%%%%%%%%%%%%%%%%%%%%%%%%%%%%%%
Figure~\ref{fig:full_ppp_convergence_proof} illustrates the three steps of the argument: 
	the binomial--Poisson limit, multinomial splitting, and convergence on compact strips.

\begin{proof}[Proof of Lemma~\ref{lemma:full_ppp_convergence}]
\textit{(a) Counts in one rectangle.}
Fix $R=(a,b]\times[c,\infty)$ with $c>0$.
A point $(i/N,Y_{i,N})$ belongs to $R$ exactly when $a<i/N\le b$ and
	\begin{align*}
		Y_{i,N}\ge c\quad\Longleftrightarrow\quad
		X_i\ge1-\frac1{Nc}.
	\end{align*}
For $N>1/c$, the latter event has probability $1/(Nc)$.
Since $X_1,\ldots,X_N$ are i.i.d.\ uniform random variables, the
	indicators $\mathbf{1}_{\{Y_{i,N}\ge c\}}$ are independent Bernoulli
	random variables with success probability $1/(Nc)$.
Therefore $\Pi_N(R)$ is the sum of the $n_N$ independent Bernoulli
	random variables whose indices lie in the time interval $(a,b]$,
	that is, the number of successes in $n_N$ trials, and it has the
	binomial distribution $\operatorname{Bin}(n_N,1/(Nc))$.
Hence,
	with $n_N:=\lfloor Nb\rfloor-\lfloor Na\rfloor$,
	\begin{align*}
		\Pi_N(R)
			&=\sum_{\substack{1\le i\le N\\a<i/N\le b}}
			\mathbf1_{\{Y_{i,N}\ge c\}}
			\sim\operatorname{Bin}\left(n_N,\frac1{Nc}\right).
	\end{align*}
Since $1/(Nc)\to0$ and $n_N/(Nc)\to(b-a)/c$, the binomial--Poisson
	limit gives
	\begin{align*}
		\Pi_N(R)\Rightarrow\operatorname{Poisson}\left(\frac{b-a}{c}\right).
	\end{align*}
This mean equals $\mu(R)=\int_a^b\int_c^\infty y^{-2}\,dy\,dt=(b-a)/c$.

\medskip\noindent
\textit{(b) Joint convergence and independence.}
The numbers of points in disjoint time intervals are determined by
	non-overlapping groups of observations $X_i$.
Since the $X_i$ are independent, these numbers are independent for
	every $N$.
For rectangles with the same time interval but disjoint value ranges,
	consider
	\begin{align*}
		R_1=(a,b]\times[c,c'),\qquad
		R_2=(a,b]\times[c',\infty),\qquad 0<c<c'.
	\end{align*}
Let $N>1/c$, and fix one observation time $i/N$ in the time interval
	$(a,b]$.
Then the probabilities that the observation point $(i/N,Y_{i,N})$
	falls in $R_1$ and in $R_2$ are, respectively,
	\begin{align*}
		p_{1,N}=\frac1{Nc}-\frac1{Nc'},\qquad
		p_{2,N}=\frac1{Nc'}.
	\end{align*}
Thus $(\Pi_N(R_1),\Pi_N(R_2),n_N-\Pi_N(R_1)-\Pi_N(R_2))$
	has the multinomial distribution with $n_N$ trials and
	category probabilities
	$p_{1,N},p_{2,N},1-p_{1,N}-p_{2,N}$.

As $N\to\infty$, %
both $p_{1,N}$ and $p_{2,N}$ tend to zero, while
	\begin{align*}
		n_Np_{1,N}\to(b-a)\left(\frac1c-\frac1{c'}\right),\qquad
		n_Np_{2,N}\to\frac{b-a}{c'}.
	\end{align*}
The multinomial--Poisson limit therefore gives
	\begin{align*}
		(\Pi_N(R_1),\Pi_N(R_2))\Rightarrow(Z_1,Z_2),
	\end{align*}
	where $Z_1$ and $Z_2$ are independent Poisson variables with respective
	means $\mu(R_1)$ and $\mu(R_2)$.
The same argument applies when the value axis is divided into finitely
	many disjoint intervals.
Next, consider disjoint rectangles $R_1,\ldots,R_k$.
First, using all the endpoints of these rectangles, divide the time axis
	and the value axis each into finitely many intervals.
Each rectangle is then a union of smaller rectangles, which we call
	cells.
For cells in the same time interval, the value intervals are disjoint,
	so the above convergence of the multinomial distribution to
	independent Poisson distributions applies.
For a cell $B$, write $M_N(B)$ for the number of points in $B$.
For cells in different time intervals, these numbers are determined by
	different, independent observations $X_i$, and are therefore
	independent for each $N$.
Consequently, the variables $M_N(B)$, over all cells $B$, converge
	jointly to independent Poisson random variables.
Finally, summing $M_N(B)$ over the cells $B$ contained in each $R_j$,
	we obtain
	\begin{align*}
		\bigl(\Pi_N(R_1),\ldots,\Pi_N(R_k)\bigr)\Rightarrow(Z_1,\ldots,Z_k),
	\end{align*}
	where $Z_1,\ldots,Z_k$ are independent and
	\begin{align*}
		Z_j\sim\operatorname{Poisson}(\mu(R_j)),\qquad j=1,\ldots,k.
	\end{align*}

\medskip\noindent
\textit{(c) Weak convergence on compact strips.}
Fix $0<c<C<\infty$ and set $K_{c,C}:=[0,1]\times[c,C]$.
The intensity measure of this region is finite:
	\begin{align*}
		\mu(K_{c,C})&=\int_0^1\int_c^C\frac{1}{y^2}\,dy\,dt=\frac1c-\frac1C<\infty.
	\end{align*}
For all sufficiently large $N$,
	\begin{align*}
		E[\Pi_N(K_{c,C})]=\frac1c-\frac1C.
	\end{align*}
Hence, by Markov's inequality, for every $L>0$,
	\begin{align*}
		P(\Pi_N(K_{c,C})>L)\le\frac{1/c-1/C}{L}.
	\end{align*}
This means that the total numbers of points in the strip are tight.
Moreover, $K_{c,C}$ is compact, and so is the set of point measures on
	it with at most $L$ points.
Therefore the laws of the restricted point processes
	$\{\Pi_N|_{K_{c,C}}\}$ are tight.

We next show that the limit is the Poisson point process.
As shown in (b), the numbers of points in finitely many disjoint
	rectangles $A_1,\ldots,A_k$ converge jointly to independent Poisson
	random variables with means $\mu(A_i)$.
To deduce convergence of the whole point process from this, we use
	Laplace functionals.
For every nonnegative continuous function $f$ on $K_{c,C}$, set
\begin{align*}
	L_N(f):=E\left[\exp\left\{-\int_{K_{c,C}}f\,d\Pi_N\right\}\right].
\end{align*}
Since $K_{c,C}$ is compact, $f$ is uniformly continuous.
Hence, for every $\varepsilon>0$, we can partition $K_{c,C}$ into
	finitely many disjoint rectangles $A_1,\ldots,A_r$ and approximate
	$f$ by
\begin{align*}
	f_\varepsilon=\sum_{j=1}^r\alpha_j\mathbf1_{A_j},
	\qquad
	\sup_{K_{c,C}}|f-f_\varepsilon|\le\varepsilon,
\end{align*}
	where $\alpha_j\ge0$ and the boundaries of the rectangles are chosen
	to have $\mu$-measure zero.

By the joint convergence and independence in (b),
\begin{align*}
	L_N(f_\varepsilon)
	\longrightarrow
	\prod_{j=1}^r\exp\{-\mu(A_j)(1-e^{-\alpha_j})\}
	=\exp\left\{-\int_{K_{c,C}}(1-e^{-f_\varepsilon})\,d\mu\right\}.
\end{align*}
On the other hand, since $|e^{-u}-e^{-v}|\le|u-v|$ for $u,v\ge0$,
\begin{align*}
	|L_N(f)-L_N(f_\varepsilon)|
	&\le\varepsilon E[\Pi_N(K_{c,C})]\\
	&=\varepsilon\mu(K_{c,C}).
\end{align*}
Therefore, letting $N\to\infty$ and then $\varepsilon\to0$, we obtain
\begin{align*}
	L_N(f)\longrightarrow
	\exp\left\{-\int_{K_{c,C}}(1-e^{-f})\,d\mu\right\}.
\end{align*}
The right-hand side is the Laplace functional of the Poisson point
	process $\Pi$ with intensity measure $\mu$.
By the Laplace-functional criterion for convergence of point processes,
\begin{align*}
	\Pi_N|_{K_{c,C}}\xrightarrow[N\to\infty]{d}\Pi|_{K_{c,C}}.
\end{align*}
Here weak convergence means convergence in distribution in the space of
	finite point measures on the compact space $K_{c,C}$.

Finally, set $E=[0,1]\times(0,\infty)$.
The support of every nonnegative function $f\in C_c(E)$ is contained in
	$K_{c,C}$ for suitable $0<c<C<\infty$.
Hence, by the convergence of the restricted point processes shown above,
	the Laplace functionals converge for all nonnegative continuous
	functions with compact support on $E$.
Consequently,
\begin{align*}
	\Pi_N\xrightarrow[N\to\infty]{d}\Pi
\end{align*}
	holds with respect to the vague topology on locally finite point
	measures on $E$.
This proves the lemma.
\end{proof}
%%%%%%%%%%%%%%%%%%%%%%%%%%%%%%%%%%%%%%%%%%%%%%%
\subsubsection{Limiting DP equation and asymptotic thresholds}
%%%%%%%%%%%%%%%%%%%%%%%%%%%%%%%%%%%%%%%%%%%%%%%
A record of $\Pi$ at the point $(t,y)$ is the overall maximum if and
	only if the region
	\begin{align*}
    		Q(t,y):=(t,1]\times(y,\infty)
	\end{align*}
	contains no point of $\Pi$.
Since $\Pi(Q(t,y))$ is Poisson with mean
	\begin{align*}
    		\mu\bigl(Q(t,y)\bigr)=\frac{1-t}{y}=:z,
	\end{align*}
	the probability that the record at $(t,y)$ is the overall maximum is
	\begin{align*}
    		P\bigl(\Pi(Q(t,y))=0\bigr)=\frac{z^0e^{-z}}{0!}=e^{-z}.
	\end{align*}
The quantity $z$ is the expected number of future points
	exceeding the current record.
In the discrete problem the corresponding
	quantity at the record state $(i,x)$ is
	\begin{align}
		z=\frac{1-i/N}{Y_{i,N}}=(N-i)(1-x)\sim -(N-i)\log x,
			\label{full_ppp_z_discrete}
	\end{align}
	which motivates the scaling \eqref{full_asymptotic_scaling} below, with $n=N-i$.

The next record after $(t,y)$ is the first point of $\Pi$ in $Q(t,y)$.
Consider only the points of $\Pi$ whose values exceed $y$.
The expected number of such points in a short time interval
	$(s,s+ds]$ is
	\begin{align*}
		\mu\bigl((s,s+ds]\times(y,\infty)\bigr)
			=ds\int_y^\infty\frac{dv}{v^2}
			=ds\left[-\frac{1}{v}\right]_y^\infty
			=\frac{ds}{y}.
	\end{align*}
Therefore, the points of $\Pi$ whose values exceed $y$
	form a homogeneous Poisson process in time with rate
	$\lambda_y=1/y.$
Let $S$ be the arrival time of the next record, with $S=\infty$
	if no further record occurs before time $1$.
Since the points above $y$ form a homogeneous Poisson process
	with rate $1/y$, for $0\le w\le1-t$,
	\begin{align*}
		P(S-t>w)&=P\bigl(\Pi((t,t+w]\times(y,\infty))=0\bigr)=e^{-w/y}.
	\end{align*}
Thus the waiting time has an exponential density before the
	terminal time, and the arrival time has the unnormalized density
	\begin{align*}
		f_S(s)=\frac{1}{y}e^{-(s-t)/y},\qquad t<s\le1.
	\end{align*}
Indeed,
	\begin{align*}
		\int_t^1\frac{1}{y}e^{-(s-t)/y}\,ds=1-e^{-(1-t)/y}=1-e^{-z}.
	\end{align*}
The missing mass $e^{-z}$ is the probability that no next record
	appears before time $1$.
In other words, the density above is not yet conditioned on the
	existence of a next record.
Conditional on $S\le1$, its normalized density is
	\begin{align*}
		f_{S\mid S\le1}(s)=\frac{y^{-1}e^{-(s-t)/y}}{1-e^{-z}},\qquad t<s\le1.
	\end{align*}

Let $V$ denote the value of the next record when $S\le1$.
The value-coordinate density of the intensity measure is $v^{-2}$.
Hence, conditional on the appearance of a point above $y$,
	the value has density
	\begin{align*}
		f_V(v)=\frac{v^{-2}}{\displaystyle\int_y^\infty w^{-2}\,dw}
		=\frac{v^{-2}}{1/y}
		=\frac{y}{v^2},\qquad v>y.
	\end{align*}
By the independent marking property of the Poisson point process,
$S$ and $V$ are independent conditional on $S\le1$.

For a realization $(s,v)$ of the next record, define
	\begin{align*}
		z':=\frac{1-s}{v},\qquad
		r:=\frac{1-s}{y}\in(0,z),\qquad
		u:=\frac{y}{v}\in(0,1).
	\end{align*}
The transformation $s=1-yr$ gives
	\begin{align*}
		\left|\frac{ds}{dr}\right|=y,\qquad \frac{s-t}{y}=z-r.
	\end{align*}
Therefore the unnormalized density of $r$ is
	\begin{align*}
		f_R(r)=f_S(1-yr)\left|\frac{ds}{dr}\right|=e^{-(z-r)},\qquad 0<r<z.
	\end{align*}
Its total mass equals the probability that a next record occurs:
	\begin{align*}
		\int_0^z e^{-(z-r)}\,dr=1-e^{-z}.
	\end{align*}
On the other hand, $v=y/u$ and $|dv/du|=y/u^2$. 
Thus
	\begin{align*}
		f_U(u)=f_V(y/u)\left|\frac{dv}{du}\right|
			=\frac{y}{(y/u)^2}\frac{y}{u^2}=1,\qquad 0<u<1.
	\end{align*}
Consequently, conditional on the existence of a next record,
	$u$ is uniform on $(0,1)$ and is independent of $r$.
The new one-dimensional state is therefore
	\begin{align*}
		z'=\frac{1-s}{v}=\frac{1-s}{y}\frac{y}{v}=ru.
	\end{align*}

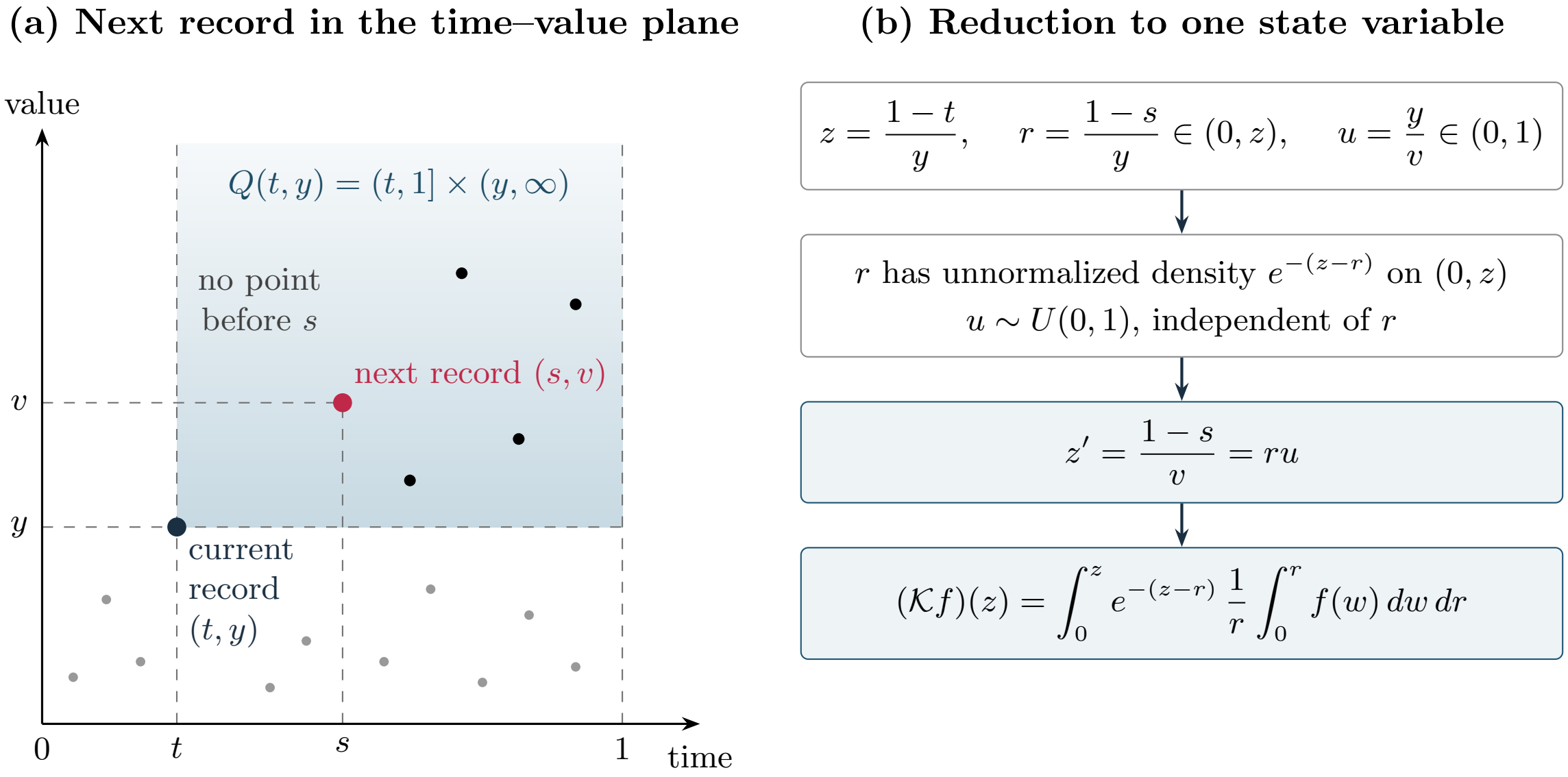
\begin{figure}[tbp]
 \centering
\begin{tikzpicture}[font=\footnotesize,
    ptitle/.style={font=\small\bfseries,inner sep=0pt},
    ax/.style={-{Stealth[length=5pt]},semithick},
    guide/.style={dashed,thin,black!55},
    box/.style={draw=black!45,rounded corners=2pt,fill=white,text width=7.0cm,
      align=flush center,inner sep=5pt},
    keybox/.style={box,draw=pppblue!80!black,fill=pppblue!8},
    flow/.style={-{Stealth[length=5pt]},thick,pppnavy}]
  \definecolor{pppnavy}{RGB}{27,47,66}
  \definecolor{pppred}{RGB}{192,40,73}
  \definecolor{pppblue}{RGB}{41,109,145}
  \begin{scope}[shift={(0,0)}]
    \node[ptitle] at (3.2,6.75) {(a) Next record in the time--value plane};
    \shade[bottom color=pppblue!26,top color=pppblue!4] (1.3,1.9) rectangle (5.6,5.6);
    \draw[guide] (1.3,0) -- (1.3,5.6);
    \draw[guide] (5.6,0) -- (5.6,5.6);
    \draw[guide] (0,1.9) -- (5.6,1.9);
    \draw[guide] (2.9,0) -- (2.9,3.1);
    \draw[guide] (0,3.1) -- (2.9,3.1);
    \node[pppblue!70!black] at (3.45,5.2) {$Q(t,y)=(t,1]\times(y,\infty)$};
    \node[align=center,text=black!75] at (2.1,4.1) {no point\\ before $s$};
    \draw[ax] (0,0) -- (6.35,0) node[below=2pt] {time};
    \draw[ax] (0,0) -- (0,5.75) node[above] {value};
    \node[below] at (0,0) {$0$};
    \node[below] at (1.3,0) {$t$};
    \node[below] at (2.9,0) {$s$};
    \node[below] at (5.6,0) {$1$};
    \node[left] at (0,1.9) {$y$};
    \node[left] at (0,3.1) {$v$};
    \foreach \x/\y in {3.55/2.35,4.05/4.35,4.6/2.75,5.15/4.05}
      \fill (\x,\y) circle (1.6pt);
    \foreach \x/\y in {0.3/0.45,0.62/1.2,0.95/0.6,2.2/0.35,2.55/0.8,3.3/0.6,3.75/1.3,4.25/0.4,4.7/1.05,5.15/0.55}
      \fill[black!40] (\x,\y) circle (1.3pt);
    \fill[pppnavy] (1.3,1.9) circle (2.6pt);
    \fill[pppred] (2.9,3.1) circle (2.6pt);
    \node[pppnavy,anchor=north west,align=left,inner sep=3pt] at (1.3,1.9) {current\\ record\\ $(t,y)$};
    \node[pppred,anchor=south west,inner sep=3pt] at (2.9,3.1) {next record $(s,v)$};
  \end{scope}
  \begin{scope}[shift={(7.25,0)}]
    \node[ptitle] at (3.75,6.75) {(b) Reduction to one state variable};
    \node[box,anchor=north] (b1) at (3.75,6.2)
      {$z=\dfrac{1-t}{y},\quad\ r=\dfrac{1-s}{y}\in(0,z),\quad\ u=\dfrac{y}{v}\in(0,1)$};
    \node[box,below=0.42cm of b1] (b2)
      {$r$ has unnormalized density $e^{-(z-r)}$ on $(0,z)$\\[2pt]
       $u\sim U(0,1)$, independent of $r$};
    \node[keybox,below=0.42cm of b2] (b3) {$z'=\dfrac{1-s}{v}=ru$};
    \node[keybox,below=0.42cm of b3] (b4)
      {$\displaystyle(\mathcal Kf)(z)=\int_0^z e^{-(z-r)}\,\frac1r\int_0^r f(w)\,dw\,dr$};
    \draw[flow] (b1.south) -- (b2.north);
    \draw[flow] (b2.south) -- (b3.north);
    \draw[flow] (b3.south) -- (b4.north);
  \end{scope}
\end{tikzpicture}
  \caption{Next-record transition in the limiting Poisson point process.
  	(a) The next record $(s,v)$ after the current record $(t,y)$ is the first
  	point of $\Pi$ in the shaded region $Q(t,y)$, which ends at time $1$ and is
  	unbounded above.
  	Points below the level $y$ (grey) are irrelevant.
  	If $Q(t,y)$ contains no point, which has probability $e^{-z}$, there is no
  	next record.
  	(b) The change of variables that gives the one-dimensional transition
  	$z'=ru$ and the operator $\mathcal K$.}
  	\label{fig:full_next_record_transition}
\end{figure}

In particular, conditional on $r$ and on the existence of
	a next record, for any bounded measurable $f$,
\begin{align*}
 	E[f(z')\mid r,\,\Pi(Q(t,y))\ge1]&=E[f(ru)\mid r,\,\Pi(Q(t,y))\ge1]\\
 		&=\int_0^1 f(ru)\,du=\frac1r\int_0^r f(w)\,dw.
\end{align*}
Integrating with respect to the unnormalized density of $r$ gives
	\begin{align}
		E\bigl[f(z')\,\mathbf 1_{\{\Pi(Q(t,y))\ge1\}}\bigr]
			=\int_0^z e^{-(z-r)}\frac1r\int_0^r f(u)\,du\,dr
			=(\mathcal Kf)(z),
			\label{full_ppp_K_derivation}
	\end{align}
	where $\mathcal K$ is the next-record operator
	\begin{align}
		(\mathcal Kf)(z):=e^{-z}\int_0^z\frac{e^q}{q}
			\left(\int_0^qf(u)\,du\right)dq,
			\qquad z\ge0,
			\label{full_asymptotic_K}
	\end{align}
	with $(\mathcal Kf)(0):=0$.
The operator $\mathcal K$ is associated with the
	sub-probability transition kernel $P(z,dw)$
	of the next-record process, where
	\begin{align*}
		P(z,A)&=\int_0^z e^{-(z-r)}\int_0^1 \mathbf{1}_A(ru)\,du\,dr.
	\end{align*}
Equivalently, this kernel has density
	\begin{align*}
		p(z,w)&=\int_w^z\frac{e^{-(z-r)}}{r}\,dr,\qquad 0<w<z.
	\end{align*}
Thus,
	\begin{align*}
		(\mathcal K f)(z)=\int_0^\infty f(w)P(z,dw).
	\end{align*}
The total mass of the kernel is
	\begin{align*}
		P(z,(0,\infty))=1-e^{-z}.
	\end{align*}
The missing mass $e^{-z}$ corresponds to the event that no further record occurs
	before the terminal time.
Thus the sequence of record states of $\Pi$,
	read in the coordinate $z$, is a Markov chain
	with substochastic transition operator $\mathcal K$.
Since its transition law depends on $(t,y)$
	only through $z$, the limiting problem is one-dimensional.
Figure~\ref{fig:full_next_record_transition} illustrates the next-record transition
	and the change of state variables.

The discrete record kernel \eqref{full_record_kernel}
	is the finite-$N$ counterpart: under \eqref{full_ppp_z_discrete}, the
	sum over $j$ in the dynamic programming equations of
	Section~\ref{sec:full_information} is a Riemann sum converging to
	\eqref{full_ppp_K_derivation}, which is the analytic statement used below.

Let $n=N-i$ be the number of observations remaining after the current
	record epoch $i$.
The relevant boundary layer is
	\begin{align}\label{full_asymptotic_scaling}
		x=\exp(-z/n),\qquad z\ge0.
	\end{align}
Because the finite recursion is time-homogeneous in the remaining
	horizon, its value and boundary depend on $(N,i)$ only through
	$n=N-i$.
We shall therefore write
	\begin{align}
		U_n^{[\ell]}(x)&:=V_{N-n}^{[\ell]}(x),
			& b_n^{[\ell]}&:=x_{N-n}^{[\ell]},
			\label{full_remaining_horizon_notation}
	\end{align}
	whenever the right-hand side is defined.
The backward recursion shows
	that the left-hand sides are independent of the ambient horizon $N$.
In particular, $U_0^{[\ell]}\equiv1$ for $\ell\ge1$,
	$U_n^{[0]}\equiv0$, and, for $n\ge1$, we set
	\begin{align}
		u_n^{[\ell]}(z):=U_n^{[\ell]}(e^{-z/n}),\qquad z\ge0.
			\label{full_scaled_finite_value}
	\end{align}
To explain the limiting threshold equation, first formulate the dynamic programming equation 
	of the limiting record problem.
Let $v^{[0]}\equiv0$, and, recursively for $\ell\ge1$, set
	\begin{align}
		S^{[\ell]}(z):=e^{-z}+(\mathcal Kv^{[\ell-1]})(z).
			\label{full_asymptotic_S}
	\end{align}
Then $S^{[\ell]}(z)$ is the limiting value of selecting the current
	record.
Indeed, suppose that $\ell$ selection opportunities remain at a record
	state with coordinate $z$, and that the current record is selected.
Then two mutually exclusive events can occur.
\begin{enumerate}
\item[(i)] With probability $e^{-z}$ no later record appears.
	In this case the selection wins, and the remaining $\ell-1$
	opportunities are worthless because no later observation can be the
	maximum.
\item[(ii)] Otherwise, a later record appears at a state $z'$, the
	selected observation is no longer a candidate for the maximum, and,
	by the strong Markov property of $\Pi$ at the next record, the
	decision maker faces exactly the original problem from state $z'$
	with $\ell-1$ opportunities.
\end{enumerate}
Because the maximum is unique, the win indicator is
	the sum of the indicators that some selected record is the maximum, and
	the two events contribute additively.
This is the probabilistic content of \eqref{full_asymptotic_S}: the term
	$e^{-z}$ is the probability that no future observation exceeds the
	current record, and the second term is the value of the remaining
	$\ell-1$ selection opportunities after a later record appears.
The continuation value is $(\mathcal Kv^{[\ell]})(z)$, and the limiting
	dynamic programming equation is
	\begin{align}
		v^{[\ell]}(z)=\max\{S^{[\ell]}(z),(\mathcal Kv^{[\ell]})(z)\}.
			\label{full_asymptotic_Bellman}
	\end{align}
This is the continuous analogue of the sum-payoff reduction of Section~\ref{sec:framework}: after a
	rejected or accepted record is superseded, the state of the problem is the same, 
	and only the number of remaining opportunities changes.

We next introduce an auxiliary one-step look-ahead function
	$h^{[\ell]}$ to characterize the limiting stopping thresholds.
Set $h^{[0]}\equiv0$ and $c_0:=0$.
For $\ell\ge1$, define recursively
	\begin{align}
	 	h^{[\ell]}(z) &:=\int_0^z\frac{e^q}{q}\left[ \int_0^{q\wedge c_{\ell-1}}
	 		e^{-u}h^{[\ell-1]}(u)\,du
	 		+\int_{q\wedge c_{\ell-1}}^q e^{-u}\,du \right]dq,
	 	\label{full_asymptotic_h_recursion}
	\end{align}
	where $a\wedge b:=\min\{a,b\}$ and the integrand
	at $q=0$ is understood by continuity.
The one-step look-ahead function $h^{[\ell]}$ in
	\eqref{full_asymptotic_h_recursion} is obtained from the augmented
	reward as follows.
The following calculation motivates the recursion. The proof of
Theorem~\ref{th_full_asymptotic_thresholds} uses only the finite recursion
and the definition of $h^{[\ell]}$. For $\ell=1$ the excess at level zero
is identically zero, and the integral up to $c_0=0$ vanishes.
For $\ell\ge2$, assume inductively the preceding level has the threshold form,
	namely $v^{[\ell-1]}=S^{[\ell-1]}$ on $[0,c_{\ell-1}]$ and
	$v^{[\ell-1]}=\mathcal Kv^{[\ell-1]}$ on $[c_{\ell-1},\infty)$.
Since $(\mathcal Kf)(u)$ depends only on the restriction of $f$ to $[0,u]$,
	\begin{align}
		v^{[\ell-1]}(u)-(\mathcal Kv^{[\ell-1]})(u)
			=e^{-u}\bigl(1-h^{[\ell-1]}(u)\bigr)\mathbf 1_{\{u\le c_{\ell-1}\}}.
			\label{full_ppp_excess}
	\end{align}
Applying $\mathcal K$ to \eqref{full_asymptotic_S} and using
	\eqref{full_ppp_excess},
	\begin{align}
		S^{[\ell]}(z)-(\mathcal KS^{[\ell]})(z)
			&=\bigl[e^{-z}-(\mathcal Ke^{-\cdot})(z)\bigr]
			+\mathcal K\bigl(v^{[\ell-1]}-\mathcal Kv^{[\ell-1]}\bigr)(z)\notag\\
		&=e^{-z}\Bigl[1-\int_0^z\frac{e^q}{q}\int_0^qe^{-u}\,du\,dq
			+\int_0^z\frac{e^q}{q}\int_0^{q\wedge c_{\ell-1}}
			e^{-u}\bigl(1-h^{[\ell-1]}(u)\bigr)\,du\,dq\Bigr]\notag\\
		&=e^{-z}\bigl(1-h^{[\ell]}(z)\bigr).
			\label{full_asymptotic_difference}
	\end{align}

The function $h^{[\ell]}$ is continuous and
	strictly increasing on $(0,\infty)$, with $h^{[\ell]}(0)=0$ and
	$h^{[\ell]}(z)\to\infty$ as $z\to\infty$.
Hence there is a unique constant $c_\ell>0$ satisfying
	\begin{align}\label{full_asymptotic_c_equation}
		h^{[\ell]}(c_\ell)=1.
	\end{align}
For numerical purposes, \eqref{full_asymptotic_h_recursion} is equivalently written as
	\begin{align*}
		(h^{[\ell]})'(z)=\begin{cases}
			\displaystyle \frac{e^z}{z}\int_0^ze^{-u}h^{[\ell-1]}(u)\,du,
				&0<z\le c_{\ell-1},\\[12pt]
			\displaystyle\frac{e^z}{z}\left[
				\int_0^{c_{\ell-1}}e^{-u}h^{[\ell-1]}(u)\,du+e^{-c_{\ell-1}}-e^{-z}\right],
				&z>c_{\ell-1}.
		\end{cases}
	\end{align*}

The equation $h^{[\ell]}(c_\ell)=1$ therefore characterizes the free boundary at every
	level: the stopping region is $0\le z\le c_\ell$, the boundary
	condition is $S^{[\ell]}(c_\ell)=(\mathcal KS^{[\ell]})(c_\ell)$,
	and the nesting $c_{\ell-1}<c_\ell$ is the limiting form of the
	threshold ordering $x_i^{[\ell]}\le x_i^{[\ell-1]}$.
The strict inequality follows by induction on $\ell$ from \eqref{full_asymptotic_h_recursion}:
	since $h^{[\ell-1]}<1$ on $[0,c_{\ell-1})$, the bracket in \eqref{full_asymptotic_h_recursion}
	at level $\ell$ is strictly smaller than the bracket at level $\ell-1$ for $0<q\le c_{\ell-1}$,
	so that $h^{[\ell]}<h^{[\ell-1]}$ on $(0,c_{\ell-1}]$ and $h^{[\ell]}(c_{\ell-1})<1$.
Moreover, whenever a later record occurs, its state satisfies
	$z'=ru<z$. Hence the region $[0,c_\ell]$ is forward invariant for the
	limiting record chain. 
The boundary rule can be verified directly on each $[0,A]$.
The Bellman map in \eqref{full_asymptotic_Bellman} is a contraction
	with factor $1-e^{-A}$, the largest mass of the transition kernel there.
On $[0,c_\ell]$, the function $S^{[\ell]}$ is a fixed point by
\eqref{full_asymptotic_difference} and forward invariance. 
Above $c_\ell$, $\mathcal Kv^{[\ell]}\ge\mathcal KS^{[\ell]}>S^{[\ell]}$.
This also closes the induction used in \eqref{full_ppp_excess}. 
We next establish the convergence of the finite-horizon boundaries to this limit.
%%%%%%%%%%%%%%%%%%%%%%%%%%%%%%%%%%%%%%%%%%%%%%%
\begin{theorem}\label{th_full_asymptotic_thresholds}
Fix $m\ge1$.
For every $\ell=1,\ldots,m$, the remaining-horizon
	thresholds in \eqref{full_remaining_horizon_notation} satisfy
	\begin{align}
		-n\log b_n^{[\ell]}\longrightarrow c_\ell,
			\qquad n\to\infty,
			\label{full_asymptotic_threshold_limit}
	\end{align}
	where $c_\ell$ is the unique solution of
	\eqref{full_asymptotic_c_equation}.
Equivalently,
	\begin{align*}
		n\bigl(1-b_n^{[\ell]}\bigr)\longrightarrow c_\ell.
	\end{align*}
Thus, for every ambient horizon $N$ and epoch $i$ with $n=N-i\to\infty$,
	\begin{align*}
		-n\log x_i^{[\ell]}\longrightarrow c_\ell,
			\qquad
		x_i^{[\ell]}=1-\frac{c_\ell}{n}+o(n^{-1}).
	\end{align*}
\end{theorem}
%%%%%%%%%%%%%%%%%%%%%%%%%%%%%%%%%%%%%%%%%%%%%%%
\begin{proof}
For $\ell=1$, put $x=e^{-z/n}$ in
	\eqref{full_single_H}.
Then
	\begin{align*}
		H_{N-n}^{[1]}(e^{-z/n})=\sum_{k=1}^n\frac{e^{zk/n}-1}{k}
			=\frac1n\sum_{k=1}^n\frac{e^{z(k/n)}-1}{k/n}
			\longrightarrow
			\int_0^1\frac{e^{zt}-1}{t}\,dt=h^{[1]}(z),
	\end{align*}
	locally uniformly in $z$.
This proves the assertion at level one.

Assume the locally uniform convergence through level $\ell-1$.
In the $j$th summand of \eqref{full_H_recursion}, set
	$a=N-j+1$, $t=a/n$, $x=e^{-z/n}$, and $y=e^{-u/a}$.
Since
	\begin{align*}
		y^{a-1}\,dy=-\frac1a e^{-u}\,du,
			\qquad x^{-a}=e^{tz},
	\end{align*}
	the second representation in \eqref{full_H_recursion} becomes
	\begin{align*}
		\frac1n\sum_{a=1}^n \frac{e^{tz}}{t}
		\int_0^{tz}e^{-u}\min\{1,H_{N-a+1}^{[\ell-1]}(e^{-u/a})\}\,du,
		\qquad t=a/n\ \text{in each summand}.
	\end{align*}
Here the remaining horizon at the next record is $a-1$.
For $a\ge2$ the previous-level scaled argument is $(1-1/a)u$.
For $0\le z\le A$, the factor multiplying $1/n$ is bounded by $Ae^A$,
	so the terms with $a/n<\varepsilon$ contribute at most $\varepsilon Ae^A$.
On $a/n\ge\varepsilon$ the induction hypothesis applies uniformly, since
	$a-1\to\infty$ and $(1-1/a)u\to u$ uniformly for $u\in[0,A]$.
The induction hypothesis and
	\eqref{full_asymptotic_threshold_limit} at level $\ell-1$ show that its
	limit is
	\begin{align*}
		\int_0^1\frac{e^{tz}}{t}\left[ \int_0^{tz\wedge c_{\ell-1}}
			e^{-u}h^{[\ell-1]}(u)\,du+\int_{tz\wedge c_{\ell-1}}^{tz}e^{-u}\,du
			\right]dt.
	\end{align*}
The change of variables $q=tz$ gives \eqref{full_asymptotic_h_recursion}.
The convergence is locally uniform because the apparent singularity at $t=0$ is removable and the
	integrands are locally bounded uniformly in $n$.
Since $h^{[\ell]}$ is strictly increasing and crosses the level one only once, local uniform
	convergence implies convergence of the corresponding roots.
Finally, $-n\log x\sim n(1-x)$ as $x\uparrow1$.
\end{proof}
%%%%%%%%%%%%%%%%%%%%%%%%%%%%%%%%%%%%%%%%%%%%%%%
\subsubsection{Asymptotic probability of win}
%%%%%%%%%%%%%%%%%%%%%%%%%%%%%%%%%%%%%%%%%%%%%%%
We now derive the limiting winning probabilities from the optimal
thresholds established above.
%%%%%%%%%%%%%%%%%%%%%%%%%%%%%%%%%%%%%%%%%%%%%%%
\begin{lemma}%[Finite record kernel and stability of the dynamic programming recursion]
\label{lem:full-record-kernel-stability}
For a uniformly bounded measurable family
	$\mathbf f=(f_0,f_1,f_2,\ldots)$, where $f_0$ is a number and
	$f_a:[0,\infty)\to\mathbb R$ for $a\ge1$, define, for $n\ge1$,
	\begin{align}
		(\mathcal K_n^{\mathrm d}\mathbf f)(z)
			:=&\ e^{-z(n-1)/n}(1-e^{-z/n})f_0 \notag\\
		&+\sum_{a=1}^{n-1}e^{-z(n-a-1)/n}\frac1a
			\int_0^{az/n}e^{-u/a}f_a(u)\,du,
			\qquad z\ge0.
			\label{full_discrete_record_operator}
	\end{align}
Then the following statements hold.
\begin{enumerate}
	\item[\textup{(i)}] If $f_a\to f$ locally uniformly on $[0,\infty)$ as
		$a\to\infty$, where $f$ is bounded and continuous, then
		\begin{align}
			\mathcal K_n^{\mathrm d}\mathbf f\longrightarrow \mathcal Kf
				\label{full_kernel_local_uniform}
		\end{align}
		locally uniformly on $[0,\infty)$.
	\item[\textup{(ii)}] Let $s_n,s:[0,\infty)\to[0,1]$ be continuous and suppose
		$s_n\to s$ locally uniformly.
	Let $w_0\in[0,1]$ and $w_n:[0,\infty)\to[0,1]$ satisfy the triangular dynamic programming recursion
		\begin{align*}
			w_n(z)=\max\{s_n(z),(\mathcal K_n^{\mathrm d}\mathbf w)(z)\},
				\qquad n\ge1,
		\end{align*}
		where $\mathbf w=(w_0,w_1,w_2,\ldots)$.
	Then $w_n\to w$ locally uniformly, where $w$ is the unique continuous $[0,1]$-valued solution of
		\begin{align}
			w(z)=\max\{s(z),(\mathcal Kw)(z)\},\qquad z\ge0.
				\label{full_limit_Bellman_stability}
		\end{align}
\end{enumerate}
\end{lemma}
%%%%%%%%%%%%%%%%%%%%%%%%%%%%%%%%%%%%%%%%%%%%%%%
\begin{proof}[Proof of Lemma~\ref{lem:full-record-kernel-stability}]
We first record the exact mass identity
	\begin{align}
		(\mathcal K_n^{\mathrm d}\mathbf 1)(z)=1-e^{-z},
			\qquad
		(\mathcal K\mathbf 1)(z)=1-e^{-z}.
			\label{full_kernel_mass_identity}
	\end{align}
Indeed, in the finite model the left-hand side is precisely the
	probability that at least one later record occurs when the current
	record is $e^{-z/n}$.

For (i), fix $R<\infty$.
Contributions in \eqref{full_discrete_record_operator} with $a\le A$, including $a=0$,
	have total mass at most
	\begin{align*}
		(A+1)(1-e^{-R/n})\le \frac{(A+1)R}{n}.
	\end{align*}
On the remaining terms, local uniform convergence of $f_a$ to $f$
	therefore permits $f_a$ to be replaced by $f$, with an error that tends
	to zero after first letting $n\to\infty$ and then $A\to\infty$.
For the constant triangular family $f_a=f$, put $q=az/n$.
After discarding the finitely many terms $a\le A$, whose total mass is
	$O_R(A/n)$, we have $|e^{-u/a}-1|\le R/A$ on $0\le u\le az/n\le R$,
	while $e^{-z(n-a-1)/n}=e^{-z+q}(1+O_R(n^{-1}))$.
Thus, first letting $n\to\infty$ and then $A\to\infty$, uniformly for $0\le z\le R$,
	\begin{align*}
		(\mathcal K_n^{\mathrm d}\mathbf f)(z)
			=\frac zn\sum_{a=1}^{n-1}
			e^{-z+az/n}\frac{1}{az/n}
			\int_0^{az/n}f(u)\,du+o_R(1).
	\end{align*}
The function
	\begin{align*}
		\Phi(z,q):=e^{-z+q}\frac1q\int_0^qf(u)\,du,
			\qquad
		\Phi(z,0):=e^{-z}f(0),
	\end{align*}
	is continuous on the compact triangle
	$\{(z,q):0\le q\le z\le R\}$.
The preceding sum is therefore a
	uniform Riemann sum for
	\begin{align*}
		\int_0^z\Phi(z,q)\,dq
			=e^{-z}\int_0^z\frac{e^q}{q}\left(\int_0^qf(u)\,du\right)dq
			=(\mathcal Kf)(z),
	\end{align*}
	which proves \eqref{full_kernel_local_uniform}.

For (ii), fix $R<\infty$ and put
	$\rho_R:=1-e^{-R}<1$.
On $C[0,R]$ the map
	\begin{align*}
		T_sg:=\max\{s,\mathcal Kg\}
	\end{align*}
	is a contraction with modulus $\rho_R$, because
	\eqref{full_kernel_mass_identity} gives
	$\|\mathcal K(g-h)\|_R\le\rho_R\|g-h\|_R$ and the maximum is
	one-Lipschitz in its second argument.
Banach's fixed-point theorem gives
	a unique solution of \eqref{full_limit_Bellman_stability} on $[0,R]$;
	the solutions for different $R$ agree on overlaps because
	$(\mathcal Kg)(z)$ uses only $g|_{[0,z]}$.
Thus they define the unique
	global continuous $[0,1]$-valued solution $w$.

Let
	\begin{align*}
		d_n(R):=\sup_{0\le z\le R}|w_n(z)-w(z)|.
	\end{align*}
By part (i), applied to the constant triangular family with every
	positive-index component equal to $w$, and by $s_n\to s$, there is a
	sequence $\eta_n(R)\to0$ such that
	\begin{align*}
		d_n(R)
			\le \eta_n(R)
			+\sup_{0\le z\le R}
			(\mathcal K_n^{\mathrm d}|\mathbf w-\mathbf w^*|)(z),
	\end{align*}
	where $\mathbf w^*$ has positive-index components equal to $w$ and
	zeroth component equal to $w_0$.
For fixed $A$, the terms with $a\le A$ have total mass at most $(A+1)R/n$, whereas the remaining
	mass is at most $\rho_R$.
Since all functions take values in $[0,1]$,
	\begin{align*}
		d_n(R)
			\le \eta_n(R)+\frac{(A+1)R}{n}
			+\rho_R\sup_{A<a<n}d_a(R).
	\end{align*}
Taking $\limsup_{n\to\infty}$ and then $A\to\infty$ yields, with
	$L_R:=\limsup_{n\to\infty}d_n(R)$,
	\begin{align*}
		L_R\le\rho_RL_R.
	\end{align*}
Because $\rho_R<1$, $L_R=0$.
Since $R$ was arbitrary, the convergence
	is locally uniform.
\end{proof}
%%%%%%%%%%%%%%%%%%%%%%%%%%%%%%%%%%%%%%%%%%%%%%%
\begin{corollary}%[Finite-to-Poisson convergence of the conditional values]
\label{cor:full-value-local-convergence}
For every fixed $\ell\ge0$, the scaled finite-horizon values in
	\eqref{full_scaled_finite_value} satisfy
	\begin{align}
		u_n^{[\ell]}\longrightarrow v^{[\ell]}
			\label{full_conditional_value_convergence}
	\end{align}
	locally uniformly on $[0,\infty)$, where $v^{[0]}\equiv0$ and, for
	$\ell\ge1$, $v^{[\ell]}$ is the unique $[0,1]$-valued continuous
	solution of \eqref{full_asymptotic_Bellman}.
Moreover, the scaled select and continue values converge locally uniformly to
	$S^{[\ell]}$ and $\mathcal Kv^{[\ell]}$, respectively.
\end{corollary}
%%%%%%%%%%%%%%%%%%%%%%%%%%%%%%%%%%%%%%%%%%%%%%%
\begin{proof}
The assertion is trivial at level zero.
For $n\ge1$, the change of
	variables $y=e^{-u/a}$ in the finite record kernel
	\eqref{full_record_kernel} gives the exact scaled recursion
	\begin{align}
		u_n^{[\ell]}(z)
			=\max\left\{
			e^{-z}+(\mathcal K_n^{\mathrm d}\mathbf u^{[\ell-1]})(z),
			(\mathcal K_n^{\mathrm d}\mathbf u^{[\ell]})(z)
			\right\},
			\label{full_exact_scaled_Bellman}
	\end{align}
	where $u_0^{[0]}:=0$, $u_0^{[r]}:=1$ for $r\ge1$, and
	$\mathbf u^{[r]}=(u_0^{[r]},u_1^{[r]},\ldots)$.
Suppose \eqref{full_conditional_value_convergence} is known at level
	$\ell-1$.
Lemma~\ref{lem:full-record-kernel-stability}(i) then gives
	\begin{align*}
		e^{-z}+(\mathcal K_n^{\mathrm d}\mathbf u^{[\ell-1]})(z)
			\longrightarrow
			e^{-z}+(\mathcal Kv^{[\ell-1]})(z)=S^{[\ell]}(z)
	\end{align*}
	locally uniformly.
Applying part (ii) of the same lemma to
	\eqref{full_exact_scaled_Bellman} proves the assertion at level
	$\ell$.
Induction completes the proof.
\end{proof}

Let
	\begin{align*}
		E_1(z):=\int_z^\infty\frac{e^{-u}}{u}\,du,
			\qquad z>0,
	\end{align*}
	and define
	\begin{align}
		D_\ell&:=e^{c_\ell}\left[\int_0^{c_\ell}S^{[\ell]}(u)\,du
			-c_\ell S^{[\ell]}(c_\ell) \right],
			\label{full_asymptotic_D}\\
		p_\ell &:=S^{[\ell]}(c_\ell)+D_\ell E_1(c_\ell).
			\label{full_asymptotic_p}
	\end{align}
%%%%%%%%%%%%%%%%%%%%%%%%%%%%%%%%%%%%%%%%%%%%%%%
\begin{theorem}\label{th_full_asymptotic_values}
For every fixed $\ell\ge1$, the limiting conditional value function is
	\begin{align}
		v^{[\ell]}(z)=\begin{cases}
			S^{[\ell]}(z),&0\le z\le c_\ell,\\[3pt]
			p_\ell-D_\ell E_1(z),&z\ge c_\ell,
		\end{cases}
			\label{full_asymptotic_value}
	\end{align}
	where $c_\ell,D_\ell,p_\ell$ are given by
	\eqref{full_asymptotic_c_equation},
	\eqref{full_asymptotic_D}, and
	\eqref{full_asymptotic_p}.
If $ p_N^{[\ell]}:=\int_0^1V_1^{[\ell]}(x)\,dx
	$
	is the finite-horizon optimal winning probability, then
	\begin{align}
		\lim_{N\to\infty}p_N^{[\ell]}=p_\ell.
			\label{full_asymptotic_probability_limit}
	\end{align}
Thus $p_\ell=\lim_{z\to\infty}v^{[\ell]}(z)$.
\end{theorem}
%%%%%%%%%%%%%%%%%%%%%%%%%%%%%%%%%%%%%%%%%%%%%%%
\begin{proof}
Corollary~\ref{cor:full-value-local-convergence} gives the locally
	uniform convergence of the finite conditional values, select values,
	and continuation values.
Write $\gamma_n^{[\ell]}:=-n\log b_n^{[\ell]}$.
Since selecting is optimal
	in the finite problem exactly when $z\le\gamma_n^{[\ell]}$,
	Theorem~\ref{th_full_asymptotic_thresholds} implies that, for each
	fixed $z<c_\ell$, selecting is optimal for all sufficiently large $n$,
	whereas for each fixed $z>c_\ell$, continuation is optimal for all
	sufficiently large $n$.
Passing to the locally uniform limits gives
	\begin{align*}
		v^{[\ell]}(z)=S^{[\ell]}(z),&\qquad 0\le z<c_\ell,\\
		v^{[\ell]}(z)=(\mathcal Kv^{[\ell]})(z),&\qquad z>c_\ell.
	\end{align*}
Continuity gives value matching at $z=c_\ell$.
Thus the limiting stopping and continuation regions are $[0,c_\ell]$ and
	$(c_\ell,\infty)$, respectively.
Equation \eqref{full_asymptotic_difference} is the corresponding limiting
	one-step look-ahead identity.

For $z>c_\ell$, continuation is optimal, so
	$v^{[\ell]}=\mathcal Kv^{[\ell]}$.
If $A(z):=\int_0^zv^{[\ell]}(u)\,du$, differentiation of
	\eqref{full_asymptotic_K} gives
	\begin{align*}
		(v^{[\ell]})'(z)=-v^{[\ell]}(z)+\frac{A(z)}{z}.
	\end{align*}
Differentiating once more yields
	\begin{align*}
		(v^{[\ell]})''(z)+\left(1+\frac1z\right)(v^{[\ell]})'(z)=0.
	\end{align*}
Hence $v^{[\ell]}(z)=p-D E_1(z)$ on the continuation region.
At the boundary, value matching gives $v^{[\ell]}(c_\ell)=S^{[\ell]}(c_\ell)$.
Since $v^{[\ell]}=S^{[\ell]}$ on $[0,c_\ell]$ and $v^{[\ell]}=\mathcal Kv^{[\ell]}$ on
	$[c_\ell,\infty)$, the identity $(v^{[\ell]})'=-v^{[\ell]}+A/z$ holds at
	$z=c_\ell$ as a right derivative, giving
	$(v^{[\ell]})'(c_\ell+)=-S^{[\ell]}(c_\ell)+c_\ell^{-1}\int_0^{c_\ell}S^{[\ell]}(u)\,du$;
	no smooth-fit assumption is involved.
Comparing with $(v^{[\ell]})'(z)=De^{-z}/z$ gives $D=D_\ell$ in
	\eqref{full_asymptotic_D}; value matching then gives
	$p=p_\ell$ in \eqref{full_asymptotic_p}.
This proves \eqref{full_asymptotic_value}.

It remains to justify the unconditional probability limit
	\eqref{full_asymptotic_probability_limit}.
This does not follow from local uniform convergence in the $z$-coordinate
	alone, because the initial $z$-coordinate is not tight as $N\to\infty$.
We therefore use a forgetting bound.
For $n\ge1$ and $x\in[0,1]$ put
	\begin{align*}
		W_n^{[\ell]}(x):=\sum_{k=0}^{n-1}x^k\int_x^1U_{n-1-k}^{[\ell]}(y)\,dy,
	\end{align*}
	the optimal winning probability when $n$ observations remain, the
	current maximum is $x$, it has not been selected, and $\ell$ selections
	remain; this is the function satisfying
	\eqref{full_finite_probability_recursion} below.
For $x<1$ it is the continuation value at a record state with $n$
	observations remaining, and $p_N^{[\ell]}=\int_0^1V_1^{[\ell]}(x)\,dx
	=W_N^{[\ell]}(0)$.
The change of variables used in \eqref{full_exact_scaled_Bellman} gives
	$W_n^{[\ell]}(e^{-z/n})=(\mathcal K_n^{\mathrm d}\mathbf u^{[\ell]})(z)$, and
	hence, by Corollary~\ref{cor:full-value-local-convergence},
	\begin{align*}
		W_n^{[\ell]}(e^{-z/n})\longrightarrow(\mathcal Kv^{[\ell]})(z)
	\end{align*}
	locally uniformly on $[0,\infty)$.

We claim that, for all $n\ge1$ and $x\in[0,1]$,
	\begin{align}\label{full_forgetting_bound}
		0\le W_n^{[\ell]}(0)-W_n^{[\ell]}(x)\le x^n.
	\end{align}
Couple the two problems through the same future observations.
Starting without a record, the decision maker can imitate any strategy
	available from the current maximum $x$ by ignoring observations not
	exceeding $x$; this gives the left inequality.
Let $A$ be the event that some future observation exceeds $x$.
On $A$, after the first such observation both problems have the same
	record, and the problem started from $x$ has used no more selections, so
	it can follow the same subsequent decisions.
Hence any advantage of the problem started without a record is supported
	on $A^c$, and $P(A^c)=x^n$.

Put $n=N$ and $x=e^{-R/N}$ with $R>c_\ell$.
Then \eqref{full_forgetting_bound} gives
	\begin{align*}
		(\mathcal Kv^{[\ell]})(R) \le\liminf_{N\to\infty}p_N^{[\ell]}
			\le\limsup_{N\to\infty}p_N^{[\ell]}
			\le(\mathcal Kv^{[\ell]})(R)+e^{-R}.
	\end{align*}
For $R>c_\ell$, $(\mathcal Kv^{[\ell]})(R)=v^{[\ell]}(R)
	=p_\ell-D_\ell E_1(R)$ by \eqref{full_asymptotic_value}.
Letting $R\to\infty$ proves \eqref{full_asymptotic_probability_limit}.
In the planar picture of Lemma~\ref{lemma:full_ppp_convergence}, the
	argument says that the initial state without a record is the limit
	$z\to\infty$ of the record states, as discussed after the proof.
\end{proof}

Before the first observation there is no record; in the planar picture
	this is the state $(0,y)$ with $y\downarrow0$, that is, $z=\infty$.
Accordingly, the limiting optimal winning probability is
	$p_\ell=\lim_{z\to\infty}v^{[\ell]}(z)$, which
	Theorem~\ref{th_full_asymptotic_values} identifies through the
	continuation-region solution $v^{[\ell]}(z)=p_\ell-D_\ell E_1(z)$, since
	$E_1(z)\to0$.

For $\ell=1$,
	\begin{align*}
		h^{[1]}(z) =\int_0^z\frac{e^u-1}{u}\,du=\operatorname{Ei}(z)-\log z-\gamma,
	\end{align*}
	where $\gamma$ is Euler's constant and
	$\operatorname{Ei}(z):=\int_{-\infty}^{z}e^{t}\,dt/t$
	(Cauchy principal value) is the exponential integral, so that
	$\operatorname{Ei}(z)-\log z-\gamma=\sum_{k\ge1}z^k/(k\cdot k!)$.
Thus $c_1$ is the unique positive solution of
	\begin{align*}
		\int_0^{c_1}\frac{e^u-1}{u}\,du=1,
	\end{align*}
	and, because $S^{[1]}(z)=e^{-z}$,
	\begin{align*}
		p_1=e^{-c_1}+(e^{c_1}-1-c_1)E_1(c_1).
	\end{align*}
This is the explicit one-choice formula of Gnedin and Miretskiy~\cite{gnedinmiretskiy}.

For $\ell=2$ and $\ell=3$, the constants are obtained successively by
	solving the scalar equations
	\begin{align*}
		h^{[2]}(c_2)=1,\qquad h^{[3]}(c_3)=1,
	\end{align*}
	where $h^{[2]}$ and $h^{[3]}$ are generated from
	\eqref{full_asymptotic_h_recursion}.
The corresponding winning probabilities are then obtained from the one-dimensional quadratures
	\eqref{full_asymptotic_K}--\eqref{full_asymptotic_p}.
Numerically,

\begin{table}[H]
\begin{center}
\begin{tabular}{|c|c|c|}
\hline
Number of selections $\ell$ & Boundary constant $c_\ell$
                             & Limiting winning probability $p_\ell$\\
\hline
$1$ & $0.8043522628$ & $0.5801642239$\\
\hline
$2$ & $1.5817197806$ & $0.8447664810$\\
\hline
$3$ & $2.4950452405$ & $0.9482343430$\\
\hline
\end{tabular}
\caption{Numerical approximations to the asymptotic boundary constants and optimal winning
probabilities for the full-information best-choice problem.}
\label{tab:full_asymptotic_constants}
\end{center}
\end{table}
Thus two and three selection opportunities raise the limiting winning
	probability to approximately $84.48\%$ and $94.82\%$, respectively.
These values are not obtained by extrapolation alone: they are uniquely
	determined by the recursive scalar equations
	\eqref{full_asymptotic_c_equation} and the quadrature formula
	\eqref{full_asymptotic_p}.
The present representation is therefore a
	closed recursive characterization, although it does not reduce
	$p_2$ or $p_3$ to elementary constants.

As an independent finite-horizon check, let $W_n^{[\ell]}(x)$ denote the
	optimal probability when $n$ observations remain, the current maximum
	is $x$ and has not been selected, and $\ell$ selections remain.
Then
	\begin{align}
		W_n^{[\ell]}(x)
			&=xW_{n-1}^{[\ell]}(x)+\int_x^1\max\left\{
			W_{n-1}^{[\ell-1]}(y)+y^{n-1},
			W_{n-1}^{[\ell]}(y)
			\right\}dy,
			\label{full_finite_probability_recursion}
	\end{align}
	with $W_0^{[\ell]}=W_n^{[0]}=0$ and
	$p_N^{[\ell]}=W_N^{[\ell]}(0)$.
Numerical backward induction in
	\eqref{full_finite_probability_recursion} converges to the constants in
	Table~\ref{tab:full_asymptotic_constants} and provides a direct check on
	the Poisson-limit calculation.

For the finite-horizon checks in Tables~\ref{tab:full_probability_convergence}
and~\ref{tab:random_uniform_probability_convergence}, we used a uniform
grid of $10^5$ subintervals of $[0,1]$ and cumulative trapezoidal
integration from the right endpoint.
Table~\ref{tab:full_probability_convergence} gives
	finite-horizon values obtained from
	\eqref{full_finite_probability_recursion}.
The entries increase in the
	number of available selections and converge to the limiting constants
	in Table~\ref{tab:full_asymptotic_constants}.
\begin{table}[H]
\begin{center}
\begin{tabular}{|c|c|c|c|}
\hline
$N$ & $p_N^{[1]}$ & $p_N^{[2]}$ & $p_N^{[3]}$\\
\hline
$20$  & $0.594200$ & $0.858852$ & $0.957185$\\
\hline
$50$  & $0.585725$ & $0.850383$ & $0.951856$\\
\hline
$100$ & $0.582936$ & $0.847572$ & $0.950052$\\
\hline
$200$ & $0.581548$ & $0.846169$ & $0.949145$\\
\hline
$\infty$ & $0.580164$ & $0.844766$ & $0.948234$\\
\hline
\end{tabular}
\caption{Convergence of the finite-horizon optimal winning
probabilities.}
\label{tab:full_probability_convergence}
\end{center}
\end{table}
%%%%%%%%%%%%%%%%%%%%%%%%%%%%%%%%%%%%%%%%%%%%%%%
\section[Full-Information Best-Choice Problem with a Random Number of Observations]%
%%%%%%%%%%%%%%%%%%%%%%%%%%%%%%%%%%%%%%%%%%%%%%%
{Full-Information Best-Choice Problem\\ with a Random Number of Observations}
\label{sec:random_full_information}
Porosi\'nski~\cite{porosinski} considered the full-information
	best-choice problem when the number of observations is random.
The version with several selections was considered in a short note of the
	author~\cite{ano2000rims}.
Let $N_0$ be a nonnegative integer-valued random variable, independent of an
	infinite sequence $(X_i)_{i\ge1}$ of independent $U(0,1)$ random
	variables.
Write
	\begin{align*}
		\delta_k&:=P(N_0=k),\\
		\pi_i&:=P(N_0\ge i)=\sum_{k=i}^{\bar N}\delta_k,
			\qquad
		\bar N:=\sup\{k:\delta_k>0\}\in\mathbb N\cup\{\infty\}.
	\end{align*}
We assume $P(N_0\ge1)>0$. The horizon is not announced in advance.
At time $i$ the decision maker knows only that $N_0\ge i$ and observes
$X_1,\ldots,X_i$. If $N_0=0$, the payoff is zero.
Only states with $\pi_i>0$ are relevant.
Put $M_i:=\max\{X_1,\ldots,X_i\}$.
A decision may be made only at a record
	state $(i,x)$, meaning that $N_0\ge i$ and $X_i=M_i=x$.
%%%%%%%%%%%%%%%%%%%%%%%%%%%%%%%%%%%%%%%%%%%%%%%
\subsection{Single stopping}
%%%%%%%%%%%%%%%%%%%%%%%%%%%%%%%%%%%%%%%%%%%%%%%
If the current record is selected, the conditional winning probability is
	\begin{align*}
		g_i^{[1]}(x)&=P(M_{N_0}=x\mid N_0\ge i,\ X_i=M_i=x)\notag\\
		&=\frac1{\pi_i x^i}\sum_{k=i}^{\bar N}\delta_kx^k.
	\end{align*}
The substochastic kernel of the next-record process is
	\begin{align*}
		K_{ij}(x,dy):=\frac{\pi_j}{\pi_i}x^{j-i-1}\,dy,
			\qquad j>i,\quad x<y<1.
	\end{align*}
Its defect is the probability that the random horizon occurs before the
	next record.
Consequently, the value function satisfies
	\begin{align*}
		V_i^{[1]}(x)=\max\left\{g_i^{[1]}(x),
			\sum_{j=i+1}^{\bar N}\int_x^1V_j^{[1]}(y)K_{ij}(x,dy)
			\right\}.
	\end{align*}
When $\bar N<\infty$, $V_{\bar N}^{[1]}(x)=1$.
Define the one-step look-ahead difference
	\begin{align*}
		G_i^{[1]}(x):=g_i^{[1]}(x)-
			\sum_{j=i+1}^{\bar N}\int_x^1g_j^{[1]}(y)K_{ij}(x,dy)
	\end{align*}
	and its positive rescaling
	\begin{align}\label{random_full_H1}
		H_i^{[1]}(x):=\pi_i x^iG_i^{[1]}(x)=\sum_{j=i}^{\bar N}x^j d_j^{[1]}(x),
	\end{align}
	where
	\begin{align}\label{random_full_d1}
		d_j^{[1]}(x):=\delta_j-f_j^{[1]}(x) \quad\text{and}\quad
		f_j^{[1]}(x):=\sum_{k=j+1}^{\bar N}
			\frac{1-x^{k-j}}{k-j}\,\delta_k.
	\end{align}
For $\bar N=\infty$ and $0<x<1$, absolute convergence follows from
	$|d_j^{[1]}(x)|\le\pi_j\le1$. At $x=1$ the sum is $\pi_i$.
Continuity there follows directly from the next-record formula:
	$g_i^{[1]}(x)\to1$ by dominated convergence, and the next-record term
	is bounded by $1-g_i^{[1]}(x)\to0$.
Since $\pi_i x^i>0$ for $x>0$, $G_i^{[1]}(x)$ and
	$H_i^{[1]}(x)$ have the same sign.

Porosi\'nski's single-crossing condition is
	\begin{align}\tag{Por}\label{Por_condition}
		d_i^{[1]}(x)\ge0
			\quad\Longrightarrow\quad
		d_j^{[1]}(y)\ge0
			\quad\text{for every }j>i\text{ and }y\ge x.
	\end{align}
For each relevant $i$, define
	\begin{align*}
		\bar b_i^{[1]}:=\inf\{x\in(0,1]:H_i^{[1]}(x)\ge0\}.
	\end{align*}
The infimum may equal zero.
Notice that $H_i^{[1]}(1)=\pi_i>0$, so the defining set is nonempty.
%%%%%%%%%%%%%%%%%%%%%%%%%%%%%%%%%%%%%%%%%%%%%%%
\begin{theorem}[Porosi\'nski~\cite{porosinski}]
\label{th_random_full_single}
Assume \eqref{Por_condition}.
Then the single-stopping problem is
	monotone and
	\begin{align}\label{random_full_tau1}
		\tau_*^{[1]}:=\inf\{i\ge1:N_0\ge i,\ X_i=M_i,\ X_i\ge \bar b_i^{[1]}\}
	\end{align}
	is optimal, with $\inf\varnothing:=\partial$.
Moreover,
	\begin{align*}
		0\le\cdots\le \bar b_{i+1}^{[1]}\le \bar b_i^{[1]}\le\cdots\le \bar b_1^{[1]}\le1.
	\end{align*}
\end{theorem}
%%%%%%%%%%%%%%%%%%%%%%%%%%%%%%%%%%%%%%%%%%%%%%%
\begin{proof}
For fixed $x$, condition \eqref{Por_condition} implies that the sequence
	$(d_j^{[1]}(x))_{j\ge i}$ changes sign at most once, from negative to
	nonnegative.
If $H_i^{[1]}(x)\ge0$ and $d_i^{[1]}(x)<0$, then
	\begin{align*}
		H_{i+1}^{[1]}(x)=H_i^{[1]}(x)-x^id_i^{[1]}(x)>0.
	\end{align*}
If $d_i^{[1]}(x)\ge0$, all terms in $H_{i+1}^{[1]}(x)$ are nonnegative.
Iteration therefore gives $H_j^{[1]}(x)\ge0$ for every $j>i$.

It remains to account for the increase of the record value.
The functions $d_j^{[1]}(x)$ are nondecreasing in $x$.
Suppose $H_i^{[1]}(x)\ge0$ and $x>0$. Let $k\ge i$ be the first
	index at which $d_k^{[1]}(x)\ge0$. Such an index exists since otherwise
	the sum defining $H_i^{[1]}(x)$ would be strictly negative.
For $y\ge x$ and $c=y/x\ge1$,
	\begin{align*}
		\sum_{j=i}^{\bar N}y^jd_j^{[1]}(x)
			=\sum_{j=i}^{\bar N}c^jx^jd_j^{[1]}(x)
			\ge c^k\sum_{j=i}^{\bar N}x^jd_j^{[1]}(x)\ge0,
	\end{align*}
	because $c^j\le c^k$ on the negative part and $c^j\ge c^k$ on the
	nonnegative part.
Since $d_j^{[1]}(y)\ge d_j^{[1]}(x)$ for every $j$, it follows that
	\begin{align*}
		H_i^{[1]}(y)=\sum_{j=i}^{\bar N}y^jd_j^{[1]}(y)
			\ge\sum_{j=i}^{\bar N}y^jd_j^{[1]}(x)\ge0.
	\end{align*}
Thus the stopping set is preserved under every
	next-record transition $(i,x)\mapsto(j,y)$ with $j>i$ and $y>x$, and
	the embedded problem is monotone.
If $\bar N<\infty$, Theorem~\ref{th:framework-ola}, applied to the embedded record
	process, gives \eqref{random_full_tau1}.
If $\bar N=\infty$, the number of record transitions is unbounded, and we use instead the
	single-stopping monotone case theorem of the companion paper~\cite[Section~2.3]{ano2026last}:
	the rewards are bounded by one, so that its integrability condition holds, and since
	$N_0$ is almost surely finite, the embedded reward vanishes from some random index on.
Hence \eqref{random_full_tau1} is optimal for finite and infinite
	$\bar N$ alike.
The ordering of the thresholds follows from the inclusions
	$\{x:H_i^{[1]}(x)\ge0\}\subset\{x:H_{i+1}^{[1]}(x)\ge0\}$ established
	above.
\end{proof}
%%%%%%%%%%%%%%%%%%%%%%%%%%%%%%%%%%%%%%%%%%%%%%%
\subsection{Multiple stopping}
%%%%%%%%%%%%%%%%%%%%%%%%%%%%%%%%%%%%%%%%%%%%%%%
Suppose that at most $m$ records may be selected and that we
	win if the overall maximum is among the selected observations.
Let $V_i^{[\ell]}(x)$ be the optimal conditional winning probability at
	state $(i,x)$ with $\ell$ selections remaining, and put
	$V_i^{[0]}(x):=0$.
The values of selecting and rejecting the current
	record are
	\begin{align*}
		g_i^{[\ell]}(x)&:=g_i^{[1]}(x)+
			\sum_{j=i+1}^{\bar N}\int_x^1V_j^{[\ell-1]}(y)K_{ij}(x,dy),\notag\\
		c_i^{[\ell]}(x)&:=\sum_{j=i+1}^{\bar N}\int_x^1V_j^{[\ell]}(y)K_{ij}(x,dy),
	\end{align*}
	so that
	\begin{align*}
		V_i^{[\ell]}(x)=\max\{g_i^{[\ell]}(x),c_i^{[\ell]}(x)\}.
	\end{align*}
Define
	\begin{align*}
		G_i^{[\ell]}(x):=g_i^{[\ell]}(x)-
			\sum_{j=i+1}^{\bar N}\int_x^1g_j^{[\ell]}(y)K_{ij}(x,dy),
			\qquad
		H_i^{[\ell]}(x):=\pi_i x^iG_i^{[\ell]}(x).
	\end{align*}
For finite $\bar N$, if the previous levels are monotone with upper-interval stopping sets,
	Corollary~\ref{cor:framework-recursion} yields, for $\ell\ge2$,
	\begin{align}\label{random_full_H_recursion}
		H_i^{[\ell]}(x)=H_i^{[1]}(x)+\sum_{j=i+1}^{\bar N}x^{j-1}
			\int_{\max\{x,\bar b_j^{[\ell-1]}\}}^1
			y^{-j}H_j^{[\ell-1]}(y)\,dy.
	\end{align}
Here $	 \bar b_i^{[\ell]}:=\inf\{x\in(0,1]:H_i^{[\ell]}(x)\ge0\}.$
Formula \eqref{random_full_H_recursion} also gives
	\begin{align}\label{random_full_d_recursion}
		H_i^{[\ell]}(x)
			&=\sum_{j=i}^{\bar N}x^jd_j^{[\ell]}(x),\\
		d_j^{[\ell]}(x)
			&=d_j^{[1]}(x)+
			\int_{\max\{x,\bar b_{j+1}^{[\ell-1]}\}}^1
			y^{-j-1}H_{j+1}^{[\ell-1]}(y)\,dy,
			\qquad j<\bar N, \notag
	\end{align}
	with $d_{\bar N}^{[\ell]}=\delta_{\bar N}$ when $\bar N<\infty$.
The shift from $j$ to $j+1$ in \eqref{random_full_d_recursion} is
	essential.

For level $\ell$, consider the following levelwise condition:
	\begin{align*}
		&x\longmapsto d_j^{[\ell]}(x)
			\text{ is nondecreasing for every }j,\notag\\
		&d_i^{[\ell]}(x)\ge0
			\quad\Longrightarrow\quad
		d_j^{[\ell]}(x)\ge0
			\quad\text{for every }j>i. \tag{$\mathrm{Por}_\ell$}
	\end{align*}
At level one, the first property follows directly from
	\eqref{random_full_d1}, and the second is Porosi\'nski's condition
	\eqref{Por_condition}.
The level-one condition does not, by itself,
	imply $(\mathrm{Por}_\ell)$ at every higher level; the latter must be
	verified from \eqref{random_full_H_recursion} or
	\eqref{random_full_d_recursion}.
%%%%%%%%%%%%%%%%%%%%%%%%%%%%%%%%%%%%%%%%%%%%%%%
\begin{theorem}\label{th_random_full_multiple}
Let $1\le m<\infty$, assume $\bar N<\infty$, and suppose that
	$(\mathrm{Por}_\ell)$ holds for every $\ell=1,\ldots,m$.
Then the problem is monotone at every level.
Define the stopping times recursively by
	\begin{align}
		\tau_*^{[m]}&:=\inf\{i\ge1:N_0\ge i,\ X_i=M_i,\ X_i\ge \bar b_i^{[m]}\},\notag\\
		\tau_*^{[\ell]} &:=\inf\{i>\tau_*^{[\ell+1]}:N_0\ge i,\ X_i=M_i,
			\ X_i\ge \bar b_i^{[\ell]}\},
			\quad \ell=m-1,\ldots,1,
			\label{random_full_taum}
	\end{align}
	where an empty set gives $\partial$.
Then $\vec\tau_*^{[m]}=(\tau_*^{[m]},\ldots,\tau_*^{[1]})$ is optimal.
Furthermore,
	\begin{align}\label{random_full_threshold_order}
		0\le \bar b_i^{[m]}\le \bar b_i^{[m-1]}\le\cdots\le \bar b_i^{[1]}\le1
			\qquad(1\le i\le\bar N).
	\end{align}
\end{theorem}
%%%%%%%%%%%%%%%%%%%%%%%%%%%%%%%%%%%%%%%%%%%%%%%
\begin{proof}
We argue by induction on $\ell$.
If the problem is monotone through
	level $\ell-1$, Corollary~\ref{cor:framework-recursion} identifies the functions defined by
	\eqref{random_full_H_recursion} and \eqref{random_full_d_recursion} with
	the level-$\ell$ one-step look-ahead function, that is,
	$H_i^{[\ell]}=\pi_ix^iG_i^{[\ell]}$.
The argument in the proof of Theorem~\ref{th_random_full_single}, with
	$d^{[1]}$ replaced by $d^{[\ell]}$, shows that
	$(\mathrm{Por}_\ell)$ makes the level-$\ell$ stopping set invariant
	under every next-record transition.
Hence the problem is monotone at
	every level, and Theorem~\ref{th:framework-ola} gives the recursively
	ordered vector \eqref{random_full_taum}.
Corollary~\ref{cor:framework-recursion}
	gives $G_i^{[m]}(x)\ge\cdots\ge G_i^{[1]}(x)$, which implies
	\eqref{random_full_threshold_order}.
\end{proof}

%%%%%%%%%%%%%%%%%%%%%%%%%%%%%%%%%%%%%%%%%%%%%%%
\begin{theorem}%[Automatic monotonicity in the record value]
\label{th:random-auto-x-monotonicity}
Assume $\bar N<\infty$.  At level one, every
	$x\mapsto d_j^{[1]}(x)$ is nondecreasing and $d_j^{[1]}(x)\le\delta_j$.
If the problem is monotone with upper-interval stopping sets through level $\ell-1$, then the recursion
	\eqref{random_full_d_recursion} gives, for every $j$,
	\begin{align*}
		 x\longmapsto d_j^{[\ell]}(x)\quad\text{nondecreasing},\qquad
			 d_j^{[\ell]}(x)\le\delta_j.
	\end{align*}
Consequently, in Theorem~\ref{th_random_full_multiple} the
	$x$-monotonicity part of $(\mathrm{Por}_\ell)$ is automatic at each inductive step.  
It suffices to verify the index-wise sign implication at each level.
\end{theorem}
%%%%%%%%%%%%%%%%%%%%%%%%%%%%%%%%%%%%%%%%%%%%%%%
\begin{proof}
Put
	\begin{align*}
		 F_j(y)&:=\sum_{k=j+1}^{\bar N}y^{k-j-1}\delta_k,\\
		 S_j^{[\ell-1]}(y) &:=\sum_{k=j+1}^{\bar N}y^{k-j-1}d_k^{[\ell-1]}(y),\\
 			R_j^{[\ell-1]}(y)&:=F_j(y)-S_j^{[\ell-1]}(y).
	\end{align*}
At the first level, $d_j^{[1]}(x)=\delta_j-\int_x^1F_j(y)\,dy$.
Suppose that monotonicity has been proved through level
	$\ell-1$ and, inductively, $d_k^{[\ell-1]}\le\delta_k$.
The threshold form of the preceding stopping regions
	turns \eqref{random_full_d_recursion} into
	\begin{align}
 		d_j^{[\ell]}(x)&=d_j^{[1]}(x)+\int_x^1
       		\bigl(S_j^{[\ell-1]}(y)\bigr)^+\,dy\notag\\
		 &=\delta_j-\int_x^1 \min\bigl\{F_j(y),R_j^{[\ell-1]}(y)\bigr\}\,dy.
 		\label{eq:random-d-min-representation}
	\end{align}
Since $F_j\ge0$ and $R_j^{[\ell-1]}=\sum_{k>j}y^{k-j-1}
	(\delta_k-d_k^{[\ell-1]})\ge0$, the integrand is nonnegative.  
This proves both assertions and closes the induction.  
The final statement follows by applying this
	argument at each step of Theorem~\ref{th_random_full_multiple}.
\end{proof}

\begin{example}
\label{ex:random-por-counterexample}
Take $\bar N=11$ and
\begin{align}\label{eq:random-por-counterexample-masses}
 	100(\delta_1,\ldots,\delta_{11})
  	=(2,2,4,6,9,9,9,9,10,20,20).
\end{align}
Here the one-right condition $({\rm Por}_1)$ holds; in
	fact $({\rm Por}_\ell)$ holds for $\ell=1,2,3,4$.
However, the level-five coefficient functions satisfy
\begin{align}\label{eq:random-por-counterexample-signs}
	 0.0003509&<d_1^{[5]}(1/50)<0.0005698,\\
 	-0.0014133&<d_2^{[5]}(1/50)<-0.0011816.
\end{align}
Consequently $({\rm Por}_5)$ fails: an earlier index has
	a positive coefficient while the following index has a
	negative coefficient.  
In particular, even a nondecreasing mass function $(\delta_j)$ does not 
	in general ensure the levelwise sign implications.  
\end{example}
%%%%%%%%%%%%%%%%%%%%%%%%%%%%%%%%%%%%%%%%%%%%%%%
\paragraph{Rational-arithmetic verification of the counterexample.}
%%%%%%%%%%%%%%%%%%%%%%%%%%%%%%%%%%%%%%%%%%%%%%%
For the weights in \eqref{eq:random-por-counterexample-masses},
	all bounds in \eqref{eq:random-por-counterexample-signs}
	can be verified using rational arithmetic, without a
	floating-point assumption.  
The function $d_j^{[1]}$ is a polynomial with rational coefficients:
\begin{align*}
 	d_j^{[1]}(x)=\delta_j-\sum_{k=j+1}^{11}
  	 \frac{\delta_k}{k-j}(1-x^{k-j}).
\end{align*}
It is nondecreasing in $x$.  For $j=1,\ldots,9$, its
	unique zero lies in the following open interval;
	all endpoints in the table have denominator $10^6$.
\begin{center}
\footnotesize
\begin{tabular}{|c|rrrrrrrrr|}
\hline
$j$&1&2&3&4&5&6&7&8&9\\\hline
lower numerator&978231&977970&951828&919541&855158&839123&819718&796210&732050\\
upper numerator&978232&977971&951829&919542&855159&839124&819719&796211&732051\\
\hline
\end{tabular}
\end{center}
Each interval is certified by substituting its rational
	endpoints into the displayed polynomial and checking strict
	opposite signs.  
Furthermore $d_{10}^{[1]}(x)=x/5\ge0$ and $d_{11}^{[1]}(x)=1/5$.  
The ordered roots prove $({\rm Por}_1)$.

At each subsequent level, once the preceding levels have been verified, use
	\eqref{eq:random-d-min-representation}, equivalently
	\begin{align*}
		 d_j^{[\ell]}(x)=d_j^{[1]}(x)+\int_x^1\left(\sum_{k=j+1}^{11}
      			y^{k-j-1}d_k^{[\ell-1]}(y)\right)^+\,dy.
	\end{align*}
Take the rational mesh $x_q=q/12000$, $0\le q\le12000$.
If $L_{k,q}\le d_k^{[\ell-1]}(x_q)\le U_{k,q}$
	are rational enclosures, the nondecreasing dependence on
	$x$ bounds $d_k^{[\ell-1]}(y)$ on
	$[x_q,x_{q+1}]$ between $L_{k,q}$ and $U_{k,q+1}$.
Multiplying by $y^{k-j-1}\ge0$ and taking account of the
	sign of each endpoint gives rational lower and upper bounds
	for the integrand's positive part.  
Lower and upper Darboux sums yield enclosures for every integral.  
Repeating this through levels two to five gives the bounds in
	\eqref{eq:random-por-counterexample-signs}.
For levels two through four, on every mesh cell and for each $j<11$
the enclosures give either $U_{j,q+1}<0$ or $L_{j+1,q}\ge0$.
This certifies the adjacent-index sign implications throughout the cell;
	at $\ell=2$, $j=9$ the endpoint case is checked by the
	exact identity $d_9^{[2]}(x)=(2x-x^2)/10\ge0$.
The enclosures can be carried out with integers scaled by
	$10^{22}$, with directed floor and ceiling rounding.
Thus the strict signs are independent of floating-point rounding.
%%%%%%%%%%%%%%%%%%%%%%%%%%%%%%%%%%%%%%%%%%%%%%%
\paragraph{Failure of monotonicity at level five.}
%%%%%%%%%%%%%%%%%%%%%%%%%%%%%%%%%%%%%%%%%%%%%%%
The example violates not only the sufficient condition $({\rm Por}_5)$ but
	forward invariance itself.
Put $x=1/50$.
Theorem~\ref{th:random-auto-x-monotonicity} gives
	$d_k^{[5]}(x)\le\delta_k$, and \eqref{random_full_d_recursion} gives
	$d_k^{[5]}(x)\ge d_k^{[1]}(x)$.
With \eqref{eq:random-por-counterexample-signs} we obtain
	\begin{align*}
		x^{-2}H_2^{[5]}(x)&\le d_2^{[5]}(x)+\sum_{k=3}^{11}x^{k-2}\delta_k
			<-0.0011816+0.0008248<0,\\
		x^{-1}H_1^{[5]}(x)&\ge d_1^{[5]}(x)+x\,d_2^{[5]}(x)
			+\sum_{k=3}^{11}x^{k-1}d_k^{[1]}(x)\\
			&>0.0003509-0.0000283-0.0000835>0.
	\end{align*}
Hence the state $(1,x)$ belongs to the level-five stopping set.
By continuity $H_2^{[5]}(y)<0$ for all $y>x$ sufficiently close to $x$, and
	the record chain moves from $(1,x)$ to such a state $(2,y)$ with positive
	probability.
The level-five problem is therefore not monotone, although the one-selection
	problem is.
This answers in the negative the expectation stated in~\cite{ano2000rims} that
	monotonicity of the one-selection problem carries over to several selections.

A stronger hypothesis than $({\rm Por}_1)$ is the
	\emph{pointwise index monotonicity}
\begin{align}\label{eq:random-initial-index-order}
 	d_j^{[1]}(x)\le d_{j+1}^{[1]}(x)
 	\quad\text{for every $j$ and $x\in[0,1]$.}
\end{align}
Whether \eqref{eq:random-initial-index-order} alone implies
	$d_j^{[\ell]}(x)\le d_{j+1}^{[\ell]}(x)$ for all levels
	is not established here.  
The counterexample in Example~\ref{ex:random-por-counterexample} does not settle
	this stronger question, because its first-level coefficients
	are not pointwise ordered in $j$.
Thus no general index-order propagation theorem is claimed
	without an additional argument.  
The following uniform case, on the other hand, admits a complete inductive proof.

\medskip
For an unbounded horizon, finite truncations satisfying the preceding levelwise conditions obey
	\eqref{random_full_H_recursion}.
Extending Theorem~\ref{th_random_full_multiple} requires a separate convergence
	and attainment argument; the levelwise single-crossing conditions alone do
	not suffice.

The qualification in Theorem~\ref{th_random_full_multiple} is essential:
	single-stopping single-crossing need not persist at higher levels.
Example~\ref{ex:random-por-counterexample} above gives an explicit
	finite counterexample, even with nondecreasing horizon masses.
\subsection{Representative Random-Horizon Models}
\subsubsection{Uniform Random Horizon}
Let $N_0$ be uniform on $\{1,\ldots,N\}$.
Then
	\begin{align*}
		d_j^{[1]}(x)=\frac1N\left(1-\sum_{k=1}^{N-j}\frac{1-x^k}{k}\right).
	\end{align*}
The multiple-threshold form of the optimal rule in this case was announced
	in~\cite{ano2000rims}; the next theorem gives a complete proof.
%%%%%%%%%%%%%%%%%%%%%%%%%%%%%%%%%%%%%%%%%%%%%%%
\begin{theorem}%[All-level single-crossing for a uniform random horizon]
\label{th:uniform-horizon-all-level-Por}
Suppose $N_0$ is uniform on $\{1,\ldots,N\}$.
For every $\ell\ge1$, $1\le j<N$, and $x\in[0,1]$,
	\begin{align*}
		 d_j^{[\ell]}(x)\le d_{j+1}^{[\ell]}(x)\le\frac1N,
	\end{align*}
	and $x\mapsto d_j^{[\ell]}(x)$ is nondecreasing.
In particular, $(\mathrm{Por}_\ell)$ holds at every level,
	so the optimal threshold rule and threshold ordering in
Theorem~\ref{th_random_full_multiple} hold for the uniform horizon
	without any additional single-crossing assumption.
\end{theorem}
%%%%%%%%%%%%%%%%%%%%%%%%%%%%%%%%%%%%%%%%%%%%%%%
\begin{proof}
Write $\delta=1/N$ and, for $j<N$, put
\begin{align*}
 	B_j(y)&:=\delta\sum_{k=j+1}^N y^{k-j-1},\\
 	R_j^{[\ell-1]}(y)&:=\sum_{k=j+1}^N y^{k-j-1}
          \bigl(\delta-d_k^{[\ell-1]}(y)\bigr).
\end{align*}
For the initial level, interpret $d_k^{[0]}\equiv0$.
The level-one formula gives
\begin{align*}
 	d_j^{[1]}(x)=\delta-\int_x^1 B_j(y)\,dy.
\end{align*}
Since $B_j(y)\ge B_{j+1}(y)\ge0$, it follows that
	$d_j^{[1]}(x)\le d_{j+1}^{[1]}(x)\le\delta$,
	and $d_j^{[1]}$ is nondecreasing in $x$.
Thus $(\mathrm{Por}_1)$ holds and the level-one stopping set is
	forward invariant by Theorem~\ref{th_random_full_single}.

Suppose that the claimed properties, and hence monotonicity of the
	multiple-stopping problem, hold through level $\ell-1$.
By \eqref{random_full_d_recursion} and the upward-closed form of the
	level-$(\ell-1)$ stopping sets,
\begin{align*}
	 d_j^{[\ell]}(x)&=d_j^{[1]}(x)+\int_x^1
    		\left(\sum_{k=j+1}^N y^{k-j-1}d_k^{[\ell-1]}(y)\right)^+\,dy\\
	 &=\delta-\int_x^1\min\{B_j(y),R_j^{[\ell-1]}(y)\}\,dy,
\end{align*}
	where $s^+:=\max\{s,0\}$ and we used
	$B_j-(B_j-R_j^{[\ell-1]})^+=\min\{B_j,R_j^{[\ell-1]}\}$.

By the induction hypothesis,
	$a_k(y):=\delta-d_k^{[\ell-1]}(y)$ is nonnegative and
	nonincreasing in $k$.  
Therefore
	\begin{align*}
 	R_j^{[\ell-1]}(y)=\sum_{r=0}^{N-j-1}y^r a_{j+1+r}(y)
 		\ge\sum_{r=0}^{N-j-2}y^r a_{j+2+r}(y)
  		 =R_{j+1}^{[\ell-1]}(y)\ge0.
	\end{align*}
Also $B_j(y)\ge B_{j+1}(y)\ge0$. 
Hence
	\begin{align*}
 		0\le\min\{B_{j+1}(y),R_{j+1}^{[\ell-1]}(y)\}
 			\le\min\{B_j(y),R_j^{[\ell-1]}(y)\}.
	\end{align*}
The integral representation now implies
	\begin{align*}
 		d_j^{[\ell]}(x)\le d_{j+1}^{[\ell]}(x)\le\delta,
	\end{align*}
	and $d_j^{[\ell]}(x)$ is nondecreasing in $x$.
For $j=N$ we have $d_N^{[\ell]}=\delta$, so the endpoint is included.  
Thus $(\mathrm{Por}_\ell)$ holds; by Theorem~\ref{th_random_full_multiple} 
	the level-$\ell$ problem is monotone, closing the induction.
\end{proof}

For one selection, Porosi\'nski's threshold is the smallest $x$ for which
	\begin{align*}
		\sum_{j=i}^{N}x^j-\sum_{j=i}^{N-1}x^j\sum_{k=1}^{N-j}\frac{1-x^k}{k}\ge0.
	\end{align*}
For $N=10$, direct backward calculation gives the
	thresholds in Table~\ref{tab:random_full_thresholds}.
\begin{table}[H]
\centering
\small
\begin{tabular}{|c|cccccccccc|}
\hline
$i$&1&2&3&4&5&6&7&8&9&10\\ \hline
$\bar b_i^{[1]}$&0.7858&0.7618&0.7317&0.6931&0.6416&0.5697&0.4627&0.2899&0&0\\
$\bar b_i^{[2]}$&0.5703&0.5226&0.4630&0.3866&0.2853&0.1451&0&0&0&0\\
$\bar b_i^{[3]}$&0.2079&0.1176&0.0040&0&0&0&0&0&0&0\\ 
\hline
\end{tabular}
\caption{Thresholds for the full-information best-choice problem when
$N_0$ is uniform on $\{1,\ldots,10\}$.}
\label{tab:random_full_thresholds}
\end{table}
For one selection, the limiting winning probability is approximately
	$0.43517$~\cite{porosinski2002,samuels2004}; the multiple-selection
	limits are derived below.

We now let the upper bound of the uniform horizon tend to infinity.
For each $N$, let $N_0^{(N)}$ be uniform on
	$\{1,\ldots,N\}$, and denote the optimal winning probability with
	$\ell$ selection opportunities by $p_{N,\mathrm{u}}^{[\ell]}$.
The following residual-horizon recursion is useful both for numerical
	calculation and for passage to the limit.

Suppose that the current observation is a record of value $x$ and that
	there are $r$ further potential observation positions.
Conditional on having reached the current position, the actual number of future
	observations is uniform on $\{0,1,\ldots,r\}$.
Let $\mathsf U_r^{[\ell]}(x)$ be the optimal winning probability when the
	current record has not been selected and $\ell$ selections remain, and
	let $\mathsf S_r^{[\ell]}(x)$ be the corresponding value when the
	current record has already been selected and $\ell$ further selections
	remain.
Put
	\begin{align*}
		\mathsf D_r^{[\ell]}(x)&:=\max\{\mathsf U_r^{[\ell]}(x),
			\mathsf S_r^{[\ell-1]}(x)\},\qquad \ell\ge1,
			\notag\\
		\mathsf D_r^{[0]}(x)&:=0.
	\end{align*}
Then
	\begin{align}
		\mathsf U_r^{[\ell]}(x)&=\frac{r}{r+1}\left[ x\mathsf U_{r-1}^{[\ell]}(x)
			+\int_x^1\mathsf D_{r-1}^{[\ell]}(y)\,dy\right],
			\label{random_uniform_U_recursion}\\
		\mathsf S_r^{[\ell]}(x)
			&=\frac1{r+1}+\frac{r}{r+1}\left[ x\mathsf S_{r-1}^{[\ell]}(x)
			+\int_x^1\mathsf D_{r-1}^{[\ell]}(y)\,dy
			\right],
			\label{random_uniform_S_recursion}
	\end{align}
	with
	$\mathsf U_0^{[\ell]}(x)=0, \ \mathsf S_0^{[\ell]}(x)=1$ 
	and $\mathsf U_r^{[0]}(x)=0.$
Consequently,
	\begin{align}
		p_{N,\mathrm{u}}^{[\ell]}=\int_0^1\mathsf D_{N-1}^{[\ell]}(x)\,dx.
			\label{random_uniform_finite_probability}
	\end{align}
Subtracting \eqref{random_uniform_U_recursion} from
	\eqref{random_uniform_S_recursion} shows that the value of having
	selected the current record is independent of the number of further
	selection opportunities:
	\begin{align*}
		\mathsf S_r^{[\ell]}(x)-\mathsf U_r^{[\ell]}(x)
			=\Delta_r(x):=\frac{1-x^{r+1}}{(r+1)(1-x)},
	\end{align*}
	where the right-hand side is interpreted as one at $x=1$.

The boundary layer is again obtained by putting
	$x=\exp(-z/r),\ z\ge0.$
Under this scaling, put
	\begin{align*}
		q_r(z):=\Delta_r(e^{-z/r}),\qquad r\ge1,
	\end{align*}
	with $q_r(0):=1$.
Then
	\begin{align*}
		q_r(z)\longrightarrow q(z):=\frac{1-e^{-z}}{z},
			\qquad q(0):=1,
	\end{align*}
	locally uniformly on $[0,\infty)$.
For later use define the scaled
	finite continuation and decision values
	\begin{align}
		\widetilde u_r^{[\ell]}(z)
			&:=\mathsf U_r^{[\ell]}(e^{-z/r}),\notag\\
		\widetilde d_r^{[\ell]}(z)
			&:=\max\{\widetilde u_r^{[\ell]}(z),
			\widetilde u_r^{[\ell-1]}(z)+q_r(z)\},
			\qquad r\ge1,
			\label{random_uniform_scaled_values}
	\end{align}
	where $\widetilde u_r^{[0]}\equiv0$, and put
	$\widetilde d_0^{[\ell]}:=1$ for $\ell\ge1$.
%%%%%%%%%%%%%%%%%%%%%%%%%%%%%%%%%%%%%%%%%%%%%%%
\begin{lemma}%[Stability of the uniform-horizon dynamic programming recursion]
\label{lem:random-uniform-Bellman-stability}
For a uniformly bounded measurable family
	$\mathbf f=(f_0,f_1,f_2,\ldots)$, define
	\begin{align}
		(\mathcal L_r^{\mathrm d}\mathbf f)(z)
			:=&\ \frac{e^{-z(r-1)/r}(1-e^{-z/r})}{r+1}f_0 \notag\\
		&+\frac1{r+1}\sum_{k=1}^{r-1}\frac{k+1}{k}
			e^{-z(r-k-1)/r}
			\int_0^{kz/r}e^{-w/k}f_k(w)\,dw,
			\qquad r\ge1,
			\label{random_uniform_discrete_operator}
	\end{align}
	and, for bounded continuous $f$,
	\begin{align}
		(\mathcal Lf)(z)
			&:=\int_0^1e^{-z(1-t)}\left(\int_0^{tz}f(w)\,dw\right)dt
			\label{random_uniform_limit_operator}\\
		&=\frac{e^{-z}}{z}\int_0^ze^t
			\left(\int_0^tf(w)\,dw\right)dt,
			\qquad z>0,
			\notag
	\end{align}
	with $(\mathcal Lf)(0):=0$.
Then:
\begin{enumerate}
	\item[\textup{(i)}] if $f_k\to f$ locally uniformly, then
		$\mathcal L_r^{\mathrm d}\mathbf f\to\mathcal Lf$ locally uniformly;
	\item[\textup{(ii)}]
		\begin{align*}
			(\mathcal L_r^{\mathrm d}\mathbf 1)(z)=1-q_r(z),
				\qquad
			(\mathcal L\mathbf 1)(z)=1-q(z);
		\end{align*}
	\item[\textup{(iii)}] let $a_r,a:[0,\infty)\to[0,1]$ be continuous with
		$a_r\to a$ locally uniformly.
	Suppose $w_r:[0,\infty)\to[0,1]$
		satisfies
		\begin{align*}
			w_r=\mathcal L_r^{\mathrm d}\mathbf m,
				\qquad
			m_k:=\max\{w_k,a_k\},
		\end{align*}
		with an arbitrary $m_0\in[0,1]$.
	Then $w_r\to w$ locally uniformly,
		where $w$ is the unique continuous $[0,1]$-valued solution of
		\begin{align*}
			w=\mathcal L\max\{w,a\}.
		\end{align*}
\end{enumerate}
\end{lemma}
%%%%%%%%%%%%%%%%%%%%%%%%%%%%%%%%%%%%%%%%%%%%%%%
\begin{proof}[Proof of Lemma~\ref{lem:random-uniform-Bellman-stability}]
The local uniform convergence $q_r\to q$ follows from
	\begin{align*}
		q_r(z)
			=\frac{\phi((1+r^{-1})z)}{\phi(z/r)},
			\qquad
		\phi(s):=\frac{1-e^{-s}}{s},\quad \phi(0):=1.
	\end{align*}

To prove (i), fix $R<\infty$ and first discard the finitely many terms
	$k\le A$ in \eqref{random_uniform_discrete_operator}.
For the unit family their total mass is at most
	\begin{align*}
		\frac{1-e^{-R/r}}{r+1}\sum_{k=0}^{A}(k+1)
			\le \frac{R(A+1)(A+2)}{2r(r+1)},
	\end{align*}
	so for every uniformly bounded family their contribution is
	$o_{r\to\infty}(1)$ uniformly on $0\le z\le R$.
On $k>A$, local uniform convergence permits $f_k$ to be replaced by $f$, while
	$e^{-w/k}=1+O_R(A^{-1})$,
	$e^{-z(r-k-1)/r}=e^{-z(1-k/r)}(1+O_R(r^{-1}))$, and
	$r(k+1)/(k(r+1))=1+O(A^{-1})$.
Hence, first as $r\to\infty$ and then
	$A\to\infty$,
	\begin{align*}
		(\mathcal L_r^{\mathrm d}\mathbf f)(z)
			=\frac1r\sum_{k=1}^{r-1}e^{-z(1-k/r)}
			\int_0^{(k/r)z}f(w)\,dw+o_R(1).
	\end{align*}
The summand is continuous jointly in $(z,k/r)$ on
	$[0,R]\times[0,1]$, so the sum converges uniformly to
	\eqref{random_uniform_limit_operator}.

For (ii), iterating the linear recursion
	\eqref{random_uniform_U_recursion} with a unit decision value gives
	\begin{align*}
		(\mathcal L_r^{\mathrm d}\mathbf1)(z)
			=\frac1{r+1}\sum_{k=0}^{r-1}(k+1)
			x^{r-k-1}(1-x),
			\qquad x=e^{-z/r},
	\end{align*}
	which is $1-\Delta_r(x)=1-q_r(z)$.
Passing to the limit, or evaluating
	\eqref{random_uniform_limit_operator} at $f\equiv1$, gives the second
	identity.

For (iii), fix $R<\infty$.
Since $q$ is positive and decreasing on
	$[0,R]$,
	\begin{align*}
		\rho_R:=\sup_{0\le z\le R}(\mathcal L\mathbf1)(z)=1-q(R)<1.
	\end{align*}
Thus $T_ag:=\mathcal L\max\{g,a\}$ is a contraction on the closed
	subset $C([0,R];[0,1])$ with modulus $\rho_R$, and hence has a unique
	fixed point.
The fixed points for different $R$ agree on overlaps,
	because $(\mathcal Lf)(z)$ depends only on $f|_{[0,z]}$.

Let $d_r(R):=\|w_r-w\|_R$ and
	$\alpha_r(R):=\|a_r-a\|_R$.
Part (i) and the one-Lipschitz
	property of the maximum imply, after splitting
	\eqref{random_uniform_discrete_operator} at a fixed $A$,
	\begin{align*}
		d_r(R)
			\le \eta_r(R)+\varepsilon_{r,A}(R)
			+\rho_{R,r}\left[
			\sup_{A<k<r}d_k(R)+\sup_{k>A}\alpha_k(R)
			\right],
	\end{align*}
	where $\eta_r(R)\to0$, $\varepsilon_{r,A}(R)\to0$ as
	$r\to\infty$ for every fixed $A$, and
	$\rho_{R,r}:=\sup_{z\le R}(1-q_r(z))\to\rho_R<1$.
Taking $\limsup_{r\to\infty}$ and then $A\to\infty$ gives
	$L_R\le\rho_RL_R$ for
	$L_R:=\limsup_r d_r(R)$, because
	$\sup_{k>A}\alpha_k(R)\to0$.
Hence $L_R=0$, proving local uniform
	convergence.
\end{proof}
%%%%%%%%%%%%%%%%%%%%%%%%%%%%%%%%%%%%%%%%%%%%%%%
\begin{lemma}%[Forgetting the unselected initial record]
\label{lem:random-uniform-forgetting}
For every $r\ge0$, $\ell\ge1$, and $x\in[0,1]$,
	\begin{align}
		0\le \mathsf U_r^{[\ell]}(0)-\mathsf U_r^{[\ell]}(x)
			\le \Delta_r(x).
			\label{random_uniform_forgetting_bound}
	\end{align}
Moreover, $x\mapsto\mathsf U_r^{[\ell]}(x)$ is nonincreasing.
\end{lemma}
%%%%%%%%%%%%%%%%%%%%%%%%%%%%%%%%%%%%%%%%%%%%%%%
\begin{proof}
Couple the two problems with the same future observations and the same
	residual horizon, which is uniform on $\{0,1,\ldots,r\}$.
Starting from the unselected record zero, the decision maker can imitate any
	strategy available from record $x$ by ignoring observations not
	exceeding $x$; hence the left inequality holds.
The same imitation argument, applied to two records $x'\le x$, shows that
	$\mathsf U_r^{[\ell]}(x')\ge\mathsf U_r^{[\ell]}(x)$.

Let $A$ be the event that some future observation exceeds $x$ before
	the random horizon.
On $A$, after the first such observation the two
	problems have the same record value and the problem started from zero
	has no advantage that cannot be matched by the problem started from
	$x$: the latter has used no more selection opportunities and can follow
	the same subsequent decisions.
Therefore any additional winning
	probability obtainable from the lower initial record is supported on
	$A^c$.
Conditional on a residual horizon of length $j$, the probability
	of $A^c$ is $x^j$, and hence
	\begin{align*}
		P(A^c)=\frac1{r+1}\sum_{j=0}^r x^j=\Delta_r(x),
	\end{align*}
	which proves \eqref{random_uniform_forgetting_bound}.
\end{proof}

Let $\widehat u_0\equiv0$.
For $\ell\ge1$, define $\widehat u_\ell$ as the unique bounded solution of the nonlinear
	Volterra equation
	\begin{align}
		z\widehat u_\ell'(z)+(1+z)\widehat u_\ell(z)
			=\int_0^z\max\{\widehat u_\ell(w),
			\widehat u_{\ell-1}(w)+q(w)\}\,dw,
			\qquad
		\widehat u_\ell(0)=0.
			\label{random_uniform_limit_Bellman}
	\end{align}
The extra constant one in the coefficient $1+z$, which is absent in
	the fixed-horizon equation, represents the hazard that the uniform
	random horizon ends at the current record epoch.
%%%%%%%%%%%%%%%%%%%%%%%%%%%%%%%%%%%%%%%%%%%%%%%
\begin{theorem}\label{th_random_uniform_asymptotic_values}
For every fixed $\ell\ge1$,
	\begin{align*}
		\mathsf U_r^{[\ell]}(e^{-z/r})
			\longrightarrow\widehat u_\ell(z)
	\end{align*}
	locally uniformly for $z\ge0$, where $\widehat u_\ell$ is determined
	by \eqref{random_uniform_limit_Bellman}.
Moreover,
	\begin{align}
		\lim_{N\to\infty}p_{N,\mathrm{u}}^{[\ell]} =\widehat p_\ell
			:=\lim_{z\to\infty}\widehat u_\ell(z).
			\label{random_uniform_probability_limit}
	\end{align}
\end{theorem}
%%%%%%%%%%%%%%%%%%%%%%%%%%%%%%%%%%%%%%%%%%%%%%%
\begin{proof}
Iterating \eqref{random_uniform_U_recursion} at a fixed state value $x$
	gives the exact identity
	\begin{align}
		\mathsf U_r^{[\ell]}(x)
			=\frac1{r+1}\sum_{k=0}^{r-1}(k+1)x^{r-k-1}
			\int_x^1\mathsf D_k^{[\ell]}(y)\,dy.
			\label{random_uniform_unrolled_U}
	\end{align}
Indeed, this follows immediately by induction on $r$ from the linear
	recursion in \eqref{random_uniform_U_recursion}.
With $x=e^{-z/r}$ and, for $k\ge1$, $y=e^{-w/k}$,
	\eqref{random_uniform_unrolled_U} becomes
	\begin{align}
		\widetilde u_r^{[\ell]}
			=\mathcal L_r^{\mathrm d}\widetilde{\mathbf d}^{[\ell]},
			\label{random_uniform_exact_scaled_recursion}
	\end{align}
	where
	$\widetilde{\mathbf d}^{[\ell]}
	=(\widetilde d_0^{[\ell]},\widetilde d_1^{[\ell]},\ldots)$ is defined in
	\eqref{random_uniform_scaled_values}.

We prove local uniform convergence by induction on $\ell$.
The assertion is trivial for $\ell=0$.
Suppose it holds at level $\ell-1$.
Then
	\begin{align*}
		g_r^{[\ell]}(z)
			:=\widetilde u_r^{[\ell-1]}(z)+q_r(z)
			\longrightarrow
			g^{[\ell]}(z):=\widehat u_{\ell-1}(z)+q(z)
	\end{align*}
	locally uniformly, and these functions take values in $[0,1]$ because
	they are precisely the scaled values of selecting the current record.
Lemma~\ref{lem:random-uniform-Bellman-stability}(iii), applied to
	\eqref{random_uniform_exact_scaled_recursion}, therefore yields
	\begin{align}
		\widetilde u_r^{[\ell]}\longrightarrow\widehat u_\ell
			\label{random_uniform_local_uniform_rigorous}
	\end{align}
	locally uniformly, where $\widehat u_\ell$ is the unique $[0,1]$-valued
	continuous solution of
	\begin{align}
		\widehat u_\ell
			=\mathcal L\max\{\widehat u_\ell,
			\widehat u_{\ell-1}+q\}.
			\label{random_uniform_limit_integral_fixedpoint}
	\end{align}
For a continuous function $f$, formula
	\eqref{random_uniform_limit_operator} gives, for $z>0$,
	\begin{align*}
		(\mathcal Lf)(z)
			=\frac{e^{-z}}{z}\int_0^ze^t\left(\int_0^tf(w)\,dw\right)dt.
	\end{align*}
Differentiating this identity shows that
	$u=\mathcal Lf$ is equivalent to
	\begin{align*}
		zu'(z)+(1+z)u(z)=\int_0^zf(w)\,dw,
			\qquad u(0)=0.
	\end{align*}
Taking $f=\max\{\widehat u_\ell,\widehat u_{\ell-1}+q\}$ proves that
	\eqref{random_uniform_limit_integral_fixedpoint} is exactly
	\eqref{random_uniform_limit_Bellman}.
This also proves uniqueness of
	the bounded solution claimed there.

It remains to prove the unconditional probability limit.
By Lemma~\ref{lem:random-uniform-forgetting}, each
	$\mathsf U_r^{[\ell]}$ is nonincreasing in $x$; hence each
	$\widetilde u_r^{[\ell]}$ is nondecreasing in $z$, and so is the locally
	uniform limit $\widehat u_\ell$.
Since $0\le\widehat u_\ell\le1$, the
	limit
	\begin{align*}
		\widehat p_\ell:=\lim_{z\to\infty}\widehat u_\ell(z)
	\end{align*}
	therefore exists.

Putting $x=0$ in \eqref{random_uniform_U_recursion} and using
	\eqref{random_uniform_finite_probability} gives the exact relation
	\begin{align}
		p_{N,\mathrm u}^{[\ell]}
			=\frac{N+1}{N}\,\mathsf U_N^{[\ell]}(0).
			\label{random_uniform_probability_U0}
	\end{align}
Fix $R>0$ and put $x=e^{-R/N}$ in
	Lemma~\ref{lem:random-uniform-forgetting}.
Then
	\begin{align*}
		0
			&\le \mathsf U_N^{[\ell]}(0)-\widetilde u_N^{[\ell]}(R)
			\le q_N(R).
	\end{align*}
Using \eqref{random_uniform_local_uniform_rigorous} and
	$q_N(R)\to q(R)$ gives
	\begin{align*}
		\widehat u_\ell(R)
			\le \liminf_{N\to\infty}\mathsf U_N^{[\ell]}(0)
		\le \limsup_{N\to\infty}\mathsf U_N^{[\ell]}(0)
			\le \widehat u_\ell(R)+q(R).
	\end{align*}
Finally let $R\to\infty$.
Since $\widehat u_\ell(R)\to\widehat p_\ell$ and $q(R)\to0$, we obtain
	$\mathsf U_N^{[\ell]}(0)\to\widehat p_\ell$.
Relation \eqref{random_uniform_probability_U0} now proves
	\eqref{random_uniform_probability_limit}.
\end{proof}

The convergence result itself does not require a single-crossing assumption.
For $\ell=1,2,3$, numerical solution of
	\eqref{random_uniform_limit_Bellman} gives exactly one crossing between
	the selection and continuation values.
The all-level uniqueness of the limiting crossing follows directly
	from the uniform-random-horizon Volterra equation, as proved below in
	Lemma~\ref{lem_uniform_crossing_strict_marginals} and
	Theorem~\ref{th_uniform_crossing_boundaries}.
Hence the scalar free-boundary representation is valid for every $\ell$.
For the free-boundary representation, set
	$\widehat s_\ell(z):=\widehat u_{\ell-1}(z)+q(z)$
	and define
	\begin{align*}
		\widehat a_\ell(z)
			:=\frac{e^{-z}}{z}\int_0^ze^t
			\left(\int_0^t\widehat s_\ell(w)\,dw\right)dt,
			\qquad \widehat a_\ell(0):=0.
	\end{align*}

\medskip\noindent\textit{Uniqueness of the limiting boundaries.}
We prove the single-crossing property directly from
	\eqref{random_uniform_limit_Bellman}.
Set
	\begin{align*}
		d_\ell&:=\widehat u_\ell-\widehat u_{\ell-1},
			&\widehat v_\ell&:=\max\{\widehat u_\ell,\widehat u_{\ell-1}+q\},\\
		e_\ell&:=\widehat v_\ell-\widehat v_{\ell-1},
			&\widehat v_0&:=0.
	\end{align*}
Then $\widehat u_\ell=\mathcal L\widehat v_\ell$, with
	$\mathcal L$ defined in \eqref{random_uniform_limit_operator}, and selecting
	at level $\ell$ is optimal exactly when $d_\ell\le q$.

First we establish diminishing marginal values without appealing to
	another selection model.
Fix $A<\infty$ and a finite number of levels $m$.
Starting from $u_\ell^{(0)}=0$ for $0\le\ell\le m$, iterate
	\begin{align*}
		u_0^{(n)}&:=0,\qquad v_0^{(n)}:=0,\\
		v_\ell^{(n)}&:=\max\{u_\ell^{(n)},u_{\ell-1}^{(n)}+q\},\qquad
		u_\ell^{(n+1)}:=\mathcal L v_\ell^{(n)},
			\quad 1\le\ell\le m.
	\end{align*}
For each fixed $z$, if a sequence $u_0=0,u_1,\ldots,u_m$ is nonnegative,
	nondecreasing, and concave in its level index, its increments satisfy
	$0\le d_{\ell+1}\le d_\ell$.
The increments of $v_\ell=\max\{u_\ell,u_{\ell-1}+q\}$ then satisfy, for $\ell\ge2$,
	\begin{align*}
		v_\ell-v_{\ell-1}=
			\begin{cases}
				d_\ell,&q\le d_\ell,\\
				q,&d_\ell\le q\le d_{\ell-1},\\
				d_{\ell-1},&d_{\ell-1}\le q.
			\end{cases}
	\end{align*}
The first increment is $v_1=\max\{d_1,q\}$.
Thus these increments are also nonnegative and nonincreasing.
Positivity and linearity of
	$\mathcal L$ show that the iteration preserves both monotonicity and
	concavity in the level index.
Moreover, since $\|\mathcal L\|_{C[0,A]}=1-q(A)<1$ and the maximum operation is
	nonexpansive, the simultaneous iteration on levels $1,\ldots,m$ is a
	contraction in the maximum of their uniform norms.
It converges to the unique solution $(\widehat u_1,\ldots,\widehat u_m)$.
Consequently,
	\begin{align*}
		0\le d_{\ell+1}\le d_\ell,\qquad
		d_\ell\le e_\ell\le d_{\ell-1}\quad(\ell\ge2),\qquad
		e_{\ell+1}\le e_\ell.
	\end{align*}
For $\ell=1$ we also have $e_1=\widehat v_1\ge d_1$.
The following lemma makes the inequalities needed for the boundary
	analysis strict.
\begin{lemma}%[Strict marginal monotonicity and the origin expansion]
\label{lem_uniform_crossing_strict_marginals}
For every $\ell\ge1$,
	\begin{align}\label{uniform_crossing_origin_expansion}
		d_\ell(z)=\frac{z^\ell}{\ell!(\ell+1)!}+O(z^{\ell+1})
			\qquad (z\downarrow0),
	\end{align}
	and, for every $z>0$,
	\begin{align*}
		d_\ell'(z)>0,\qquad d_{\ell+1}(z)<d_\ell(z).
	\end{align*}
\end{lemma}
\begin{proof}
Subtracting \eqref{random_uniform_limit_Bellman} at levels $\ell$ and
	$\ell-1$ gives
	\begin{align}\label{uniform_crossing_marginal_firstorder}
		z d_\ell'(z)+(1+z)d_\ell(z)=\int_0^z e_\ell(w)\,dw,
	\end{align}
	so in particular $d_\ell=\mathcal L e_\ell$.
Differentiating gives
	\begin{align}\label{uniform_crossing_marginal_ode}
		z d_\ell''+(z+2)d_\ell'+d_\ell=e_\ell,
	\end{align}
	and therefore
	\begin{align}\label{uniform_crossing_integrating_factor}
		\frac{d}{dz}\{e^zz^2d_\ell'(z)\}
			=e^zz\{e_\ell(z)-d_\ell(z)\}\ge0.
	\end{align}

For $\ell=1$, continuity at zero gives $\widehat v_1=q$ in a neighborhood of the
	origin, and \eqref{uniform_crossing_marginal_firstorder}, together with
	$q(z)=1-z/2+O(z^2)$, yields
	$d_1(z)=z/2+O(z^2)$.
Suppose \eqref{uniform_crossing_origin_expansion} holds at level $\ell-1$.
Since $d_{\ell-1}(0)=d_\ell(0)=0<q(0)$, the median formula gives
	$e_\ell=d_{\ell-1}$ near zero.
Substitution into \eqref{uniform_crossing_marginal_ode} then yields
	\begin{align*}
		d_\ell(z)=\frac{z^\ell}{\ell!(\ell+1)!}+O(z^{\ell+1}),
	\end{align*}
	which proves the expansion by induction.

The expansion shows that $e_\ell-d_\ell>0$ on a nonempty interval to the
	right of zero.
Hence the right-hand side of
	\eqref{uniform_crossing_integrating_factor} is nonnegative everywhere and
	strictly positive near zero; it follows that $d_\ell'(z)>0$ for all
	$z>0$.
Finally $e_{\ell+1}\le e_\ell$ everywhere and the origin
	expansions make the inequality strict on a set of positive measure in
	$(0,z)$ for every $z>0$.
Since $\mathcal L$ has a strictly positive
	kernel on $0<w<z$,
	\begin{align*}
		d_{\ell+1}(z)=\mathcal L e_{\ell+1}(z)
			<\mathcal L e_\ell(z)=d_\ell(z),
	\end{align*}
	for every $z>0$.
\end{proof}
%%%%%%%%%%%%%%%%%%%%%%%%%%%%%%%%%%%%%%%%%%%%%%%
\begin{theorem}%[Unique ordered boundaries for the uniform random horizon]
\label{th_uniform_crossing_boundaries}
For each $\ell\ge1$ there is a unique $\widehat c_\ell>0$ satisfying
	\begin{align*}
		d_\ell(\widehat c_\ell)=q(\widehat c_\ell).
	\end{align*}
Moreover,
	\begin{align*}
		0<\widehat c_1<\widehat c_2<\cdots,\qquad \widehat c_\ell\longrightarrow\infty.
	\end{align*}
\end{theorem}
%%%%%%%%%%%%%%%%%%%%%%%%%%%%%%%%%%%%%%%%%%%%%%%
\begin{proof}
By Lemma~\ref{lem_uniform_crossing_strict_marginals},
	$d_\ell(0)=0<q(0)=1$, while $d_\ell$ is strictly positive and increasing
	on $(0,\infty)$.
Fix $z_0>0$.
Since $q(z)\downarrow0$, there exists
	$Z>z_0$ such that $q(Z)<d_\ell(z_0)\le d_\ell(Z)$.
Thus a crossing exists; strict increase of $d_\ell$ and strict decrease of $q$ make it
	unique.
At $\widehat c_\ell$, $d_{\ell+1}(\widehat c_\ell)<d_\ell(\widehat c_\ell)=q(\widehat c_\ell)$, so
	$\widehat c_{\ell+1}>\widehat c_\ell$.

If the increasing sequence $(\widehat c_\ell)$ were bounded by $C$, then
	\begin{align*}
		q(C)\le q(\widehat c_\ell)=d_\ell(\widehat c_\ell)\le d_\ell(C).
	\end{align*}
But $\sum_{j=1}^m d_j(C)=\widehat u_m(C)\le1$ and $d_j(C)\ge0$, so
	$d_\ell(C)\to0$, contradicting $q(C)>0$.
Hence $\widehat c_\ell\to\infty$.

For completeness, the finite thresholds satisfy
	\begin{align*}
		-r\log \bar b_i^{[\ell]}\longrightarrow\widehat c_\ell,\qquad
		\bar b_i^{[\ell]}=1-\widehat c_\ell/r+o(r^{-1}),\qquad r=N-i\to\infty.
	\end{align*}
Indeed, the scaled advantage of selecting the record is
$q_r-(\widetilde u_r^{[\ell]}-\widetilde u_r^{[\ell-1]})$.
By \eqref{random_uniform_local_uniform_rigorous} it converges locally
uniformly to $q-d_\ell$. For $0<\varepsilon<\widehat c_\ell$, its signs
at $\widehat c_\ell-\varepsilon$ and $\widehat c_\ell+\varepsilon$ are
eventually positive and negative, respectively. The finite threshold
property in Theorem~\ref{th:uniform-horizon-all-level-Por} traps the
scaled threshold between these points. Exponentiation gives the expansion.

For $z\le\widehat c_\ell$, every state $w\in[0,z]$ in the
	Volterra integral also satisfies $d_\ell(w)\le q(w)$.
Thus $\widehat v_\ell(w)=\widehat u_{\ell-1}(w)+q(w)=\widehat s_\ell(w)$
	throughout that integral, and
	$\widehat u_\ell(z)=\mathcal L\widehat s_\ell(z)=\widehat a_\ell(z)$.
At $z=\widehat c_\ell$ this gives
	$\widehat a_\ell(\widehat c_\ell)=\widehat s_\ell(\widehat c_\ell)$,
	which justifies the boundary equation below.
\end{proof}

On the stopping interval, $\widehat u_\ell=\widehat a_\ell$.
For every $\ell$, let $\widehat c_\ell$ denote the unique positive crossing, determined by
	the scalar equation
	\begin{align}
		\widehat a_\ell(\widehat c_\ell)=\widehat s_\ell(\widehat c_\ell).
			\label{random_uniform_boundary_equation}
	\end{align}
On the continuation interval, differentiation of
	\eqref{random_uniform_limit_Bellman} gives
	\begin{align*}
		z\widehat u_\ell''(z)+(z+2)\widehat u_\ell'(z)=0.
	\end{align*}
Hence, with $\Psi(z):=\frac{e^{-z}}{z}-E_1(z)$ and
	$ E_1(z)=\int_z^\infty\frac{e^{-t}}{t}\,dt,$
	we have
	\begin{align*}
		\widehat u_\ell(z)=\widehat p_\ell-\widehat D_\ell\Psi(z),
			\qquad z\ge\widehat c_\ell,
	\end{align*}
	where
	\begin{align}
		\widehat D_\ell=\widehat c_\ell^2e^{\widehat c_\ell}\widehat a_\ell'(\widehat c_\ell)
			\quad\text{and}\quad \widehat p_\ell=\widehat a_\ell(\widehat c_\ell)
			+\widehat D_\ell\Psi(\widehat c_\ell).
			\label{random_uniform_p}
	\end{align}
The formula for $\widehat D_\ell$ uses no smooth-fit principle.
Indeed, $\widehat u_\ell$ solves the first-order equation
	\eqref{random_uniform_limit_Bellman}, whose right-hand side is
	continuously differentiable, so that
	$\widehat u_\ell\in C^1(0,\infty)$; and $\widehat a_\ell$ solves the same
	equation with $\widehat s_\ell$ in place of $\widehat v_\ell$.
Since $\widehat v_\ell=\widehat s_\ell$ on $[0,\widehat c_\ell]$ and
	$\widehat a_\ell(\widehat c_\ell)=\widehat u_\ell(\widehat c_\ell)$, the two
	equations give $\widehat u_\ell'(\widehat c_\ell)
	=\widehat a_\ell'(\widehat c_\ell)$.
Thus, at each level, the limiting boundary and
	winning probability are obtained recursively from
	$\widehat u_{\ell-1}$: first solve
	\eqref{random_uniform_boundary_equation}, and then apply
	\eqref{random_uniform_p}.

For $\ell=1$, the construction reproduces Porosi\'nski's limiting
	winning probability.
For $\ell=2$ and $\ell=3$, it gives the recursive
	multiple-selection extension shown in Table~\ref{tab:random_uniform_asymptotic_constants}.
\begin{table}[H]
\begin{center}
\begin{tabular}{|c|c|c|}
\hline
Number of selections $\ell$
& Boundary constant $\widehat c_\ell$
& Limiting winning probability $\widehat p_\ell$\\
\hline
$1$ & $2.119824409892$ & $0.435170805580$\\
\hline
$2$ & $4.277430722246$ & $0.674101834254$\\
\hline
$3$ & $7.750499639003$ & $0.805184217069$\\
\hline
\end{tabular}
\caption{Numerical approximations to the asymptotic boundary constants and optimal winning
	probabilities for a uniform random number of observations.}
	\label{tab:random_uniform_asymptotic_constants}
\end{center}
\end{table}
The one-choice value agrees with the known constant
	$0.435170805580\ldots$~\cite{porosinski2002,samuels2004}.
The values for two and three selections are determined by the same recursive
	Volterra/free-boundary construction rather than by extrapolation alone.
Section~\ref{sec:petruccelli_porosinski} shows that these limiting
	constants also arise in Petruccelli's fixed-width location model, for
	every fixed number of selections.

As an independent check, numerical backward induction in
	\eqref{random_uniform_U_recursion}--\eqref{random_uniform_finite_probability}
	gives the convergence displayed in
	Table~\ref{tab:random_uniform_probability_convergence}.
\begin{table}[H]
\begin{center}
\begin{tabular}{|c|c|c|c|}
\hline
$N$ & $p_{N,\mathrm{u}}^{[1]}$
    & $p_{N,\mathrm{u}}^{[2]}$
    & $p_{N,\mathrm{u}}^{[3]}$\\
\hline
$20$  & $0.464025$ & $0.715784$ & $0.851773$\\
\hline
$50$  & $0.446636$ & $0.690706$ & $0.823775$\\
\hline
$100$ & $0.440890$ & $0.682392$ & $0.814472$\\
\hline
$200$ & $0.438027$ & $0.678244$ & $0.809826$\\
\hline
$\infty$ & $0.435171$ & $0.674102$ & $0.805184$\\
\hline
\end{tabular}
\caption{Convergence of the optimal winning probabilities for a
uniform random horizon.}
\label{tab:random_uniform_probability_convergence}
\end{center}
\end{table}
%%%%%%%%%%%%%%%%%%%%%%%%%%%%%%%%%%%%%%%%%%%%%%%
\subsubsection{Geometric Random Horizon}
%%%%%%%%%%%%%%%%%%%%%%%%%%%%%%%%%%%%%%%%%%%%%%%
Let $\delta_j=pq^j$, $j=0,1,\ldots$, where $q=1-p$ and $0<p<1$.
Then
	\begin{align*}
		d_j^{[1]}(x)=pq^j\left\{1-\log\left(\frac{1-qx}{p}\right)\right\}.
	\end{align*}
Thus the single-stopping boundary is constant:
	$\bar b^{[1]}=\max\{0,(1-pe)/q\}.$
Porosi\'nski~\cite{porosinski} obtained
	\begin{align*}
		P(\mathrm{win})=
			\begin{cases}
				e^{-1},&p<e^{-1},\\
				-p\log p,&p\ge e^{-1}.
			\end{cases}
	\end{align*}
For multiple selections, whenever the lower levels of a finite truncation have the required monotone threshold structure, the next comparison is given by \eqref{random_full_H_recursion}; an infinite-support optimality
	statement requires additional attainment
	and limiting conditions beyond the finite-horizon theorem stated here.
Even when the boundaries coincide, all selections actually made occur at distinct, strictly ordered record times.
%%%%%%%%%%%%%%%%%%%%%%%%%%%%%%%%%%%%%%%%%%%%%%%
\subsubsection{Poisson and Negative-Binomial Horizons}
%%%%%%%%%%%%%%%%%%%%%%%%%%%%%%%%%%%%%%%%%%%%%%%
Porosi\'nski~\cite{porosinski} showed that Poisson and
	negative-binomial horizon distributions belong to his monotone class.
For these distributions the single-stopping boundary is obtained from
	\eqref{random_full_H1}.
The multiple-stopping recursion remains
	\eqref{random_full_H_recursion}, but the levelwise conditions
	$(\mathrm{Por}_\ell)$ must be checked; failure of a convenient sufficient
	condition does not itself prove nonmonotonicity.
%%%%%%%%%%%%%%%%%%%%%%%%%%%%%%%%%%%%%%%%%%%%%%%
\section{Bayesian Partial-Information Best-Choice Problems}
\label{sec:bayesian_partial_information}
%%%%%%%%%%%%%%%%%%%%%%%%%%%%%%%%%%%%%%%%%%%%%%%
\subsection{Tamaki's Bayesian record-state formulation}
%%%%%%%%%%%%%%%%%%%%%%%%%%%%%%%%%%%%%%%%%%%%%%%
Tamaki~\cite{tamaki1988} formulated a Bayesian best-choice problem in
	which, conditional on an unknown parameter $\Theta=\theta$,
	\begin{align*}
		X_1,\ldots,X_N\mid\Theta=\theta
			\quad\text{are i.i.d.\ with continuous distribution }F_\theta,
			\qquad \Theta\sim\Pi_0.
	\end{align*}
In the minimization convention, only lower records can be selected.
If $X_i=x=\min_{1\le h\le i}X_h$ and $\xi$ denotes the complete Bayesian
	record state (calendar time, record value, and posterior information), put
	\begin{align*}
		p(\xi):=E\!\left[\overline F_\Theta(x)^{N-i}\mid\xi\right],
			\qquad \overline F_\theta=1-F_\theta.
	\end{align*}
Thus $p(\xi)$ is the posterior probability that the current record remains
	the overall minimum.

Starting from the present record state $\xi$, let $(R_n)_{n\ge0}$ be
	the embedded chain of successive lower-record states, with $R_0=\xi$.
If no further lower record occurs by time $N$, the chain moves to $\partial$,
	where it remains.
Write $E_\xi[\cdot]:=E[\cdot\mid R_0=\xi]$
	and $P_\xi(\cdot):=P(\cdot\mid R_0=\xi)$.
In particular,
	\begin{align*}
		P_\xi(R_1\ne\partial)=1-p(\xi).
	\end{align*}
With $\ell$ selections remaining, let $V^{[\ell]}(\xi)$ be the optimal
	conditional probability of eventually selecting the overall minimum and
	set $V^{[0]}\equiv0$.
All value functions are zero at $\partial$.
Selecting and rejecting the current record have values
	\begin{align*}
		g^{[\ell]}(\xi)&:=p(\xi)
		+E_\xi\bigl[V^{[\ell-1]}(R_1)\bigr],\\
		c^{[\ell]}(\xi)&:=E_\xi\bigl[V^{[\ell]}(R_1)\bigr],
	\end{align*}
	so that
	\begin{align}\label{tamaki_multiple_bellman}
		V^{[\ell]}(\xi)
		=\max\Bigl\{g^{[\ell]}(\xi),
		E_\xi\bigl[V^{[\ell]}(R_1)\bigr]\Bigr\}.
	\end{align}
This is precisely the record-chain version of the recursively augmented
	reward construction in Section~\ref{sec:framework}.
In particular, once $V^{[\ell-1]}$ is known, the $\ell$-choice problem is an ordinary
	one-stopping problem with effective reward $g^{[\ell]}(\xi)$ as defined above.
Ano~\cite{ano1998} studied the corresponding partial-information problem
	with several selections; see also Ano~\cite{ano2001,anobook}.
Thus the multiple-selection formulation itself predates the present paper.
What is useful here is that \eqref{tamaki_multiple_bellman} embeds it directly in
	the monotone multiple-stopping framework of Section~\ref{sec:framework}.

Define the level-$\ell$ one-step look-ahead difference on the record chain by
	\begin{align*}
		G^{[\ell]}(\xi):=g^{[\ell]}(\xi)-E_\xi\bigl[g^{[\ell]}(R_1)\bigr].
	\end{align*}
If the sets
	\begin{align*}
		\mathcal G^{[\ell]}:=\{\xi:G^{[\ell]}(\xi)\ge0\}
	\end{align*}
	are preserved by all subsequent record transitions, then
	Theorem~\ref{th:framework-ola}, applied to the embedded record chain,
	gives the following explicit form of the multiple Tamaki rule.
%%%%%%%%%%%%%%%%%%%%%%%%%%%%%%%%%%%%%%%%%%%%%%%
\begin{theorem}%[Multiple Tamaki rule on the Bayesian record chain]
\label{th_multiple_tamaki_record}
Assume that $\mathcal G^{[\ell]}$ is forward invariant under the
	embedded lower-record chain for every
	$\ell=1,\ldots,m$.
Let $\sigma_*^{[m+1]}:=0$ and define recursively
	\begin{align}\label{tamaki_explicit_stopping_times}
		\sigma_*^{[m]}&:=\inf\{i\ge1:X_i\text{ is a lower record},\
			\Xi_i\in\mathcal G^{[m]}\},\\
		\sigma_*^{[\ell]}&:=\inf\{i>\sigma_*^{[\ell+1]}:
			X_i\text{ is a lower record},\ \Xi_i\in\mathcal G^{[\ell]}\},
			\qquad \ell=m-1,\ldots,1, \notag
	\end{align}
	with the usual cemetery convention when a set is empty.
Then $(\sigma_*^{[m]},\ldots,\sigma_*^{[1]})$ is optimal.
\end{theorem}
%%%%%%%%%%%%%%%%%%%%%%%%%%%%%%%%%%%%%%%%%%%%%%%
\begin{proof}
On the embedded lower-record chain, exercising with $\ell$ rights remaining
	has reward $g^{[\ell]}(\xi)=p(\xi)
	+E_\xi[V^{[\ell-1]}(R_1)]$, while continuation has value
	$E_\xi[V^{[\ell]}(R_1)]$.
Thus \eqref{tamaki_multiple_bellman} is exactly the
	level-$\ell$ augmented-reward problem of Section~\ref{sec:framework},
	with conditional expectations over the next lower-record state.
Forward invariance means that
	\begin{align*}
		P_\xi\bigl(R_1\in\mathcal G^{[\ell]}
		\cup\{\partial\}\bigr)=1,
			\qquad \xi\in\mathcal G^{[\ell]},
	\end{align*}
	so, once the record chain enters $\mathcal G^{[\ell]}$, every subsequent
	admissible record state remains in that set.
Hence the level-$\ell$ one-step look-ahead events are
	monotone along the embedded chain.
Theorem~\ref{th:framework-ola} therefore
	applies at every level.
Its recursive construction is precisely
	\eqref{tamaki_explicit_stopping_times}, proving optimality.
\end{proof}

The Bayesian one-step look-ahead comparison also admits a direct extension of Tamaki's
	posterior-survival index.
Suppose that $r=N-i$ observations remain and set
	\begin{align*}
		\mu_s(\xi):=E[\overline F_\Theta(x)^s\mid\xi],\qquad
		\phi_h(\xi):=\frac{\mu_{r-h}(\xi)}{\mu_r(\xi)},\quad h=1,\ldots,r.
	\end{align*}
The next-record decomposition gives
	\begin{align}\label{tamaki_expected_p_identity}
		E_\xi\bigl[p(R_1)\bigr]=p(\xi)T(\xi),\qquad
		T(\xi):=\sum_{h=1}^{r}\frac{\phi_h(\xi)-1}{h}.
	\end{align}
Indeed, conditional on $\Theta$ and writing
	$s=\overline F_\Theta(x)$, the contribution from a next lower record
	occurring $j$ observations later is
	\begin{align*}
		s^{j-1}\int_{(-\infty,x)}
			\overline F_\Theta(y)^{r-j}\,dF_\Theta(y)
			=\frac{s^{j-1}-s^r}{r-j+1}.
	\end{align*}
Summing over $j=1,\ldots,r$ and then taking the posterior expectation
	gives
	\begin{align*}
		E_\xi\bigl[p(R_1)\bigr]
		=\sum_{h=1}^r\frac{\mu_{r-h}(\xi)-\mu_r(\xi)}{h}
		=p(\xi)\sum_{h=1}^r\frac{\phi_h(\xi)-1}{h},
	\end{align*}
	which proves \eqref{tamaki_expected_p_identity}.
Thus $T\le1$ is Tamaki's one-choice one-step look-ahead criterion.
By the Markov property, for $\ell\ge1$,
	\begin{align*}
		G^{[\ell]}(\xi)
		&=p(\xi)-E_\xi\bigl[p(R_1)\bigr]
		+E_\xi\bigl[V^{[\ell-1]}(R_1)-V^{[\ell-1]}(R_2)\bigr]\\
		&=p(\xi)\{1-T(\xi)\}
		+E_\xi\bigl[V^{[\ell-1]}(R_1)-V^{[\ell-1]}(R_2)\bigr].
	\end{align*}
The dynamic programming equation gives
	$V^{[\ell-1]}(\eta)\ge E_\eta[V^{[\ell-1]}(R_1)]$
	at every record state $\eta$.
Therefore the last expectation is nonnegative by the tower property.
On states with $p(\xi)>0$, define
	\begin{align*}
		\kappa_\ell(\xi):=
			\frac{E_\xi\bigl[V^{[\ell-1]}(R_1)
			-V^{[\ell-1]}(R_2)\bigr]}{p(\xi)}\ge0.
	\end{align*}
(When $p(\xi)=0$, one uses the unnormalized inequality
	$G^{[\ell]}(\xi)\ge0$.)
Then the level-$\ell$ one-step look-ahead condition becomes
	\begin{align}\label{tamaki_generalized_index}
		T(\xi)\le1+\kappa_\ell(\xi).
	\end{align}
The correction $\kappa_\ell$ is the insurance value supplied by the
	remaining selection opportunities; for $\ell=1$ it vanishes and
	\eqref{tamaki_generalized_index} reduces to Tamaki's rule.
%%%%%%%%%%%%%%%%%%%%%%%%%%%%%%%%%%%%%%%%%%%%%%%
\subsection{Stewart's unknown-endpoint model}\label{sec:stewart}
%%%%%%%%%%%%%%%%%%%%%%%%%%%%%%%%%%%%%%%%%%%%%%%
Stewart~\cite{stewart} considered uniform observations with two unknown endpoints. 
We show how his modified best-choice criterion leads to
	the last-success problem of Section~\ref{sec:framework-odds} for any
	number of selections.
Ferguson~\cite{ferguson1989} later emphasized the connection between Stewart's construction 
	and the classical secretary problem.
Samuels~\cite{samuels} obtained a related minimax result for stopping
	under an unknown uniform distribution.

Let $k>0$ and $l_0<u_0$.
Conditional on unknown endpoints $(A,B)$, assume that
	\begin{align}\label{stewart_conditional_uniform}
		X_1,\ldots,X_N\mid(A,B)
			\quad\text{are independent and identically distributed as }U(A,B).
	\end{align}
The endpoints have the three-parameter Pareto prior
	\begin{align}\label{stewart_prior}
		\pi_k(a,b;l_0,u_0):=\frac{k(k+1)(u_0-l_0)^k}{(b-a)^{k+2}}
			\mathbf1_{\{a<l_0<u_0<b\}}.
	\end{align}
For $i\ge1$, put
	\begin{align*}
		L_i:=\min\{l_0,X_1,\ldots,X_i\},
			\qquad
		U_i:=\max\{u_0,X_1,\ldots,X_i\},
	\end{align*}
	and set $L_0=l_0$ and $U_0=u_0$.
Multiplying the likelihood in
	\eqref{stewart_conditional_uniform} by \eqref{stewart_prior} shows that
	this family is conjugate:
	\begin{align*}
		(A,B)\mid\F_i\sim \operatorname{Pa}(k+i,L_i,U_i),
	\end{align*}
	that is, the posterior density is
	\begin{align*}
		\pi_{k+i}(a,b;L_i,U_i)=\frac{(k+i)(k+i+1)(U_i-L_i)^{k+i}}{(b-a)^{k+i+2}}
			\mathbf1_{\{a<L_i<U_i<b\}}.
	\end{align*}
Thus the observations genuinely update both unknown endpoints through
	the running minimum and running maximum.

Stewart's tractable best-choice criterion is the following modified
	payoff: one wins only when a selected observation is the largest of
	$X_1,\ldots,X_N$ and is larger than the prior upper reference value $u_0$.
Define the eligible upper-record indicator by
	\begin{align*}
		R_i:=\mathbf1_{\{X_i>U_{i-1}\}},\qquad i=1,\ldots,N.
	\end{align*}
Since $U_{i-1}\ge u_0$, the event $\{R_i=1\}$ means that $X_i$ is a
	new record and exceeds $u_0$.

A key consequence of the conjugate prior is that the predictive
	probability of an eligible record does not depend on the observed values.
Indeed, with $K=k+i-1$, $L=L_{i-1}$ and $U=U_{i-1}$,
	\begin{align}\label{stewart_predictive_record}
		P(R_i=1\mid\F_{i-1})&=\int_{a<L}\int_{b>U}
			\frac{b-U}{b-a}\,\pi_K(a,b;L,U)\,db\,da=\frac1{k+i+1}.
	\end{align}
The last identity follows by the change of variables $x=L-a$, $y=b-U$.
Since the conditional probability in \eqref{stewart_predictive_record}
	is deterministic, successive conditioning shows that
	$(R_{i+1},\ldots,R_N)$ is independent of $\F_i$ for every $i<N$.
In particular, the $R_i$ are independent Bernoulli variables with
	\begin{align}\label{stewart_odds}
		p_i:=P(R_i=1)=\frac1{k+i+1},\qquad q_i:=1-p_i=\frac{k+i}{k+i+1},
			\qquad r_i:=\frac{p_i}{q_i}=\frac1{k+i}.
	\end{align}
A strategy wins precisely when it selects the last eligible record.
Since the full observation history provides no additional information
	about future indicators, the optimal value is the same under either
	filtration. 
Thus the posterior endpoints determine eligibility, but the
	decision at an eligible record depends only on the time and the number
	of remaining selections.
%%%%%%%%%%%%%%%%%%%%%%%%%%%%%%%%%%%%%%%%%%%%%%%
\subsubsection{Single stopping}
%%%%%%%%%%%%%%%%%%%%%%%%%%%%%%%%%%%%%%%%%%%%%%%
For a stopping time $\tau$, the win indicator is
	\begin{align}\label{stewart_single_win_indicator}
		Y_\tau:=\mathbf1_{\{\tau\le N\}}R_\tau\prod_{j=\tau+1}^N(1-R_j)
			=\mathbf1_{\{\tau\le N,\,X_\tau=M_N>u_0\}},
			\qquad M_N:=\max_{1\le j\le N}X_j.
	\end{align}
We set $Y_\partial=0$.
At an eligible record state $i$, the conditional probability
	that the current record is the last eligible record is
	\begin{align*}
		x_i^{[1]}:=\prod_{j=i+1}^Nq_j=\frac{k+i+1}{k+N+1}.
	\end{align*}
This is Stewart's fundamental identity: the immediate stopping reward
	is independent of $L_i$ and $U_i$ and depends only on the calendar time.
The probability that the next eligible record after time $i$ occurs at
	$j>i$ is
	\begin{align*}
		P_{ij}&=\prod_{h=i+1}^{j-1}q_h\,p_j=\frac{k+i+1}{(k+j)(k+j+1)}.
	\end{align*}
The one-step look-ahead difference therefore has the form
	\begin{align*}
		G_i^{[1]}=x_i^{[1]}-\sum_{j=i+1}^NP_{ij}x_j^{[1]}
			=\frac{k+i+1}{k+N+1}\left(1-H_i^{[1]}\right),
	\end{align*}
	where
	\begin{align}\label{stewart_H1}
		H_i^{[1]}:=\sum_{j=i+1}^N\frac1{k+j},\qquad
		i_*^{[1]}:=\min\{1\le i\le N:H_i^{[1]}\le1\}.
	\end{align}
Since $H_i^{[1]}$ is nonnegative and nonincreasing in $i$, the problem is monotone.
%%%%%%%%%%%%%%%%%%%%%%%%%%%%%%%%%%%%%%%%%%%%%%%
\begin{theorem}[Stewart~\cite{stewart}]
\label{th_stewart_single}
For the modified best-choice problem
	\eqref{stewart_single_win_indicator}, an optimal stopping time is
	\begin{align}\label{stewart_tau1}
		\tau_*^{[1]}:=\inf\{i_*^{[1]}\le i\le N:X_i>U_{i-1}\},
	\end{align}
	with $\inf\varnothing=\partial$.
The corresponding winning probability is
	\begin{align}\label{stewart_single_probability}
		P_N^{[1]}(\mathrm{win})=\frac{k+i_*^{[1]}}{k+N+1}\sum_{j=i_*^{[1]}}^N\frac1{k+j}.
	\end{align}
\end{theorem}
%%%%%%%%%%%%%%%%%%%%%%%%%%%%%%%%%%%%%%%%%%%%%%%
\begin{proof}
The stopping rule \eqref{stewart_tau1} follows from the one-right case of
	Theorem~\ref{th:framework-odds}.
Formula \eqref{stewart_single_probability} is the usual
	odds-theorem value
	\begin{align*}
		\left(\prod_{j=i_*^{[1]}}^Nq_j\right)
			\left(\sum_{j=i_*^{[1]}}^Nr_j\right)=\frac{k+i_*^{[1]}}{k+N+1}
			\sum_{j=i_*^{[1]}}^N\frac1{k+j}.
	\end{align*}
\end{proof}

When $k$ is an integer, this recursion has the literal interpretation
	of a classical secretary problem with $N+k+1$ candidates in total and
	$k+1$ virtual candidates already rejected, the best virtual value being
	$u_0$~\cite{stewart,ferguson1989}.
For arbitrary real $k>0$, the same statement
	holds analytically through the shifted odds in \eqref{stewart_odds}.
\subsubsection{Multiple stopping}
Suppose that at most $m$ distinct observations may be selected, and one
	wins if one of them is the overall maximum and exceeds $u_0$.
Since at most one eligible record can be the last eligible record, the win events
	associated with distinct selections are mutually exclusive.
Hence, for an admissible vector $\vec\tau^{[m]}=(\tau^{[m]},\ldots,\tau^{[1]})$,
	\begin{align}\label{stewart_multiple_win_indicator}
		\sum_{\ell=1}^m\mathbf1_{\{\tau^{[\ell]}\le N\}}
			R_{\tau^{[\ell]}}\prod_{j=\tau^{[\ell]}+1}^N(1-R_j)
			=\mathbf1_{\{M_N>u_0,\,\exists\ell:\tau^{[\ell]}\le N,\,
			X_{\tau^{[\ell]}}=M_N\}}.
	\end{align}
Starting from \eqref{stewart_H1}, compute $H_i^{[\ell]}$ and
	$i_*^{[\ell]}$ for $\ell=2,\ldots,m$ by substituting
	$r_j=1/(k+j)$ into \eqref{framework_odds_Hrecursion}.
%%%%%%%%%%%%%%%%%%%%%%%%%%%%%%%%%%%%%%%%%%%%%%%
\begin{theorem}
\label{th_stewart_multiple}
For every $m\le N$, the recursively defined vector
	$\vec\tau_*^{[m]}=(\tau_*^{[m]},\ldots,\tau_*^{[1]})$ given by
	\begin{align}
		\tau_*^{[m]}&:=\inf\{i_*^{[m]}\le i\le N:R_i=1\},\notag\\
        	\tau_*^{[\ell]}&:=\inf\{i_*^{[\ell]}\le i\le N:
           		i>\tau_*^{[\ell+1]},\ R_i=1\},\quad \ell=m-1,\ldots,1,
			\label{stewart_multiple_stopping_times}
	\end{align}
	is optimal for the payoff \eqref{stewart_multiple_win_indicator}.
Here $\inf\varnothing=\partial$, with $\partial$ ordered after $N$.
Moreover,
	\begin{align}\label{stewart_threshold_order}
		1\le i_*^{[m]}\le i_*^{[m-1]}\le\cdots\le i_*^{[1]}\le N.
	\end{align}
\end{theorem}
%%%%%%%%%%%%%%%%%%%%%%%%%%%%%%%%%%%%%%%%%%%%%%%
\begin{proof}
For the payoff \eqref{stewart_multiple_win_indicator}, 
	applying Theorem~\ref{th:framework-odds}
	to the indicators with odds \eqref{stewart_odds} gives both
	\eqref{stewart_multiple_stopping_times} and \eqref{stewart_threshold_order}.
\end{proof}

Let $(\lambda_j)_{j\ge1}$ be the unique positive sequence characterized by
	Matsui and Ano~\cite{matsuiano}, and put $C_\ell=\sum_{j=1}^\ell\lambda_j$.
In particular, $C_1=1$, $C_2=3/2$, and $C_3=47/24$.
For fixed $k>0$ and $m$, the independent-odds asymptotics of
	Ano~\cite{ano2026last} applied to \eqref{stewart_odds} give
	\begin{align}\label{framework_odds_asymptotic}
 		\frac{k+i_*^{[\ell]}+1}{k+N+1}&\longrightarrow e^{-C_\ell}
 			\quad(1\le\ell\le m),\qquad
		 P_N^{[m]}(\mathrm{win})\longrightarrow\sum_{\ell=1}^m e^{-C_\ell}.
	\end{align}
For $m=1$, both limits are $e^{-1}$. For two and three selections,
	\begin{align*}
		\lim_{N\to\infty}P_N^{[2]}(\mathrm{win})&=e^{-1}+e^{-3/2},\\
		\lim_{N\to\infty}P_N^{[3]}(\mathrm{win})
			&=e^{-1}+e^{-3/2}+e^{-47/24}.
	\end{align*}

We now remove the requirement that the selected maximum exceed $u_0$.
%%%%%%%%%%%%%%%%%%%%%%%%%%%%%%%%%%%%%%%%%%%%%%%
\begin{theorem}%[Ordinary Stewart payoff]
\label{prop_stewart_ordinary}
Let $V_{N,k}^{[m]}$ denote the optimal winning probability for the
	ordinary payoff, under which the selected observation need only be the
	overall maximum, and let $\widetilde V_{N,k}^{[m]}$ denote the value for
	Stewart's modified payoff \eqref{stewart_multiple_win_indicator}.
Then
	\begin{align}\label{stewart_cutoff_bound}
		0\le V_{N,k}^{[m]}-\widetilde V_{N,k}^{[m]}
			\le P(M_N\le u_0)=\prod_{i=1}^Nq_i=\frac{k+1}{k+N+1}.
	\end{align}
Consequently, for every fixed $k>0$ and $m$,
	\begin{align*}
		\lim_{N\to\infty}V_{N,k}^{[m]}=\sum_{\ell=1}^m e^{-C_\ell},
	\end{align*}
	the classical $m$-choice secretary limit.
\end{theorem}
%%%%%%%%%%%%%%%%%%%%%%%%%%%%%%%%%%%%%%%%%%%%%%%
\begin{proof}
The two payoffs can differ only on $\{M_N\le u_0\}$.
	On that event no eligible upper record ever occurs.
By \eqref{stewart_odds},
	\begin{align*}
		P(M_N\le u_0)=P(R_1=\cdots=R_N=0)
			=\prod_{i=1}^N\frac{k+i}{k+i+1}=\frac{k+1}{k+N+1}.
	\end{align*}
This proves \eqref{stewart_cutoff_bound}; the limit follows from the
	modified-payoff limit in \eqref{framework_odds_asymptotic}.
\end{proof}
%%%%%%%%%%%%%%%%%%%%%%%%%%%%%%%%%%%%%%%%%%%%%%%
\subsection{Petruccelli's fixed-width location model}
\label{sec:petruccelli_fixed_width}
%%%%%%%%%%%%%%%%%%%%%%%%%%%%%%%%%%%%%%%%%%%%%%%
Petruccelli~\cite{petruccelli} considered the invariant best-choice
	problem
	\begin{align*}
		X_i\mid\theta\sim U\!\left(\theta-\frac12,\theta+\frac12\right),
			\qquad \theta\in\mathbb R,
	\end{align*}
	with the unknown location treated by the translation-invariant generalized
	Bayes prior $\pi(d\theta)\propto d\theta$.
Conditional on $\theta$, the observations are independent.
Throughout this model optimality refers to translation-invariant
	strategies, or equivalently to the generalized Bayes recursion based on
	the stated prior. 
We use the maximization convention.
Put
	\begin{align*}
		M_i&:=\max_{1\le h\le i}X_h,
			&m_i&:=\min_{1\le h\le i}X_h,
			&\mathcal R_i&:=M_i-m_i\in[0,1).
	\end{align*}
The posterior distribution of $\theta$ is uniform on
	\begin{align*}
		\left(M_i-\frac12,\ m_i+\frac12\right),
	\end{align*}
	whose length is $1-\mathcal R_i$.
Hence the observed range is an exact one-dimensional invariant state.

Translate the current minimum to zero and write the current range as
	$x\in[0,1)$.
The posterior predictive density of the next observation is
	\begin{align*}
		g_x(y)=
			\begin{cases}
				(1+y-x)/(1-x),&x-1\le y<0,\\
				1,&0\le y\le x,\\
				(1-y)/(1-x),&x<y\le1,\\
				0,&\text{otherwise}.
			\end{cases}
	\end{align*}
The next observation remains inside the current range with probability
	$x$; a new minimum and a new maximum each occur with probability $(1-x)/2$.
Each tail contributes the following subdensity for the new range $u\in(x,1)$:
	$(1-u)/(1-x)$.

If $r$ future observations remain and the current observation is an upper
	record, the probability that it remains the overall maximum is
	\begin{align*}
		p_r(x)=\frac{1-x^{r+1}}{(r+1)(1-x)}
			=\frac{1+x+\cdots+x^r}{r+1}.
	\end{align*}
%%%%%%%%%%%%%%%%%%%%%%%%%%%%%%%%%%%%%%%%%%%%%%%
\subsubsection{Single stopping}
%%%%%%%%%%%%%%%%%%%%%%%%%%%%%%%%%%%%%%%%%%%%%%%
For a single selection, let $C_r^{[1]}(x)$ denote the continuation value
	when the current upper record is rejected, and let $V_r^{[1]}(x)$ be the
	decision value at that record. 
The Bellman equations are
	\begin{align*}
 		V_r^{[1]}(x)&=\max\{p_r(x),C_r^{[1]}(x)\},\\
 		C_r^{[1]}(x)&=xC_{r-1}^{[1]}(x)+\frac1{1-x}\int_x^1(1-u)
     			 \{C_{r-1}^{[1]}(u)+V_{r-1}^{[1]}(u)\}\,du,
	\end{align*}
	with $C_0^{[1]}=0$ and $V_0^{[1]}=1$.
Consequently, the optimal single stopping time is
	\begin{align*}
 		\tau_*^{[1]}:=\inf\bigl\{1\le i\le N:X_i=M_i,\quad
   			p_{N-i}(\mathcal R_i)\ge C_{N-i}^{[1]}(\mathcal R_i)\bigr\},
	\end{align*}
	with the usual cemetery convention if the set is empty.
%%%%%%%%%%%%%%%%%%%%%%%%%%%%%%%%%%%%%%%%%%%%%%%
\subsubsection{Multiple stopping}
%%%%%%%%%%%%%%%%%%%%%%%%%%%%%%%%%%%%%%%%%%%%%%%
The preceding one-selection recursion extends to any fixed number
	$\ell\ge1$ of remaining selections as follows.
Let $C_r^{[\ell]}(x)$ be the continuation value after the current maximum
	has been rejected, and let $V_r^{[\ell]}(x)$ be the decision value at a
	current upper record, with $C_r^{[0]}\equiv0$.
Then
	\begin{align}\label{petruccelli_V_recursion}
		V_r^{[\ell]}(x)
			&=\max\{C_r^{[\ell]}(x),\ p_r(x)+C_r^{[\ell-1]}(x)\},\\
		C_r^{[\ell]}(x)
			&=xC_{r-1}^{[\ell]}(x)
			+\frac1{1-x}\int_x^1(1-u)
			\{C_{r-1}^{[\ell]}(u)+V_{r-1}^{[\ell]}(u)\}\,du,
			\label{petruccelli_C_recursion}
	\end{align}
	where $C_0^{[\ell]}=0$ and $V_0^{[\ell]}=1$ for $\ell\ge1$.

Define the marginal continuation value
	\begin{align*}
		\Delta_r^{[\ell]}(x):=C_r^{[\ell]}(x)-C_r^{[\ell-1]}(x).
	\end{align*}
The exact selection condition is
	\begin{align*}
		p_r(x)\ge\Delta_r^{[\ell]}(x).
	\end{align*}
Thus, with
	\begin{align*}
		\mathcal S_r^{[\ell]}:=
			\{x\in[0,1):p_r(x)\ge\Delta_r^{[\ell]}(x)\},
	\end{align*}
	the finite-horizon optimal stopping vector is explicit once the scalar
	recursion \eqref{petruccelli_V_recursion}--\eqref{petruccelli_C_recursion}
	has been evaluated.
%%%%%%%%%%%%%%%%%%%%%%%%%%%%%%%%%%%%%%%%%%%%%%%
\begin{theorem}%[Diminishing marginal continuation values]
\label{prop_petruccelli_diminishing}
For every $r\ge0$ and $\ell\ge1$,
	\begin{align*}
		0\le\Delta_r^{[\ell+1]}(x)\le\Delta_r^{[\ell]}(x),
			\qquad 0\le x<1.
	\end{align*}
Consequently,
	\begin{align}\label{petruccelli_nested_sets}
		\mathcal S_r^{[1]}\subseteq\mathcal S_r^{[2]}
			\subseteq\cdots.
	\end{align}
\end{theorem}
%%%%%%%%%%%%%%%%%%%%%%%%%%%%%%%%%%%%%%%%%%%%%%%
\begin{proof}
Set, in addition,
	\begin{align*}
		E_r^{[\ell]}(x):=V_r^{[\ell]}(x)-V_r^{[\ell-1]}(x),
			\qquad V_r^{[0]}\equiv0.
	\end{align*}
We prove simultaneously by induction on $r$ that both
	$(\Delta_r^{[\ell]})_{\ell\ge1}$ and $(E_r^{[\ell]})_{\ell\ge1}$ are
	nonnegative and nonincreasing in $\ell$.
At $r=0$, $\Delta_0^{[\ell]}=0$, while $E_0^{[1]}=1$ and
	$E_0^{[\ell]}=0$ for $\ell\ge2$.

Assume the assertion at residual horizon $r-1$.
Subtracting \eqref{petruccelli_C_recursion} at levels $\ell$ and $\ell-1$ gives
	\begin{align*}
		\Delta_r^{[\ell]}(x)
			&=x\Delta_{r-1}^{[\ell]}(x)
			+\frac1{1-x}\int_x^1(1-u)
			\{\Delta_{r-1}^{[\ell]}(u)+E_{r-1}^{[\ell]}(u)\}\,du.
	\end{align*}
The kernel is positive, so the induction hypothesis implies at once that
	$\Delta_r^{[\ell]}\ge0$ and that it is nonincreasing in $\ell$.
Write $a_\ell=\Delta_r^{[\ell]}(x)$.
From \eqref{petruccelli_V_recursion}, for $\ell\ge2$,
	\begin{align*}
		E_r^{[\ell]}(x)
			&=a_\ell+(p_r-a_\ell)^+-(p_r-a_{\ell-1})^+ \\
		&=\operatorname{med}\{a_\ell,p_r,a_{\ell-1}\}.
	\end{align*}
Because $0\le a_\ell\le a_{\ell-1}$, these medians are nonnegative and
	nonincreasing in $\ell$.
For the first marginal, $E_r^{[1]}=V_r^{[1]}\ge C_r^{[1]}=a_1$, while
	$E_r^{[2]}\le a_1$, so the ordering also holds between levels one and two.
This closes the joint induction.
Finally, $p_r\ge\Delta_r^{[\ell]}$ and
	$\Delta_r^{[\ell+1]}\le\Delta_r^{[\ell]}$ imply
	\eqref{petruccelli_nested_sets}.
\end{proof}
%%%%%%%%%%%%%%%%%%%%%%%%%%%%%%%%%%%%%%%%%%%%%%%
\begin{theorem}%[Exact Petruccelli multiple-stopping rule]
\label{th_petruccelli_exact_times}
Put $\tau_*^{[m+1]}:=0$.
Define
	\begin{align}\label{petruccelli_exact_times}
		\tau_*^{[m]}&:=\inf\{i\ge1:X_i=M_i,\
			\mathcal R_i\in\mathcal S_{N-i}^{[m]}\},\\
		\tau_*^{[\ell]}&:=\inf\{i>\tau_*^{[\ell+1]}:X_i=M_i,\
			\mathcal R_i\in\mathcal S_{N-i}^{[\ell]}\},
			\qquad \ell=m-1,\ldots,1. \notag
	\end{align}
Then $(\tau_*^{[m]},\ldots,\tau_*^{[1]})$ is optimal, with the usual
	cemetery convention.
Moreover, the exact exercise sets are nested in the
	number of remaining selections as in \eqref{petruccelli_nested_sets}.
\end{theorem}
%%%%%%%%%%%%%%%%%%%%%%%%%%%%%%%%%%%%%%%%%%%%%%%
\begin{proof}
At every upper-record state the two actions are exactly those in
	\eqref{petruccelli_V_recursion}; nonrecords cannot be the overall maximum.
Backward induction therefore gives \eqref{petruccelli_exact_times}.
\end{proof}
Put
	\begin{align*}
		x=e^{-z/r},\qquad
		\widetilde u_r^{[\ell]}(z):=C_r^{[\ell]}(e^{-z/r}),
			\qquad
		q_r(z):=p_r(e^{-z/r}).
	\end{align*}
Then $q_r\to q$ locally uniformly, where
	\begin{align*}
		q(z)=\frac{1-e^{-z}}{z},\qquad q(0)=1.
	\end{align*}
%%%%%%%%%%%%%%%%%%%%%%%%%%%%%%%%%%%%%%%%%%%%%%%
\begin{lemma}%[Local compactness of the scaled Petruccelli values]
\label{lem_petruccelli_compactness}
For every $r\ge0$, $\ell\ge0$, and $0\le x,y<1$,
	\begin{align}\label{petruccelli_lipschitz_C}
		|C_r^{[\ell]}(x)-C_r^{[\ell]}(y)|&\le4r|x-y|,
	\end{align}
	and, for $\ell\ge1$,
	\begin{align}\label{petruccelli_lipschitz_V}
		|V_r^{[\ell]}(x)-V_r^{[\ell]}(y)|&\le\frac92r|x-y|.
	\end{align}
Consequently the scaled families $\widetilde u_r^{[\ell]}$ and
	$\widetilde v_r^{[\ell]}$ are uniformly Lipschitz on every compact
	$z$-interval, with constants independent of $r$, and are relatively
	compact for local-uniform convergence.
\end{lemma}
%%%%%%%%%%%%%%%%%%%%%%%%%%%%%%%%%%%%%%%%%%%%%%%
\begin{proof}
The assertion for $C_r^{[\ell]}$ is by induction on $r$.
Put $H=C_{r-1}^{[\ell]}+V_{r-1}^{[\ell]}$, so $0\le H\le2$, and
	\begin{align*}
		J(x):=\frac1{1-x}\int_x^1(1-u)H(u)\,du.
	\end{align*}
Since $0\le\int_x^1(1-u)H(u)\,du\le(1-x)^2$, differentiation gives
	$|J'(x)|\le3$ a.e.
From $C_r^{[\ell]}(x)=xC_{r-1}^{[\ell]}(x)+J(x)$ and the induction hypothesis,
	\begin{align*}
		|(C_r^{[\ell]})'(x)|\le1+4(r-1)+3=4r
	\end{align*}
	a.e., proving \eqref{petruccelli_lipschitz_C}.
Moreover
	\begin{align*}
		0\le p_r'(x)=\frac1{r+1}\sum_{j=1}^r jx^{j-1}\le\frac r2.
	\end{align*}
The maximum in \eqref{petruccelli_V_recursion} is therefore the maximum
	of a $4r$-Lipschitz function and a $(4r+r/2)$-Lipschitz function, which
	proves \eqref{petruccelli_lipschitz_V}.
Finally $|d(e^{-z/r})/dz|\le1/r$, so composition with $x=e^{-z/r}$ removes the
	factor $r$.
Arzel\`a--Ascoli gives relative compactness.
\end{proof}

For the convergence proof it is useful to keep one intermediate operator.
Put
	\begin{align*}
		H_h^{[\ell]}(x):=C_h^{[\ell]}(x)+V_h^{[\ell]}(x),\qquad
		B_h^{[\ell]}(x):=\frac1{1-x}\int_x^1(1-u)H_h^{[\ell]}(u)\,du.
	\end{align*}
Then \eqref{petruccelli_C_recursion} reads
	$C_r^{[\ell]}(x)=xC_{r-1}^{[\ell]}(x)+B_{r-1}^{[\ell]}(x)$ and hence,
	exactly,
	\begin{align}\label{petruccelli_unrolled}
		C_r^{[\ell]}(x)=\sum_{h=0}^{r-1}x^{r-1-h}B_h^{[\ell]}(x).
	\end{align}
For $x=e^{-z/r}$ and $h\ge1$, the substitution $u=e^{-w/h}$ gives
	\begin{align}\label{petruccelli_scaled_Bh}
		B_h^{[\ell]}(e^{-z/r})
			=\frac1{h(1-e^{-z/r})}
			\int_0^{hz/r}(1-e^{-w/h})e^{-w/h}
			\{\widetilde u_h^{[\ell]}(w)+\widetilde v_h^{[\ell]}(w)\}\,dw,
	\end{align}
	where
	\begin{align*}
		\widetilde v_h^{[\ell]}(w)
			:=V_h^{[\ell]}(e^{-w/h})
			=\max\{\widetilde u_h^{[\ell]}(w),
			q_h(w)+\widetilde u_h^{[\ell-1]}(w)\}.
	\end{align*}
The $h=0$ term in \eqref{petruccelli_unrolled} is $O(r^{-1})$ on compact
	$z$-intervals.
To see the limit for a fixed continuous input $f$, write
$u=e^{-zt/r}$ directly in $B_h^{[\ell]}$ and replace
$H_h^{[\ell]}(u)$ by $f(-h\log u)$. With $a=z/r$ and
$\phi(a)=(1-e^{-a})/a$, $\phi(0)=1$, the resulting term is
	\begin{align*}
		a\int_0^1 t\,\frac{\phi(at)}{\phi(a)}e^{-at}
			f\bigl((h/r)zt\bigr)\,dt .
	\end{align*}
The factor multiplying $tf$ inside the integral tends to one uniformly
for $0\le z\le A$ and $0\le t\le1$. Including the outer powers of $x$,
the uniform Riemann limit is
$\int_0^z e^{s-z}\int_0^1 t f(st)\,dt\,ds$.
Substituting $w=st$ gives the positive operator
	\begin{align}\label{petruccelli_B_operator}
		(\mathcal Bf)(z)
			:=\int_0^z\frac{e^{s-z}}{s^2}
			\left(\int_0^s w f(w)\,dw\right)ds,
			\qquad (\mathcal Bf)(0):=0.
	\end{align}
On $C[0,A]$,
	\begin{align*}
		\|\mathcal B\|=(\mathcal B\mathbf1)(A)=\frac{1-e^{-A}}2,
			\qquad 2\|\mathcal B\|=1-e^{-A}<1.
	\end{align*}
Consequently the map
	\begin{align*}
		u\longmapsto \mathcal B\{u+\max(u,a)\}
	\end{align*}
	is a strict contraction on every finite interval whenever $a$ is fixed.
An upper/lower-envelope argument, given in the proof below and based on
	the equicontinuity established in Lemma~\ref{lem_petruccelli_compactness},
	applied to the exact triangular representation \eqref{petruccelli_unrolled}--
	\eqref{petruccelli_scaled_Bh}, gives full local-uniform convergence by induction on $\ell$.
This yields the following theorem.
%%%%%%%%%%%%%%%%%%%%%%%%%%%%%%%%%%%%%%%%%%%%%%%
\begin{theorem}%[Petruccelli boundary-layer limit]
\label{th_petruccelli_limit}
For every fixed $\ell\ge1$,
	\begin{align*}
		\widetilde u_r^{[\ell]}(z)\longrightarrow u_\ell(z)
	\end{align*}
	locally uniformly on $[0,\infty)$, where $u_0\equiv0$ and $u_\ell$ is
	the unique bounded solution of
	\begin{align}\label{petruccelli_limit_Bellman}
		z u_\ell'(z)+(1+z)u_\ell(z)
			=\int_0^z\max\{u_\ell(w),u_{\ell-1}(w)+q(w)\}\,dw.
	\end{align}
\end{theorem}
%%%%%%%%%%%%%%%%%%%%%%%%%%%%%%%%%%%%%%%%%%%%%%%
\begin{proof}
By Lemma~\ref{lem_petruccelli_compactness}, for every $A<\infty$ the
	family $(\widetilde u_r^{[\ell]})_{r\ge1}$ takes values in $[0,1]$ and is
	uniformly Lipschitz on $[0,A]$.
Assume inductively that
	$\widetilde u_r^{[\ell-1]}\to u_{\ell-1}$ locally uniformly; for $\ell=1$ this
	is trivial with $u_0\equiv0$.
Define the pointwise envelopes
	\begin{align*}
		\overline u(z):=\limsup_{r\to\infty}\widetilde u_r^{[\ell]}(z),
			\qquad
		\underline u(z):=\liminf_{r\to\infty}\widetilde u_r^{[\ell]}(z),
			\qquad z\ge0.
	\end{align*}
By the uniform Lipschitz bound, $\overline u$ and $\underline u$ are
	continuous, and for every $A<\infty$ and $\varepsilon>0$ there is $h_0$ such
	that
	\begin{align}\label{petruccelli_envelope_window}
		\underline u-\varepsilon\le\widetilde u_h^{[\ell]}\le\overline u+\varepsilon
			\quad\text{on }[0,A],\qquad h\ge h_0 .
	\end{align}
Indeed, otherwise there would be $h_j\to\infty$ and $z_j\in[0,A]$ with, say,
	$\widetilde u_{h_j}^{[\ell]}(z_j)>\overline u(z_j)+\varepsilon$; along a
	further subsequence $z_j\to z_*$, and equicontinuity together with the
	continuity of $\overline u$ gives
	$\limsup_j\widetilde u_{h_j}^{[\ell]}(z_*)\ge\overline u(z_*)+\varepsilon$,
	contradicting the definition of $\overline u(z_*)$; the lower bound is
	analogous.
Since $q_h\to q$ and $\widetilde u_h^{[\ell-1]}\to u_{\ell-1}$ locally
	uniformly, and since $\max(\cdot,a)$ is nondecreasing and $1$-Lipschitz,
	\eqref{petruccelli_envelope_window} yields, for
	$\widetilde v_h^{[\ell]}=\max\{\widetilde u_h^{[\ell]},q_h+\widetilde u_h^{[\ell-1]}\}$,
	\begin{align*}
		\max(\underline u,u_{\ell-1}+q)-\varepsilon-o(1)
			\le\widetilde v_h^{[\ell]}
			\le\max(\overline u,u_{\ell-1}+q)+\varepsilon+o(1)
	\end{align*}
	on $[0,A]$ as $h\to\infty$.
In the triangular representation \eqref{petruccelli_unrolled}--%
	\eqref{petruccelli_scaled_Bh} every summand is nonnegative and bounded by
	$1-e^{-z/r}\le z/r$, so that the terms with $h\le h_0$ contribute
	$O_{A,h_0}(r^{-1})$, whereas for $h>h_0$ the two-sided bounds above apply.
Letting first $r\to\infty$, using the Riemann limit
	\eqref{petruccelli_B_operator} for the fixed continuous functions
	$\overline u$ and $\underline u$, and then $\varepsilon\downarrow0$, we obtain
	\begin{align*}
		\overline u&\le
			\mathcal B\{\overline u+\max(\overline u,u_{\ell-1}+q)\},\\
		\underline u&\ge
			\mathcal B\{\underline u+\max(\underline u,u_{\ell-1}+q)\}.
	\end{align*}
Hence, with $\delta=\overline u-\underline u\ge0$,
	\begin{align*}
		\delta\le2\mathcal B\delta.
	\end{align*}
Taking suprema on $[0,A]$ gives
	$\|\delta\|_A\le(1-e^{-A})\|\delta\|_A$, so $\delta\equiv0$.
Thus $\widetilde u_r^{[\ell]}$ converges pointwise to
	$u_\ell:=\overline u=\underline u$, and, by equicontinuity, locally
	uniformly.
Passing to the limit in \eqref{petruccelli_unrolled} gives
	\begin{align}\label{petruccelli_B_fixedpoint}
		u_\ell=\mathcal B(u_\ell+v_\ell),\qquad
		v_\ell:=\max\{u_\ell,u_{\ell-1}+q\}.
	\end{align}
Differentiating \eqref{petruccelli_B_fixedpoint} yields
	\begin{align*}
		z u_\ell''+(z+2)u_\ell'+u_\ell=v_\ell.
	\end{align*}
Therefore the derivative of
	$zu_\ell'+(1+z)u_\ell-\int_0^zv_\ell(w)\,dw$ is zero.
Its value at the origin is zero, which proves \eqref{petruccelli_limit_Bellman}.
Conversely, solving \eqref{petruccelli_limit_Bellman} by the integrating
	factor $ze^z$ gives
	\begin{align*}
		u_\ell=\mathcal L v_\ell,
	\end{align*}
	with the operator $\mathcal L$ of
	\eqref{random_uniform_limit_operator}.
Since $\|\mathcal L\|_{C[0,A]}=1-q(A)<1$, the bounded solution is unique.
\end{proof}

The remarkable point is that \eqref{petruccelli_limit_Bellman} is
	\emph{identical} to the uniform-random-horizon equation
	\eqref{random_uniform_limit_Bellman} of Section~\ref{sec:random_full_information}.
For one selection, Porosi\'nski~\cite{porosinski2002} observed that the two
	problems have the same optimal thresholds and the same asymptotic winning
	probability.
Gnedin~\cite{gnedin2004} pointed out that equality of the thresholds does not
	by itself imply equality of the winning probabilities, and that the argument
	given for the latter in~\cite{porosinski2002} is flawed although its
	conclusion is correct.
The coincidence was studied further by Samuels~\cite{samuels2004} and, in the
	setting of the planar Poisson process, by Gnedin~\cite{gnedin2004}.
The identity of the two equations extends it, at the
	level of the limiting dynamic programming system, to every fixed number of selections.

To describe the free boundaries, put
	\begin{align*}
		d_\ell:=u_\ell-u_{\ell-1},\qquad
		v_\ell:=\max\{u_\ell,u_{\ell-1}+q\},\qquad
		v_0:=0,\qquad e_\ell:=v_\ell-v_{\ell-1}.
	\end{align*}
The limiting selection condition is
	\begin{align*}
		d_\ell(z)\le q(z).
	\end{align*}
Theorem~\ref{prop_petruccelli_diminishing} passes to the limit and
	gives $0\le d_{\ell+1}\le d_\ell$.
For $\ell\ge2$,
	\begin{align*}
		e_\ell=
			\begin{cases}
				d_\ell,&q\le d_\ell,\\
				q,&d_\ell\le q\le d_{\ell-1},\\
				d_{\ell-1},&d_{\ell-1}\le q,
			\end{cases}
	\end{align*}
	while $e_1=v_1$.
Hence $d_\ell\le e_\ell\le d_{\ell-1}$ for
	$\ell\ge2$ and $e_{\ell+1}\le e_\ell$.
%%%%%%%%%%%%%%%%%%%%%%%%%%%%%%%%%%%%%%%%%%%%%%%
\begin{lemma}%[Strict marginal monotonicity and the origin expansion]
\label{lem_petruccelli_strict_marginals}
For every $\ell\ge1$,
	\begin{align}\label{petruccelli_origin_expansion}
		d_\ell(z)=\frac{z^\ell}{\ell!(\ell+1)!}+O(z^{\ell+1})
			\qquad (z\downarrow0),
	\end{align}
	and, for every $z>0$,
	\begin{align*}
		d_\ell'(z)>0,\qquad d_{\ell+1}(z)<d_\ell(z).
	\end{align*}
\end{lemma}
%%%%%%%%%%%%%%%%%%%%%%%%%%%%%%%%%%%%%%%%%%%%%%%
\begin{proof}
By Theorem~\ref{th_petruccelli_limit}, the limiting
	Bellman--Volterra equation \eqref{petruccelli_limit_Bellman}
	is identical to \eqref{random_uniform_limit_Bellman} for the uniform-random-horizon model. 
Uniqueness of the bounded solution to this system yields 
	$u_\ell=\widehat u_\ell$ for every $\ell\ge0$.
Consequently $d_\ell=u_\ell-u_{\ell-1}$ agrees with the
	corresponding uniform-random-horizon marginal value, and
	Lemma~\ref{lem_uniform_crossing_strict_marginals} gives both
	the origin expansion \eqref{petruccelli_origin_expansion} and the two strict inequalities.
\end{proof}
%%%%%%%%%%%%%%%%%%%%%%%%%%%%%%%%%%%%%%%%%%%%%%%
\begin{theorem}%[Unique ordered Petruccelli boundaries]
\label{th_petruccelli_boundaries}
For each $\ell\ge1$ there is a unique $c^{P}_\ell>0$ satisfying
	\begin{align*}
		d_\ell(c^{P}_\ell)=q(c^{P}_\ell).
	\end{align*}
Moreover,
	\begin{align*}
		0<c^{P}_1<c^{P}_2<\cdots,\qquad c^{P}_\ell\longrightarrow\infty.
	\end{align*}
If $b_r^{[\ell]}$ denotes the lower endpoint of the terminal connected
	component (the one adjacent to $x=1$) of the finite-$r$ exercise set, then
	\begin{align}\label{petruccelli_finite_boundary}
		-r\log b_r^{[\ell]}\longrightarrow c^{P}_\ell,
			\qquad
		b_r^{[\ell]}=1-\frac{c^{P}_\ell}{r}+o(r^{-1}).
	\end{align}
\end{theorem}
%%%%%%%%%%%%%%%%%%%%%%%%%%%%%%%%%%%%%%%%%%%%%%%
\begin{proof}
By Lemma~\ref{lem_petruccelli_strict_marginals},
	$d_\ell(0)=0<q(0)=1$, while $d_\ell$ is strictly positive and increasing
	on $(0,\infty)$.
Fix $z_0>0$.
Since $q(z)\downarrow0$, there exists
	$Z>z_0$ such that $q(Z)<d_\ell(z_0)\le d_\ell(Z)$.
Thus a crossing exists; strict increase of $d_\ell$ and strict decrease of $q$ make it
	unique.
At $c^{P}_\ell$, $d_{\ell+1}(c^{P}_\ell)<d_\ell(c^{P}_\ell)=q(c^{P}_\ell)$, so
	$c^{P}_{\ell+1}>c^{P}_\ell$.

If the increasing sequence $(c^{P}_\ell)$ were bounded by $C$, then
	\begin{align*}
		q(C)\le q(c^{P}_\ell)=d_\ell(c^{P}_\ell)\le d_\ell(C).
	\end{align*}
But $\sum_{j=1}^m d_j(C)=u_m(C)\le1$ and $d_j(C)\ge0$, so
	$d_\ell(C)\to0$, contradicting $q(C)>0$.
Hence $c^{P}_\ell\to\infty$.

Finally, local-uniform convergence in
	Theorem~\ref{th_petruccelli_limit} implies local-uniform convergence of
	the finite exercise advantages
	$q_r-(\widetilde u_r^{[\ell]}-\widetilde u_r^{[\ell-1]})$ to
	$q-d_\ell$.
By the exact selection condition
	$p_r\ge\Delta_r^{[\ell]}$, the finite exercise set, in the coordinate
	$z=-r\log x$, is the set on which this advantage is nonnegative.
Since $d_\ell$ is strictly increasing, $q$ is strictly decreasing and
	$d_\ell(c^{P}_\ell)=q(c^{P}_\ell)$, the limit $q-d_\ell$ is strictly positive on
	$[0,c^{P}_\ell)$ and strictly negative on the whole half-line $(c^{P}_\ell,\infty)$.
Fix $0<\varepsilon<c^{P}_\ell$ and $A>c^{P}_\ell+\varepsilon$.
Then
	\begin{align*}
		\min_{0\le z\le c^{P}_\ell-\varepsilon}(q-d_\ell)>0,
			\qquad
		\max_{c^{P}_\ell+\varepsilon\le z\le A}(q-d_\ell)<0,
	\end{align*}
	and uniform convergence on $[0,A]$ gives the same two signs for the finite
	exercise advantage for all sufficiently large $r$.
Hence, for such $r$, the finite exercise set contains $\{0\le z\le c^{P}_\ell-\varepsilon\}$ and is
	disjoint from $[c^{P}_\ell+\varepsilon,A]$.
The terminal exercise component,
	which is adjacent to $x=1$ ($z=0$), therefore contains
	$[0,c^{P}_\ell-\varepsilon]$ and cannot reach beyond $c^{P}_\ell+\varepsilon$, 
	so that
	\begin{align*}
		c^{P}_\ell-\varepsilon\le-r\log b_r^{[\ell]}\le c^{P}_\ell+\varepsilon .
	\end{align*}
Letting $\varepsilon\downarrow0$ proves
	$-r\log b_r^{[\ell]}\to c^{P}_\ell$; exponentiation gives the second
	relation in \eqref{petruccelli_finite_boundary}.
\end{proof}
%%%%%%%%%%%%%%%%%%%%%%%%%%%%%%%%%%%%%%%%%%%%%%%
\begin{corollary}%[Asymptotic form of the terminal exercise boundary]
\label{cor_petruccelli_asymptotic_times}
Fix $\ell$ and $A>c^{P}_\ell$.
Uniformly for scaled states
	$z=-(N-i)\log\mathcal R_i\in[0,A]$ with $N-i\to\infty$, the exact
	level-$\ell$ decision satisfies, away from an arbitrarily small
	neighborhood of $c^{P}_\ell$,
	\begin{align*}
		\text{select the current upper record}
			\quad\Longleftrightarrow\quad
		-(N-i)\log\mathcal R_i\le c^{P}_\ell+o(1).
	\end{align*}
Equivalently, the lower endpoint of the terminal exercise component is
	$1-c^{P}_\ell/(N-i)+o((N-i)^{-1})$.
\end{corollary}
%%%%%%%%%%%%%%%%%%%%%%%%%%%%%%%%%%%%%%%%%%%%%%%
\begin{proof}
This is the sign-separation statement in the proof of
	Theorem~\ref{th_petruccelli_boundaries}: for every $\varepsilon>0$ and
	$A>c^{P}_\ell+\varepsilon$, the finite exercise advantage is positive on
	$[0,c^{P}_\ell-\varepsilon]$ and negative on the whole interval
	$[c^{P}_\ell+\varepsilon,A]$ for all large residual horizons; apply it with
	residual horizon $r=N-i$.
\end{proof}

We now close the tail issue left open by the local convergence theorem.
Since the limiting equation is identical to that of Section~\ref{sec:random_full_information},
	uniqueness and Theorem~\ref{th_random_uniform_asymptotic_values} 
	give $u_m=\widehat u_m$ and therefore the finite limit
	\begin{align*}
		p_m^P:=\lim_{z\to\infty}u_m(z)=\widehat p_m.
	\end{align*}
Let
	\begin{align*}
		\mathsf W_N^{[m]}
	\end{align*}
	denote the optimal winning probability in the $N$-observation
	Petruccelli problem with at most $m$ selections.
Equivalently,
	\begin{align*}
		P_N^{[m]}(\mathrm{win})
			:=\mathsf W_N^{[m]}=V_{N-1}^{[m]}(0),
			\qquad N\ge1,
	\end{align*}
	because the first observation is an upper record and its observed range is zero.
Throughout, strategies are translation invariant, that
	is, they depend on the observations only through their differences.
For such strategies the winning probability does not depend on $\theta$, and
	it coincides with the generalized Bayes value computed from the posterior;
	in particular, $\mathsf W_N^{[m]}$ is the winning probability of the best
	invariant rule (Petruccelli~\cite{petruccelli}).
Moreover, the range $\mathcal R_k$ of the first $k$ observations is an ancillary statistic: writing
	$X_j=\theta-\tfrac12+U_j$ with $U_1,U_2,\ldots$ i.i.d.\ $U(0,1)$, $\mathcal R_k$ is the
	range of $U_1,\ldots,U_k$, so that its law
	\eqref{petruccelli_range_distribution} does not depend on $\theta$.
Hence $E[C_r^{[m]}(\mathcal R_k)]$ has the same value for every $\theta$ and may be
	computed from \eqref{petruccelli_range_distribution}.
For the probabilistic estimates below we may therefore fix the sampling interval to be $[0,1]$,
	and the conditional bound by $C_r^{[m]}(\mathcal R_k)$ in
	Lemma~\ref{lem_petruccelli_burnin} is taken with respect to the posterior
	given the first $k$ observations.
%%%%%%%%%%%%%%%%%%%%%%%%%%%%%%%%%%%%%%%%%%%%%%%
\begin{lemma}%[Burn-in sandwich]
\label{lem_petruccelli_burnin}
Let $2\le k<N$, put $r=N-k$, and let
	\begin{align*}
		\mathcal R_k:=\max_{1\le i\le k}X_i-\min_{1\le i\le k}X_i
	\end{align*}
	be the range of the first $k$ observations.
Then, for every fixed $m\ge1$,
	\begin{align}\label{petruccelli_burnin_sandwich}
		E[C_r^{[m]}(\mathcal R_k)] \le \mathsf W_N^{[m]}
			\le \frac{k}{N}+E[C_r^{[m]}(\mathcal R_k)].
	\end{align}
Moreover, for $0\le x\le1$,
	\begin{align}\label{petruccelli_range_distribution}
		P(\mathcal R_k\le x) =k x^{k-1}-(k-1)x^k =x^{k-1}\{k-(k-1)x\}.
	\end{align}
\end{lemma}
%%%%%%%%%%%%%%%%%%%%%%%%%%%%%%%%%%%%%%%%%%%%%%%
\begin{proof}[Proof of Lemma~\ref{lem_petruccelli_burnin}]
Consider first the admissible strategy which rejects the first $k$
	observations and then uses the optimal $m$-selection continuation rule.
Conditionally on the first $k$ observations, its winning probability is
	exactly $C_r^{[m]}(\mathcal R_k)$; hence the left-hand inequality in
	\eqref{petruccelli_burnin_sandwich} follows.

For the reverse inequality, take any admissible strategy and let $W$ be
	its win indicator.
Let
	\begin{align*}
		I^* :=\operatorname*{argmax}_{1\le i\le N}X_i .
	\end{align*}
Let $W^{>k}$ denote the indicator of the event that the strategy selects
	the overall maximum at some time greater than $k$.
Equivalently,
	\begin{align*}
		W^{>k}:= W\mathbf 1_{\{I^*>k\}} .
	\end{align*}
Since a win requires that a selected observation be the overall maximum,
	we have
	\begin{align*}
		W= W\mathbf 1_{\{I^*\le k\}}+ W\mathbf 1_{\{I^*>k\}}\le\mathbf 1_{\{I^*\le k\}} +W^{>k}.
	\end{align*}
Conditionally on $\F_k$, the selections made at times $i>k$ form a
	continuation strategy for the $r$ remaining observations which uses at most
	$m$ rights and selects only observations after time $k$.
Hence $E[W^{>k}\mid\F_k]\le C_r^{[m]}(\mathcal R_k)$, because $C_r^{[m]}(\mathcal R_k)$ is the
	optimal value of such a continuation with all $m$ rights available.
Since, by exchangeability, the location of the overall maximum is uniform on $\{1,\ldots,N\}$,
	\begin{align*}
		P\{\operatorname*{argmax}_{1\le i\le N}X_i\le k\}=\frac{k}{N}.
	\end{align*}
Taking expectations in the displayed inequality for $W$ proves the upper bound.

Finally, \eqref{petruccelli_range_distribution} is the classical range
	formula for $k$ independent $U(0,1)$ observations: the joint density of
	the sample minimum $a$ and maximum $b$ is
	$k(k-1)(b-a)^{k-2}$ on $0<a<b<1$, and integration over
	$b-a\le x$ gives the displayed expression.
\end{proof}

The next lemma is a diagonal form of the local-uniform convergence in
	Theorem~\ref{th_petruccelli_limit}.
%%%%%%%%%%%%%%%%%%%%%%%%%%%%%%%%%%%%%%%%%%%%%%%
\begin{lemma}%[Expanding convergence window]
\label{lem_petruccelli_expanding_window}
Fix $m$.
There exists a nondecreasing deterministic sequence
	$A_N\uparrow\infty$, which may be chosen so slowly that
	$A_N\le N^{1/2}$, such that
	\begin{align}\label{petruccelli_expanding_window}
		\max_{1\le\ell\le m}\  \sup_{N/2\le r\le N}\ \sup_{0\le z\le A_N}
			\left|\widetilde u_r^{[\ell]}(z)-u_\ell(z)\right|
			\longrightarrow0,
	\end{align}
	and, simultaneously,
	\begin{align}\label{petruccelli_expanding_q}
		\sup_{N/2\le r\le N}\sup_{0\le z\le A_N}|q_r(z)-q(z)|
			\longrightarrow0.
	\end{align}
\end{lemma}
%%%%%%%%%%%%%%%%%%%%%%%%%%%%%%%%%%%%%%%%%%%%%%%
\begin{proof}[Proof of Lemma~\ref{lem_petruccelli_expanding_window}]
For every integer $L\ge1$, local-uniform convergence gives an integer
	$n_L$ such that, whenever $r\ge n_L$, all the errors in
	\eqref{petruccelli_expanding_window}--\eqref{petruccelli_expanding_q}
	are at most $1/L$ on $[0,L]$, simultaneously for $1\le\ell\le m$.
Increase the $n_L$ if necessary so that $n_L\uparrow\infty$.
Define $A_N$ to be the largest integer $L$ such that
	\begin{align*}
		2n_L\le N,\qquad L\le N^{1/2}.
	\end{align*}
Then $A_N\uparrow\infty$, and for $N/2\le r\le N$ we have
	$r\ge n_{A_N}$, which proves both assertions.
\end{proof}

Choose
	\begin{align}\label{petruccelli_burnin_choice}
		k_N:=\left\lfloor\frac{N}{\sqrt{A_N}}\right\rfloor,
			\qquad r_N:=N-k_N,
			\qquad Z_N:=-r_N\log \mathcal R_{k_N}.
	\end{align}
Then $k_N\to\infty$, $k_N/N\to0$, and $r_N/N\to1$.
%%%%%%%%%%%%%%%%%%%%%%%%%%%%%%%%%%%%%%%%%%%%%%%
\begin{lemma}%[Forgetting of the initial zero-range state]
\label{lem_petruccelli_forgetting}
With the choice \eqref{petruccelli_burnin_choice},
	\begin{align}\label{petruccelli_Z_properties}
		Z_N\longrightarrow\infty\quad\text{in probability},
			\qquad
		P(Z_N>A_N)\longrightarrow0.
	\end{align}
Consequently, for every fixed $m$,
	\begin{align}\label{petruccelli_expectation_to_tail}
		E[C_{r_N}^{[m]}(\mathcal R_{k_N})]
			\longrightarrow
			p_m^P:=\lim_{z\to\infty}u_m(z).
	\end{align}
\end{lemma}
%%%%%%%%%%%%%%%%%%%%%%%%%%%%%%%%%%%%%%%%%%%%%%%
\begin{proof}[Proof of Lemma~\ref{lem_petruccelli_forgetting}]
Write $k=k_N$, $r=r_N$, and $A=A_N$.
By \eqref{petruccelli_range_distribution}, with $x=e^{-A/r}$,
	\begin{align*}
		P(Z_N>A)
			&=P(\mathcal R_k<e^{-A/r})\\
		&=x^{k-1}\{k-(k-1)x\}\\
		&\le e^{-(k-1)A/r}\left(1+\frac{kA}{r}\right).
	\end{align*}
Since $kA/r\sim\sqrt A\to\infty$, the last expression tends to zero.

Next fix $B<\infty$ and put $\delta=1-e^{-B/r}\le B/r$.
If $\mathcal R_k\ge1-\delta$, then necessarily one observation lies in
	$[0,\delta]$ and another lies in $[1-\delta,1]$.
A union bound over ordered pairs gives
	\begin{align*}
		P(Z_N\le B)
			&=P(\mathcal R_k\ge e^{-B/r})\\
		&\le k(k-1)\delta^2 \le \left(\frac{kB}{r}\right)^2
			\longrightarrow0,
	\end{align*}
	because $k/r\sim A^{-1/2}$.
This proves \eqref{petruccelli_Z_properties}.

On the event $Z_N\le A_N$,
	\begin{align*}
		C_{r_N}^{[m]}(\mathcal R_{k_N}) =\widetilde u_{r_N}^{[m]}(Z_N),
	\end{align*}
	and Lemma~\ref{lem_petruccelli_expanding_window} shows that the latter
	differs from $u_m(Z_N)$ by $o(1)$ uniformly.
The complementary event has probability $o(1)$ and all value functions lie in $[0,1]$.
Since $Z_N\to\infty$ in probability and $u_m(z)\to p_m^P$, boundedness gives
	$u_m(Z_N)\to p_m^P$ in $L^1$.
This proves \eqref{petruccelli_expectation_to_tail}.
\end{proof}

We can now identify the global finite-horizon winning-probability limit.
%%%%%%%%%%%%%%%%%%%%%%%%%%%%%%%%%%%%%%%%%%%%%%%
\begin{theorem}
\label{th_petruccelli_global_probability}
For every fixed $m\ge1$,
	\begin{align*}
		\qquad\mathsf W_N^{[m]}\longrightarrow p_m^P :=\lim_{z\to\infty}u_m(z).
			\qquad
	\end{align*}
In particular, the boundary-layer tail value is the actual asymptotic
	winning probability in the finite Petruccelli problem.
\end{theorem}
%%%%%%%%%%%%%%%%%%%%%%%%%%%%%%%%%%%%%%%%%%%%%%%
\begin{proof}
Apply Lemma~\ref{lem_petruccelli_burnin} with $k=k_N$ and use
	Lemma~\ref{lem_petruccelli_forgetting}.
Since $k_N/N\to0$,
	\begin{align*}
		E[C_{r_N}^{[m]}(\mathcal R_{k_N})]
			\le \mathsf W_N^{[m]}
			\le \frac{k_N}{N}+E[C_{r_N}^{[m]}(\mathcal R_{k_N})],
	\end{align*}
	and both bounds converge to $p_m^P$.
\end{proof}

It remains to justify that the limiting constants themselves produce an
	asymptotically optimal finite-horizon strategy.
Define the deterministic boundary policy $\widehat\pi_N^{[m]}$ as follows.
At an upper record with $r$ observations remaining and $\ell$ rights remaining, select if
	\begin{align}\label{petruccelli_boundary_policy}
		-r\log\mathcal R_i\le c^{P}_\ell,
	\end{align}
	with a terminal upper record selected whenever a right remains.
Set $-r\log0=+\infty$ for $r>0$ and use the state zero for $r=0$.
After a selection the next boundary is $c^{P}_{\ell-1}$.
%%%%%%%%%%%%%%%%%%%%%%%%%%%%%%%%%%%%%%%%%%%%%%%
\begin{theorem}%[Asymptotically optimal Petruccelli stopping vector]
\label{th_petruccelli_asymptotic_policy}
For every fixed $m$, the boundary policy \eqref{petruccelli_boundary_policy}
	is asymptotically optimal.
Its stopping times may be written
	\begin{align*}
		\widehat\tau_*^{[m]}&=
			\inf\{i\ge1:X_i=M_i,
			-(N-i)\log\mathcal R_i\le c^{P}_m\},\\
		\widehat\tau_*^{[\ell]}&=
			\inf\{i>\widehat\tau_*^{[\ell+1]}:X_i=M_i,
			-(N-i)\log\mathcal R_i\le c^{P}_\ell\},
			\qquad \ell=m-1,\ldots,1,
	\end{align*}
	with the terminal convention described above, and
	\begin{align*}
		P_{\widehat\pi_N^{[m]}}(\mathrm{win})
			\longrightarrow p_m^P.
	\end{align*}
Consequently
	\begin{align}\label{petruccelli_policy_optimality_gap}
		\mathsf W_N^{[m]}
			-P_{\widehat\pi_N^{[m]}}(\mathrm{win})
			\longrightarrow0.
	\end{align}
\end{theorem}
%%%%%%%%%%%%%%%%%%%%%%%%%%%%%%%%%%%%%%%%%%%%%%%
\begin{proof}
Let $\widehat C_r^{[\ell]}$ and $\widehat V_r^{[\ell]}$ denote the
	continuation and decision values generated by the fixed boundary policy.
They satisfy the same positive continuation recursion
	\eqref{petruccelli_C_recursion}, while the maximum in
	\eqref{petruccelli_V_recursion} is replaced by the branch prescribed by
	\eqref{petruccelli_boundary_policy}.
Although the finite decision value
	may have a small jump at the imposed threshold, it remains bounded by one;
	therefore the proof of Lemma~\ref{lem_petruccelli_compactness} gives the
	same $4r$ Lipschitz bound for $\widehat C_r^{[\ell]}$.
Hence the scaled continuation values are locally relatively compact.

We prove convergence by induction on $\ell$. Write
$w_h(z)=\widehat C_h^{[\ell]}(e^{-z/h})$ for $h\ge1$ and fix $A>0$.
Suppose the preceding level converges locally uniformly to $u_{\ell-1}$;
this holds trivially at level zero. Put
	\begin{align*}
		D_h=\|w_h-u_\ell\|_{[0,A]},\qquad D=\limsup_{h\to\infty}D_h .
	\end{align*}
The finite policy selects on exactly $z\le c^P_\ell$ in these coordinates.
The limiting optimal value $v_\ell$ uses the same selector by
Theorem~\ref{th_petruccelli_boundaries}, and its branches agree at equality.
On the selection branch the error in the decision value tends uniformly
to zero by the induction hypothesis and $q_h\to q$. On the continuation
branch the error is at most $D_h$. Consequently the scaled sum of the
two policy values differs from $u_\ell+v_\ell$ by at most $2D_h+o(1)$,
uniformly on $[0,A]$, even if the finite decision value has a jump.

Apply the positive triangular sum in \eqref{petruccelli_unrolled}--%
\eqref{petruccelli_scaled_Bh} to this difference. For a unit input,
the sum of its weights is exactly
	\begin{align*}
		\sum_{h=0}^{r-1}x^{r-1-h}(1-x)/2=(1-e^{-z})/2,\qquad x=e^{-z/r}.
	\end{align*}
Any fixed initial block contributes $O_A(1/r)$ for bounded inputs.
For the fixed continuous input $u_\ell+v_\ell$, the sum converges
uniformly to $\mathcal B(u_\ell+v_\ell)=u_\ell$ by
\eqref{petruccelli_B_fixedpoint}. Here we use the uniform Riemann limit preceding
\eqref{petruccelli_B_operator}.
Bounding the tail errors by
$2D+\varepsilon$ and then letting $\varepsilon\downarrow0$ yields
$D\le(1-e^{-A})D$. Thus $D=0$, proving local uniform convergence.

Apply the diagonal construction of
	Lemma~\ref{lem_petruccelli_expanding_window} afresh to these policy values.
Thus there is a sequence $\widehat A_N\uparrow\infty$ and a burn-in
	\begin{align*}
		\widehat k_N=\left\lfloor N/\sqrt{\widehat A_N}\right\rfloor,
			\qquad \widehat r_N=N-\widehat k_N,
	\end{align*}
	for which the proof of Lemma~\ref{lem_petruccelli_forgetting} applies
	verbatim.
The boundary policy that deliberately ignores the first
	$\widehat k_N$ observations consequently has winning probability tending
	to $p_m^P$.

It remains only to remove this artificial burn-in.
Through time $\widehat k_N$, a selection under the full boundary policy can occur only
	if
	\begin{align*}
		\mathcal R_{\widehat k_N}\ge \exp\{-c^{P}_m/\widehat r_N\},
	\end{align*}
	because the range is nondecreasing and $c^{P}_\ell\le c^{P}_m$.
With $\delta_N=1-e^{-c^{P}_m/\widehat r_N}\le c^{P}_m/\widehat r_N$, the same
	ordered-pair bound used above gives
	\begin{align*}
		P\{\text{the boundary policy selects by time }\widehat k_N\}
			\le \widehat k_N(\widehat k_N-1)\delta_N^2
			\le \left(\frac{\widehat k_Nc_m^{P}}{\widehat r_N}\right)^2
			\longrightarrow0.
	\end{align*}
Hence the full policy and its burn-in version coincide with probability
	$1-o(1)$, so the full policy also has limiting winning probability
	$p_m^P$.
Combining this with Theorem~\ref{th_petruccelli_global_probability} proves
	\eqref{petruccelli_policy_optimality_gap}.
\end{proof}
%%%%%%%%%%%%%%%%%%%%%%%%%%%%%%%%%%%%%%%%%%%%%%%
\subsection{A multiple Petruccelli--Porosi\'nski coincidence}
%%%%%%%%%%%%%%%%%%%%%%%%%%%%%%%%%%%%%%%%%%%%%%%
\label{sec:petruccelli_porosinski}
By uniqueness of the bounded solution of the common Volterra equation,
	Theorem~\ref{th_petruccelli_limit} and
	Theorem~\ref{th_random_uniform_asymptotic_values} imply equality of the
	entire limiting value functions.
In particular, define the Petruccelli limiting winning probability by
	\begin{align*}
		p_\ell^{P}:=\lim_{z\to\infty}u_\ell(z).
	\end{align*}
The limit exists because $u_\ell=\widehat u_\ell$.
We then have the following rigorous identity.
%%%%%%%%%%%%%%%%%%%%%%%%%%%%%%%%%%%%%%%%%%%%%%%
\begin{theorem}%[Multiple Petruccelli--Porosi\'nski coincidence]
\label{th_petruccelli_porosinski_coincidence}
For every fixed $\ell\ge1$, the Petruccelli limiting value function is
	identical to that of the full-information best-choice problem with a
	uniform random horizon in Section~\ref{sec:random_full_information}:
	\begin{align}\label{petruccelli_porosinski_identity}
		u_\ell=\widehat u_\ell,\qquad
		c^{P}_\ell=\widehat c_\ell,\qquad
		p_\ell^{P}=\widehat p_\ell.
	\end{align}
By Theorem~\ref{th_petruccelli_global_probability}, $p_\ell^P$ is the
	actual finite-horizon Petruccelli winning-probability limit for every
	fixed $\ell$.
Hence \eqref{petruccelli_porosinski_identity} extends the
	one-choice coincidence~\cite{porosinski2002,samuels2004,gnedin2004}
	to every fixed number of selections.
\end{theorem}
%%%%%%%%%%%%%%%%%%%%%%%%%%%%%%%%%%%%%%%%%%%%%%%
The equality of the winning probabilities is not inferred here from the
	equality of the boundaries.
It follows from the equality of the limiting value functions together with the
	separate convergence results for the two finite-horizon problems,
	Theorems~\ref{th_random_uniform_asymptotic_values}
	and~\ref{th_petruccelli_global_probability}.

For numerical integration set $A_\ell(z)=\int_0^z v_\ell(w)\,dw$.
We integrate $A_\ell'=v_\ell$ and
	$zu_\ell'=A_\ell-(1+z)u_\ell$ simultaneously across levels, restarting
	at each crossing $u_\ell-u_{\ell-1}=q$. 
The tail formula \eqref{random_uniform_p} then gives the winning probability.
The first ten pairs of constants are shown in 
	Table~\ref{tab:petruccelli_asymptotic_constants}.
The first three agree, as they must, with Table~\ref{tab:random_uniform_asymptotic_constants}.
\begin{table}[H]
\begin{center}
\begin{tabular}{|c|c|c|}
\hline
Number of selections $\ell$ & $c^{P}_\ell$ & $p_\ell^{P}$\\
\hline
$1$ & $2.1198244$ & $0.435170806$\\
\hline
$2$ & $4.2774307$ & $0.674101834$\\
\hline
$3$ & $7.7504996$ & $0.805184217$\\
\hline
$4$ & $13.4642517$ & $0.879878829$\\
\hline
$5$ & $22.5861159$ & $0.924242000$\\
\hline
$6$ & $36.8013596$ & $0.951435093$\\
\hline
$7$ & $58.6506730$ & $0.968490164$\\
\hline
$8$ & $91.9322850$ & $0.979369024$\\
\hline
$9$ & $142.2992283$ & $0.986396816$\\
\hline
$10$& $218.1450477$ & $0.990981018$\\
\hline
\end{tabular}
\caption{Numerical approximations to the Petruccelli boundary constants and asymptotic winning probabilities.}
\label{tab:petruccelli_asymptotic_constants}
\end{center}
\end{table}

The comparison with Stewart is structural.
In Stewart's model the
	Bayesian endpoint learning is asymptotically washed out and the asymptotic winning probabilities
	converge to the no-information multiple-secretary constants.
In Petruccelli's model, by contrast, the range remains informative under
	the $r^{-1}$ boundary-layer scaling, and the limiting problem retains a
	nontrivial Bayesian state.
The latter nevertheless belongs to the same
	Volterra universality class as the uniform-random-horizon full-information
	problem of Section~\ref{sec:random_full_information}.
%%%%%%%%%%%%%%%%%%%%%%%%%%%%%%%%%%%%%%%%%%%%%%%
\section{Bayesian Best Choice with Unknown Normal Mean and Variance}
\label{sec:normal_unknown}
%%%%%%%%%%%%%%%%%%%%%%%%%%%%%%%%%%%%%%%%%%%%%%%
\subsection{Bayesian state and optimal stopping rule}
Let $X_1,\ldots,X_N$, conditionally on $(\mu,\sigma^2)$, be i.i.d.
	$N(\mu,\sigma^2)$ random variables. 
Both parameters are unknown and one observation must be selected in order 
	to maximize the probability of selecting the overall maximum.
In the classical full-information model, the Gilbert--Mosteller
	threshold rule and the monotone one-step look-ahead approach of
	Sakaguchi~\cite{gilbertmosteller,sakaguchi1978} are available.
The present example distinguishes an optimal \emph{one-dimensional
	threshold region} from optimality of the \emph{one-step look-ahead
	rule that selects the next record}.

Sakaguchi~\cite{sakaguchi1961} studied sequential optimal stopping by
	dynamic programming for normal observations with an unknown mean and
	known variance. 
DeGroot~\cite{degroot1968} subsequently investigated
	Bayesian optimal stopping with an unknown normal mean.
Their payoff criteria differ from the present best-choice objective of
	maximizing the probability of selecting the overall maximum.
For the best-choice criterion, Petruccelli~\cite{petruccelli1978,petruccelli}
	established and later summarized the fact that the normal location--scale
	family admits minimax stopping rules attaining the full-information
	asymptotic winning probability.  
The 1980 article itself studied a different, fixed-width uniform location family.  
Its minimax argument uses invariance theory associated with Kiefer~\cite{kiefer1957}.
Engen and Seim~\cite{engenseim1987} derived uniformly best invariant
	stopping rules for normal observations with unknown mean and variance.
Here we consider a distinct, proper normal--inverse-gamma Bayesian
	formulation, derive its finite-horizon Bellman recursion, and examine
	why a one-step look-ahead policy need not be optimal.  
The present model should not be confused with the fixed-width uniform model 
	of the preceding section.

Assume the proper conjugate prior
	\begin{align}
 		\mu\mid\sigma^2&\sim N(\mu_0,\sigma^2/\kappa_0),&
 		\sigma^2&\sim\operatorname{IG}(\alpha_0,\beta_0),
 		\qquad\kappa_0,\alpha_0,\beta_0>0,
 			\label{normal_prior}
	\end{align}
	where $\operatorname{IG}(\alpha,\beta)$ has density
	$\beta^\alpha v^{-\alpha-1}\exp(-\beta/v)/\Gamma(\alpha)$ for $v>0$.
Write $\mathcal F_i=\sigma(X_1,\ldots,X_i)$ and $M_i=\max_{j\le i}X_j$. 
The posterior parameters are
	\begin{align}
 		\kappa_i&=\kappa_0+i,& \alpha_i&=\alpha_0+\tfrac i2,\nonumber\\
 		\mu_i&=\frac{\kappa_0\mu_0+i\bar X_i}{\kappa_0+i},&
 		\beta_i&=\beta_0+\frac12\sum_{j=1}^i(X_j-\bar X_i)^2
 			+\frac{\kappa_0i}{2(\kappa_0+i)}(\bar X_i-\mu_0)^2.
 		\label{normal_posterior}
	\end{align}
The one-step predictive distribution is Student $t$ with
	$2\alpha_i$ degrees of freedom, location $\mu_i$, and scale $s_i$, where
	\begin{align}
		 s_i^2:=\frac{\beta_i(\kappa_i+1)}{\alpha_i\kappa_i}.
		 \label{normal_scale}
	\end{align}
Define the standardized current record $Z_i=(M_i-\mu_i)/s_i$.
Let $T=(X_{i+1}-\mu_i)/s_i$, with density $f_{2\alpha_i}$, and put
	\begin{align}
 		R_i(t)&:=\left\{\frac{\kappa_i(\kappa_i+2)}{(\kappa_i+1)^2}
			\frac{2\alpha_i+t^2}{2\alpha_i+1}\right\}^{1/2},\nonumber\\
		 U_i(z,t)&:=\frac{\max\{z,t\}-t/(\kappa_i+1)}{R_i(t)}.
 		\label{normal_update}
	\end{align}
The posterior updates imply $s_{i+1}/s_i=R_i(T)$ and
	$Z_{i+1}=U_i(Z_i,T)$. Since $\kappa_i,\alpha_i$ depend only on $i$,
	the relevant record state reduces to one real variable.

Let $S_{i,N}(z)$ be the conditional probability of winning when
	stopping at a current record with standardized value $z$, and let
	$C_{i,N}(z)$ denote the optimal conditional probability when
	continuing past that observation. 
With $S_{N,N}\equiv1$ and $C_{N,N}\equiv0$, backward induction gives
	\begin{align}
 		S_{i,N}(z)&=\int_{-\infty}^{z} S_{i+1,N}(U_i(z,t))f_{2\alpha_i}(t)\,dt,
 			\label{normal_S_dp}\\
 		C_{i,N}(z)&=\int_{-\infty}^{\infty}\max\left\{\mathbf1_{\{t>z\}}S_{i+1,N}(U_i(z,t)),
 			C_{i+1,N}(U_i(z,t))\right\}f_{2\alpha_i}(t)\,dt.
		 \label{normal_C_dp}
	\end{align}
In particular, no selection can succeed at the next observation
	unless that observation is a new record.
%%%%%%%%%%%%%%%%%%%%%%%%%%%%%%%%%%%%%%%%%%%%%%%
\begin{theorem}%[Unique optimal Bayesian threshold]
\label{th:normal_threshold}
Under \eqref{normal_prior}, for each $1\le i<N$ there is a unique
	real $c_{i,N}$ satisfying
	\begin{align}
 		S_{i,N}(c_{i,N})=C_{i,N}(c_{i,N}).
			 \label{normal_threshold_equation}
	\end{align}
An optimal stopping time is
	\begin{align}
 		\tau^*=\inf\left\{1\le i<N:X_i=M_i,\
 		\frac{X_i-\mu_i}{s_i}\ge c_{i,N}\right\}\wedge N.
			\label{normal_optimal_tau}
	\end{align}
The threshold depends only on $(N,i,\kappa_0,\alpha_0)$,
	although it need not lie in the range of attainable $Z_i$.
\end{theorem}
%%%%%%%%%%%%%%%%%%%%%%%%%%%%%%%%%%%%%%%%%%%%%%%
\begin{proof}
Fix the posterior at time $i$ and standardize all future
	observations by $\mu_i,s_i$. 
The joint distribution of the future standardized observations $T_1,\ldots,T_{N-i}$ 
	depends only on $(\kappa_i,\alpha_i)$ and not on the current record level $z$.
Therefore
	\begin{align*}
 		S_{i,N}(z)&=P(\max_{1\le j\le N-i}T_j\le z),\\
 		C_{i,N}(z)&=\sup_\rho P\left(
 		T_\rho=\max_{1\le j\le N-i}T_j,\ T_\rho>z\right),
	\end{align*}
	where $\rho$ ranges over stopping times for the future sequence.
The first function is strictly increasing and continuous, whereas
	the second is nonincreasing and continuous.  
Continuity of the second follows, for example, by bounding the change of any policy's
	payoff by $P(\max_j T_j\in[z,z'])$ and taking suprema.
Hence $S_{i,N}-C_{i,N}$ is strictly increasing, with limits
	strictly negative at $-\infty$ and $1$ at $+\infty$.
Its unique zero is \eqref{normal_threshold_equation}, and the
	Bellman maximization yields \eqref{normal_optimal_tau}.
The recursion depends on the data only through $z$ and the
	nonrandom pair $(\kappa_i,\alpha_i)$.
\end{proof}

\noindent\textit{Remark.}
A threshold in the variable $z$ is not the same as forward invariance
	of a one-step look-ahead stopping set. 
Even if a new record is observed, one need not have $Z_{i+1}\ge Z_i$. 
The theorem does not assert one-step look-ahead optimality.
\subsection{Finite-horizon winning probability and a numerical test of one-step look-ahead}
Set $T_1=(X_1-\mu_0)/s_0$.  Its density is $f_{2\alpha_0}$,
	and the standardized record after the first observation is
	$z_1(t)=\kappa_0t/\{(\kappa_0+1)R_0(t)\}$.
Thus the exact Bayesian optimal winning probability is
	\begin{align}
	 	P_N^{[1]}(\mathrm{win})=\int_{-\infty}^{\infty}
 		\max\{S_{1,N}(z_1(t)),C_{1,N}(z_1(t))\} f_{2\alpha_0}(t)\,dt.
 		\label{normal_success_finite}
	\end{align}
Together with \eqref{normal_S_dp}--\eqref{normal_C_dp}, this is a
one-dimensional backward integral recursion for every finite $N$.
\begin{theorem}%[Explicit solution for $N=2$]
\label{prop:normal_two}
For $N=2$ it is optimal to stop at time $1$ if and only if
	$X_1\ge\mu_0$; otherwise one stops at time $2$. 
Moreover,
	\begin{align}
 		P_2^{[1]}(\mathrm{win})=\frac12+\frac1\pi\arcsin\sqrt{\frac{\kappa_0}{2(\kappa_0+1)}}.
 		\label{normal_two_probability}
	\end{align}
\end{theorem}
\begin{proof}
Given $X_1$, the predictive law of $X_2$ is symmetric about
	$\mu_1$. Hence $P(X_2\le X_1\mid\mathcal F_1)\ge 1/2$ if and only if
	$X_1\ge\mu_1$, equivalently $X_1\ge\mu_0$.
Conditionally on $\sigma$, the centered bivariate normal vector
	$(X_1-\mu_0,X_1-X_2)$ has correlation
	$\sqrt{\kappa_0/[2(\kappa_0+1)]}$.
The Gaussian sign-agreement formula yields
	\eqref{normal_two_probability}, independently of $\sigma$.
\end{proof}

At a current record $x=X_i=M_i$, put $k=N-i$ and define
	\begin{align}
		 p&=\Phi((x-\mu)/\sigma),&
		 m_r&=E[p^r\mid\mathcal F_i],\quad m_0=1.
 			\label{normal_moments}
	\end{align}
The immediate stopping payoff is $S_k=m_k$. 
The payoff from selecting the next record, if any, equals
	\begin{align}
 		Q_k=\sum_{r=1}^k\frac{m_{k-r}-m_k}{r},\qquad
		 h_k:=m_k-Q_k.
		 \label{normal_ola_h}
	\end{align}
For numerical computation, put $v=\beta_i/\sigma^2\sim
	\operatorname{Gamma}(\alpha_i,1)$ and let $u\sim N(0,1)$
	be independent. 
Then the posterior moments admit the integral representation
	\begin{align}
 		m_r&=\frac1{\Gamma(\alpha_i)} \int_0^\infty v^{\alpha_i-1}e^{-v}
			 \int_{-\infty}^\infty\Phi\!\left((x-\mu_i)\sqrt{\frac{v}{\beta_i}}
             		 -\frac{u}{\sqrt{\kappa_i}}\right)^r\varphi(u)\,du\,dv,
 		\label{normal_moment_integral}
	\end{align}
	where $\varphi$ denotes the standard normal density.
Indeed, conditional on $(\mu,\sigma)$, the event that the $r$th
	future observation is the first new record and the overall maximum
	has probability $p^{r-1}(1-p^{k-r+1})/(k-r+1)$; summing and taking
	posterior expectations gives \eqref{normal_ola_h}.
The one-step look-ahead condition for stopping is $h_k\ge0$. 
In particular,
	\begin{align}
 		h_2&=\tfrac52m_2-m_1-\tfrac12,&
 		h_3&=\tfrac{17}{6}m_3-m_2-\tfrac12m_1-\tfrac13.
 		\label{normal_h23}
	\end{align}
The sufficient condition used in Theorem~\ref{th_multiple_tamaki_record}
	is forward invariance of the one-step look-ahead stopping set on the
	embedded record chain. With $\xi$ a record state at time $i$, define
	\begin{align}
		 \mathcal G_N&:=\{(i,\xi):h_{N-i}(\xi)\ge0\},\notag\\
		 (i,\xi)\in\mathcal G_N
 			&\ \Longrightarrow%\quad
 		P_{i,\xi}\bigl((J,\Xi_J)\in\mathcal G_N
             		 \ \text{or}\ R_1=\partial\bigr)=1,
		 \label{normal_tamaki_invariance}
	\end{align}
	where $J$ is the arrival time of the next record.
Thus a one-step look-ahead stopping instruction must remain a stopping instruction
	at every subsequent attainable record state. 
This is a \emph{sufficient} condition, distinct from single-crossing in a fixed scalar state.
Tamaki~\cite{tamaki1988} identified Bayesian models for which the
	myopic rule is optimal; that result does not assert optimality for
	every conjugate prior and sampling family.
The numerical calculations in the example below indicate that $h_3(x)>0$ but $h_2(x,X_2)<0$ with positive
	conditional probability. 
If these signs hold, \eqref{normal_tamaki_invariance} fails
	and Theorem~\ref{th_multiple_tamaki_record} cannot be invoked.
Failure of a sufficient condition alone does not prove that one-step look-ahead
	is suboptimal. 
The next theorem provides a separate comparison with a strictly better continuation policy.
%%%%%%%%%%%%%%%%%%%%%%%%%%%%%%%%%%%%%%%%%%%%%%%
\begin{theorem}%[Sufficient test for one-step look-ahead failure]
\label{prop:normal_ola_obstruction}
Suppose $N=4$ and the first observation is $X_1=x$.
If $h_3(x)>0$ and for some $b>x$,
	\begin{align}
 		h_2(x,y)&<0\quad(x<y<b),\nonumber\\
 		\Delta(x,b)&:=\int_x^b[-h_2(x,y)]f_{X_2\mid X_1=x}(y)\,dy>h_3(x),
 		\label{normal_delta}
	\end{align}
	then the one-step look-ahead instruction to stop at the first observation is
	strictly suboptimal.
\end{theorem}
%%%%%%%%%%%%%%%%%%%%%%%%%%%%%%%%%%%%%%%%%%%%%%%
\begin{proof}
The policy of stopping at the next record has payoff $Q_3$,
	and $S_3-Q_3=h_3(x)>0$.
Modify this policy only on paths where $X_2=y\in(x,b)$:
	reject that record and select the next record instead.
At time $2$ the incremental payoff equals
	$Q_2(x,y)-S_2(x,y)=-h_2(x,y)$.
Thus the modified continuation policy has payoff
	$Q_3+\Delta(x,b)>S_3$.
\end{proof}
%%%%%%%%%%%%%%%%%%%%%%%%%%%%%%%%%%%%%%%%%%%%%%%
\begin{example}%[Numerically reproducible failure of one-step look-ahead]
\label{ex:normal_not_ola}
\leavevmode\newline Take $N=4$, $(\mu_0,\kappa_0,\alpha_0,\beta_0)=(0,1/2,2,2)$,
	and $X_1=x=1.988$.  
The posterior parameters are $\kappa_1=1.5$, $\alpha_1=2.5$, $\mu_1=1.325333\ldots$,
	and $\beta_1=2.658690\ldots$.
Numerical posterior integration gives
	\begin{align*}
 		(m_1,m_2,m_3)&\simeq
 		(0.6801106,\ 0.5190645,\ 0.4209051),\\
		 h_3(x)&\simeq1.11\times10^{-4}>0.
	\end{align*}
If the second observation is a new record $y>x$, then
	$h_2(x,y)<0$ approximately for $1.988<y<2.07089$.
For example, $h_2(x,2.02)\simeq-0.0183521<0$. 
This interval has strictly positive conditional predictive probability.
The computed signs therefore suggest a failure of forward invariance.
If verified, the strict inequalities at $(x,2.02)$ and the strict
	payoff gap below would persist on neighborhoods by continuity, giving
	a set of histories with positive prior-predictive probability. 
Using $b=2.07$ gives
	\begin{align*}
 		\Delta(x,b)&\simeq3.019\times10^{-4},\\
 		\Delta(x,b)-h_3(x)&\simeq1.91\times10^{-4}>0.
	\end{align*}
We used generalized Gauss--Laguerre quadrature for $v$ and
	Gauss--Hermite quadrature for the standard normal variable $u$ in
	\eqref{normal_moment_integral}, with 320 nodes in each variable, and
	adaptive quadrature for the integral over $y$.
The displayed inequalities provide a concrete numerical test of
	Theorem~\ref{prop:normal_ola_obstruction}.
For a fully certified analytical counterexample, however,
	rigorous quadrature error bounds (for example, interval arithmetic)
	are still required; the numerical evidence is not represented here
	as an interval-certified proof.
\end{example}
%%%%%%%%%%%%%%%%%%%%%%%%%%%%%%%%%%%%%%%%%%%%%%%%%%
\subsection{Asymptotic winning probabilities for multiple selections}
%%%%%%%%%%%%%%%%%%%%%%%%%%%%%%%%%%%%%%%%%%%%%%%
Let $P_N^{\mathrm{FI}}$ denote the optimal success probability
	when the underlying continuous distribution is known.
%%%%%%%%%%%%%%%%%%%%%%%%%%%%%%%%%%%%%%%%%%%%%%%%%%
\begin{theorem}%[Asymptotic probability for the normal Bayesian model]
\label{th:normal_asymptotic}
For every fixed proper prior \eqref{normal_prior},
	\begin{align}
 		\lim_{N\to\infty}P_N^{[1]}(\mathrm{win}) =\lim_{N\to\infty}P_N^{\mathrm{FI}}
 		=0.580164\ldots.
			 \label{normal_asymptotic_prob}
	\end{align}
\end{theorem}
%%%%%%%%%%%%%%%%%%%%%%%%%%%%%%%%%%%%%%%%%%%%%%%%%%
\begin{proof}
For each fixed $(\mu,\sigma)$ the optimal known-distribution
	success probability is $P_N^{\mathrm{FI}}$, hence
	$P_N^{[1]}(\mathrm{win})\le P_N^{\mathrm{FI}}$.
For the reverse asymptotic bound, we use the established
	normal location--scale minimax result cited by
Petruccelli~\cite{petruccelli1978,petruccelli}: there exist parameter-free rules
	$\rho_N$ such that
	\begin{align*}
		 \liminf_{N\to\infty}\inf_{\mu\in\mathbb R,\,\sigma>0}
 			P_{\mu,\sigma}(X_{\rho_N}=M_N)\ge0.580164\ldots.
	\end{align*}
These rules are admissible under the present prior.
Integrating their success probabilities against the proper prior
	gives the same lower asymptotic bound on the Bayesian optimum.
The known full-information limit
	$P_N^{\mathrm{FI}}\to0.580164\ldots$ completes the sandwich argument.
\end{proof}

\noindent\textit{Remark.}
The asymptotic constant is inherited from established minimax and
	full-information results; it is not presented as a new constant.
Example~\ref{ex:normal_not_ola} provides numerical evidence that the two finite-horizon thresholds can differ. 
The existence, ordering, and asymptotics of optimal thresholds for $m\ge2$ require separate arguments.

For a fixed proper prior $\Pi$ on $(\mu,\sigma^2)\in
	\mathbb R\times(0,\infty)$, let $P_{N,\mathrm{PI}}^{[m]}(\mathrm{win})$
	denote the supremum of the Bayesian winning probability over strategies
	adapted to the observations that select at most $m$ distinct observations.
A win means that one of them is the overall maximum.
Write $P_{N,\mathrm{FI}}^{[m]}(\mathrm{win})$ for the corresponding optimum
	when both parameters are known. 
By the probability integral transform
	this is $p_N^{[m]}$ of Theorem~\ref{th_full_asymptotic_values}, independent
	of the parameter values. 
The following comparison uses the exact full-information thresholds 
	and does not require a conjugate prior.
%%%%%%%%%%%%%%%%%%%%%%%%%%%%%%%%%%%%%%%%%%%%%%%
\begin{theorem}%[Asymptotic equivalence for normal observations]
\label{th:normal_multiple_asymptotic}
For every fixed integer $m\ge1$ and every proper prior $\Pi$, including
	\eqref{normal_prior},
	\begin{align}
 		\lim_{N\to\infty}P_{N,\mathrm{PI}}^{[m]}(\mathrm{win})
 			=\lim_{N\to\infty}P_{N,\mathrm{FI}}^{[m]}(\mathrm{win})=p_m.
 		\label{normal_multiple_asymptotic}
	\end{align}
More precisely, there is a strategy $\widehat\pi$ independent of both the
	parameters and the prior such that, for all sufficiently large $N$,
	\begin{align}
 		0\le P_{N,\mathrm{FI}}^{[m]}(\mathrm{win})
 		-P_{\mu,\sigma}(\widehat\pi\text{ wins})
 			\le C_m N^{-1/3}\{\log(N+2)\}^{4/3}
 		\label{normal_uniform_loss}
	\end{align}
	uniformly over $\mu\in\mathbb R$ and $\sigma>0$. 
The same bound holds for the gap between the two optimal winning probabilities.
\end{theorem}
%%%%%%%%%%%%%%%%%%%%%%%%%%%%%%%%%%%%%%%%%%%%%%%
\begin{proof}
\textit{The two strategies.}
Write $H=\log(N+2)$ and let $b=\lceil N^{2/3}H^{4/3}\rceil$.
We take $N$ large enough that $2\le b\le N/2$.
Use the first $b$ observations to compute the sample mean $\widehat\mu$
	and sample standard deviation $\widehat\sigma$ with divisor $b-1$.
These estimates are kept fixed. Let
	\begin{align*}
		t_{n,\ell}=\Phi^{-1}(b_n^{[\ell]}),\qquad
		n\ge0,\quad 1\le\ell\le m,
	\end{align*}
	where $b_n^{[\ell]}$ is defined in \eqref{full_remaining_horizon_notation}
	and $\Phi^{-1}(0)=-\infty$. 
A threshold of $-\infty$ accepts every record.
Put $\widehat\tau^{[m+1]}=b$ and, for $\ell=m,\ldots,1$, set
	\begin{align}
 		\widehat\tau^{[\ell]}=\inf\{1\le i\le N:\ &
 		i>\widehat\tau^{[\ell+1]},\ X_i=M_i,\notag\\
 			& X_i\ge\widehat\mu+\widehat\sigma t_{N-i,\ell}\}.
 		\label{normal_plugin_times}
	\end{align}
Here $M_i$ includes the initial sample. 
This is an admissible strategy $\widehat\pi$ since the estimates are $\mathcal F_b$-measurable.
On the null event $\widehat\sigma=0$ use any positive scale.
Compare it on the same observations with the full-information rule
	$\pi^*$ of Theorem~\ref{th_full_multiple}, which starts at time one and
	uses $\mu,\sigma$ in place of the estimates.

\medskip\noindent
\textit{Normal thresholds.}
In the following estimates $C_m$ denotes a finite constant depending
	only on $m$, which may change from line to line.
By Theorem~\ref{th_full_asymptotic_thresholds},
	$1-\Phi(t_{n,\ell})\sim c_\ell/n$ with $0<c_\ell<\infty$.
Since the number of levels is fixed, for all large $n$ these tails
	are bounded above and below by positive multiples of $1/n$ uniformly
	in $\ell$. For $t\ge1$, the bounds
	\begin{align*}
		\frac{t}{1+t^2}\varphi(t)\le1-\Phi(t)\le \frac{\varphi(t)}{t}
	\end{align*}
	follow by integrating the normal density by parts.
The upper bound and the lower estimate on the tail give
	$t_{n,\ell}^2\le 2\log n+O_m(1)$ for large $n$.
The lower bound and the upper estimate on the tail then give
	\begin{align}
 		1+|t_{n,\ell}|&\le C_m\sqrt{\log(n+2)},&
 		\varphi(t_{n,\ell})&\le C_m\frac{1+|t_{n,\ell}|}{n+1}.
 		\label{normal_threshold_bounds}
	\end{align}
Enlarging $C_m$ covers the finitely many remaining finite thresholds.
No threshold equals $+\infty$, since the finite comparison function
	is continuous and vanishes at $x=1$.

\medskip\noindent
\textit{First disagreement.}
Fix $(\mu,\sigma)$ and put $Z_i^*=(X_i-\mu)/\sigma$.
If the two strategies first disagree during the initial sample,
	$\pi^*$ must have made its first selection by time $b$. 
Its probability is at most
	\begin{align*}
		\sum_{i=1}^b P_{\mu,\sigma}(Z_i^*\ge t_{N-i,m})
		\le C_m\sum_{i=1}^b\frac1{N-i}\le 2C_m b/N .
	\end{align*}
For subsequent decisions put
	\begin{align*}
		D=\frac{|\widehat\mu-\mu|}{\sigma}
			+\left|\frac{\widehat\sigma}{\sigma}-1\right|,\qquad
		G=\{D\le H^{-1}\}.
	\end{align*}
The standardized sample mean error has variance $1/b$ and the unbiased
	sample variance divided by $\sigma^2$ has variance $2/(b-1)$.
Since $|\sqrt x-1|\le |x-1|$ for $x\ge0$, we have
	\begin{align*}
		E_{\mu,\sigma}D^2\le 2/b+4/(b-1),\qquad
		E_{\mu,\sigma}D=O(b^{-1/2}),\qquad P_{\mu,\sigma}(G^c)=O(H^2/b).
	\end{align*}
All constants are independent of the parameters.

If the first disagreement occurs at $i>b$, the strategies have the same
	remaining rights $\ell$ just before $i$ and use the same record test.
Hence, for some finite $t=t_{N-i,\ell}$,
	\begin{align*}
		|Z_i^*-t|\le d_t:=D(1+|t|).
	\end{align*}
On $G$, \eqref{normal_threshold_bounds} gives $|t|d_t\le C_m$.
For $|v-t|\le d_t$ we have
	$\varphi(v)/\varphi(t)\le\exp(|t|d_t)$.
Conditional on $\mathcal F_b$, $Z_i^*$ is standard normal and $d_t$ is
	known for each deterministic pair $(i,\ell)$. 
Thus on $G$,
	\begin{align*}
		P_{\mu,\sigma}(|Z_i^*-t|\le d_t\mid\mathcal F_b)
		\le 2d_t e^{|t|d_t}\varphi(t)
		\le C_m D\,\frac{\log(N-i+2)}{N-i+1}.
	\end{align*}
Taking the union over all times and levels avoids conditioning on the
	random number of remaining rights. 
If $B$ denotes any disagreement, taking expectations gives
	\begin{align*}
		 P_{\mu,\sigma}(B)
			 &\le C_m\left(\frac bN+\frac{H^2}{b}
       				+\frac1{\sqrt b}\sum_{n=0}^{N-b-1}\frac{\log(n+2)}{n+1}\right)\\
 			&\le C_m\left(\frac bN+\frac{H^2}{\sqrt b}\right)
 				\le C_m N^{-1/3}H^{4/3}.
	\end{align*}
On $B^c$ the two win indicators agree. 
Full-information optimality now gives \eqref{normal_uniform_loss}. 
Integrating this estimate against $\Pi$ and using
	\begin{align*}
		\int P_{\mu,\sigma}(\widehat\pi\text{ wins})\,d\Pi
		\le P_{N,\mathrm{PI}}^{[m]}(\mathrm{win})
		\le P_{N,\mathrm{FI}}^{[m]}(\mathrm{win})
	\end{align*}
	proves the Bayesian bound. 
Theorem~\ref{th_full_asymptotic_values} then yields \eqref{normal_multiple_asymptotic}.
\end{proof}

The bound in \eqref{normal_uniform_loss} concerns the cost of not knowing
	the parameters at the same finite horizon. It does not give a rate for
	the convergence of the full-information value to $p_m$.
For $m=1$ the argument gives a direct proof of the limit in
	Theorem~\ref{th:normal_asymptotic}. 
For $m\ge2$ it neither assumes nor establishes a threshold description 
	of the exact finite Bayesian optimum.

Goldenshluger and Zeevi~\cite{goldenshlugerzeevi2022} studied stopping with an unknown
	distribution under a minimax relative-regret criterion; that objective
	is different from the probability of selecting the overall maximum here.
%%%%%%%%%%%%%%%%%%%%%%%%%%%%%%%%%%%%%%%%%%%%%%%
\section*{Acknowledgments}\label{sec:ack}
During the preparation of this work, the author used ChatGPT-6 (OpenAI) to assist 
	with English-language editing and the preparation of figures. 
The mathematical arguments for extending the planar Poisson process approach
	to multiple stopping problems and the proof of
	Theorem~\ref{th:normal_multiple_asymptotic} were sharpened
	through discussions with ChatGPT-6.
Claude (Anthropic) assisted in preparing
	Figure~\ref{fig:full_next_record_transition} and in developing the argument
	that monotonicity fails at level five in Example~\ref{ex:random-por-counterexample}.
The author independently reviewed and verified all mathematical arguments 
	and takes full responsibility for their correctness and for the final content of the manuscript.
%%%%%%%%%%%%%%%%%%%%%%%%%%%%%%%%%%%%%%%%%%%%%%%

\bigskip
\noindent Katsunori Ano\\
Department of Human-centered Data Science\\
Bunkyo Gakuin University\\
Tokyo, Japan\\
E-mail: \texttt{k-ano@bgu.ac.jp}

\end{document}